\documentclass[a4paper,11pt]{article}

	\usepackage{titling}
	\pretitle{\begin{center}\Large\bfseries} 
	\posttitle{\par\end{center}\vskip 0.5em}

	\usepackage{amsfonts,amssymb,amsmath,amsthm}
	\usepackage{graphicx}
	\graphicspath{{figures/}}
	\usepackage[font=small, labelfont={bf, sf}]{caption}
	
	\usepackage{subcaption}
	\usepackage{mathtools}
	\usepackage[dvipsnames]{xcolor}
	\usepackage[inline, shortlabels]{enumitem}
	\usepackage[T1]{fontenc}
	\usepackage[utf8]{inputenc}
	\usepackage{bm}
	\usepackage{xparse}
	\usepackage{dsfont}
	\usepackage{mathrsfs}
	\usepackage{float}

	\usepackage{authblk}
	\usepackage{indentfirst}
	\usepackage[sf, bf, medium]{titlesec}

	\usepackage[a4paper,margin=2.5cm]{geometry}
	\usepackage{tikz}
	\usetikzlibrary{
		arrows, 
		arrows.meta, 
		patterns, 
		calc, 
		positioning,
		decorations.pathreplacing,
		intersections,
		shapes
		}

	\usepackage[bookmarks]{hyperref}
	\hypersetup{
	    colorlinks=true,
		citecolor=[rgb]{0,0.173,0.620},
		linkcolor=[rgb]{0,0.173,0.620},
		urlcolor=[rgb]{0,0.173,0.620},
		pdfpagemode=UseNone,
		pdfstartview=FitH,
		pdfdisplaydoctitle=true,
		pdftitle={Global L\texttwosuperior{} Estimates for Oscillatory Integral Operators with Polynomial Phase},
		pdfauthor={Minbeom Kang, Joonil Kim},
		pdflang=en-US
	 }
	\usepackage{cleveref}

	\theoremstyle{plain}
	\newtheorem{theorem}{\sffamily Theorem}\numberwithin{theorem}{section}
	\newtheorem{lemma}{\sffamily Lemma}\numberwithin{lemma}{section}
	\newtheorem{proposition}{\sffamily Proposition}\numberwithin{proposition}{section}
	\newtheorem{corollary}{\sffamily Corollary}\numberwithin{corollary}{section}
	\newtheorem{observation}{\sffamily Observation}\numberwithin{observation}{section}

	\theoremstyle{definition}
	\newtheorem{definition}{\sffamily Definition}\numberwithin{definition}{section}
	
	\newtheoremstyle{example}
	  {\topsep}
	  {\topsep}
	  {\normalfont}
	  {}
	  {\bfseries \sffamily \itshape}
	  {}
	  {0.5em}
	  {}
	 
	\theoremstyle{example}
	\newtheorem{example}{Example}\numberwithin{example}{section}
	
	\theoremstyle{remark}
	\newtheorem{remark}{\sffamily Remark}\numberwithin{remark}{section}
	\newtheorem*{ack*}{Acknowledgment}

	\numberwithin{equation}{section}	

	\newtheoremstyle{mainthmstyle}
	  {\topsep}   
	  {\topsep}   
	  {\itshape}  
	  {}          
	  {\bfseries \sffamily}
	  {.}         
	  {.5em}     
	  {\thmname{#1}\thmnumber{~#2}\thmnote{~(#3)}} 

	\theoremstyle{mainthmstyle}
	\newtheorem{main}{Main Theorem}
	\crefname{main}{Main Theorem}{Main Theorems}
	\Crefname{main}{Main Theorem}{Main Theorems}
	\crefformat{main}{#2\textcolor{black}{Main Theorem~#1}#3}
	\Crefformat{main}{#2\textcolor{black}{Main Theorem~#1}#3}

\newcommand{\F}{\mathbb{F}}

\newcommand{\N}{\mathbb{N}}

\renewcommand{\P}{\mathbb{P}}
\newcommand{\Q}{\mathbb{Q}}
\newcommand{\R}{\mathbb{R}}

\newcommand{\Z}{\mathbb{Z}}

\newcommand\fN{{\mathfrak {N}}}

\newcommand\fR{{\mathfrak {R}}}

\newcommand\fb{{\mathfrak {b}}}

\newcommand\fm{{\mathfrak {m}}}

\newcommand\fp{{\mathfrak {p}}}
\newcommand\fq{{\mathfrak {q}}}

\newcommand\cB{{\mathcal {B}}}
\newcommand\cC{{\mathcal {C}}}

\newcommand\cR{{\mathcal {R}}}
\newcommand\cS{{\mathcal {S}}}
\newcommand\cT{{\mathcal {T}}}

\newcommand\1{{\bf 1}}

\newcommand\bC{{\bf {C}}}

\newcommand\bN{{\bf {N}}}

\newcommand\bu{{\bf {u}}}
\newcommand\bv{{\bf {v}}}

\newcommand{\toinf}{\to\infty}

\DeclareMathOperator{\conv}{\mathbf{conv}}
\DeclareMathOperator{\cone}{cone}
\DeclareMathOperator{\supp}{supp}
\DeclareMathOperator{\cl}{cl}

\def\plane#1#2{\pi_{#1, #2}}
\def\uplane#1#2{\pi_{#1, #2}^+}

\newcommand\for{{\rm for}}
\newcommand\bac{{\rm bac}}

\newcommand\df{\delta_\for}
\newcommand\db{\delta_\bac}
\newcommand\loc{{\rm loc}}

\newcommand\op{L^2 \to L^2} 
\renewcommand{\Re}{\operatorname{Re}}

\def\dx{\mathop{}\!\mathrm{d}x}
\def\dy{\mathop{}\!\mathrm{d}y}
\def\d#1{\mathop{}\!\mathrm{d}#1}

\newcommand{\defeq}{\coloneqq}

\newcommand{\Def}[2]{%
	\begin{definition}[#1]
	{#2}
	\end{definition}%
	}

\newcommand{\Thm}[2]{%
	\begin{theorem}[#1]
	{#2}
	\end{theorem}%
	}

\newcommand{\Ex}[2]{%
	\begin{example}[#1]
	{#2}
	\end{example}%
	}

\newcommand{\Lemma}[2]{%
	\begin{lemma}[#1]
	{#2}
	\end{lemma}%
	}

\newcommand{\Prop}[2]{%
	\begin{proposition}[#1]
	{#2}	
	\end{proposition}%
	}

\newcommand{\pf}[1]{%
	\begin{proof}
	{#1}	
	\end{proof}%
	}

\newcommand{\Pf}[2]{%
	\begin{proof}[#1]
	{#2}	
	\end{proof}%
	}

\newcommand{\Cor}[2]{%
	\begin{corollary}[#1]
	{#2}	
	\end{corollary}%
	}

\newcommand{\Rmk}[2]{%
	\begin{remark}[#1]
	{#2}	
	\end{remark}%
	}

\DeclarePairedDelimiter{\paren}{(}{)}
\DeclarePairedDelimiter{\bracket}{[}{]}
\DeclarePairedDelimiter{\set}{\{}{\}}

\DeclarePairedDelimiter{\abs}{\lvert}{\rvert}
\DeclarePairedDelimiter{\norm}{\lVert}{\rVert}
\DeclarePairedDelimiter{\inn}{\langle}{\rangle}

\newcommand{\ii}{\mathrm{i}}
\newcommand{\ee}{\mathrm{e}}

\renewcommand{\Im}{\operatorname{Im}}
\renewcommand{\Re}{\operatorname{Re}}

\title{Global \(L^2\) Estimates for Oscillatory Integral Operators
with Polynomial Phase}

\author[1]{Minbeom Kang}
\author[1]{Joonil Kim}

\affil[1]{Department of Mathematics, Yonsei University, Seoul 03722, Korea}

\date{}

\begin{document}

\allowdisplaybreaks

\maketitle

\begin{abstract}
For one-dimensional oscillatory integral operators with real-analytic phases, Phong and Stein showed that the Newton polygon of the mixed Hessian of the phase determines the sharp local \(L^2\)-decay. For globally defined operators, degeneracies of the Hessian at infinity can make the global decay slower than the local decay or destroy \(L^2\)-boundedness altogether.

We establish a complete global analogue of the Phong--Stein theorem for arbitrary polynomial phases, which extends our earlier result for quasi-homogeneous phases. We resolve the singularities of the Hessian at infinity. Using the Puiseux roots of the Hessian, we divide a neighborhood of infinity into finitely many regions, each equipped with adapted coordinates. To each region we attach a Newton pair: the Newton polygon of the Hessian in these coordinates and a vector recording the box-area scale of the region. Together with the local Newton polygons at finite points, these Newton pairs form a finite family. This family characterizes global \(L^2\)-boundedness and determines the sharp \(L^2\)-estimates in the high- and low-frequency regimes.
\end{abstract}





\section{Introduction} \label{sec:intro}

In this paper, we establish a complete global analogue of the Phong--Stein theorem \cite{PS97} for polynomial phases. Let \(P\in\R[x,y]\) satisfy \(P_{xy}\not\equiv0\). For \(\lambda>0\), consider
	\begin{equation} \label{eq:T_glo}
		\cT^\lambda f(x)\defeq
		\int_{\R}\ee^{\ii\lambda P(x,y)}f(y)\dy
		\quad\text{for }f\in\cS(\R).
	\end{equation}
We characterize global \(L^2\)-boundedness and determine the sharp estimates for both \(\lambda\ge1\) and \(0<\lambda<1\).

We recall the local result of Phong and Stein. Let \(S\) be real analytic near the origin, with \(S_{xy}\not\equiv0\), and consider
	\begin{equation} \label{eq:T_loc}
		\cT^\lambda_{\loc}f(x)\defeq\int_\R\ee^{\ii\lambda S(x,y)}\chi(x,y)f(y)\dy,
	\end{equation}
where \(\chi\in\cC_0^\infty(\R^2)\) is supported near the origin. Write \(S_{xy}(x,y)=\sum_{p,q}c_{p,q}x^py^q\), and let \(\Lambda(S_{xy})\defeq\set{(p,q)\in\Z_{\ge0}^2:c_{p,q}\neq0}\) be the Taylor support of \(S_{xy}\). The \emph{local Newton polygon} is
	\begin{equation} \label{eq:local_newton_polygon}
		\bN(S_{xy})
		= \conv\paren[\big]{\Lambda(S_{xy})+\R_{\ge0}^2}
		= \conv\paren[\big]{\Lambda(S_{xy})+\cone\set{(1,0),(0,1)}}.
	\end{equation}
Here \(\conv E\) denotes the convex hull of \(E\), and \(\cone B\defeq\set[\big]{\sum_{\fb\in B}\alpha_\fb\fb:\alpha_\fb\ge0}\). We define the \emph{local Newton distance} \(\delta_\loc\) by
	\begin{equation} \label{eq:local_newton_distance}
		\bN(S_{xy})\cap \cone(\1)
		= [\delta_{\loc},\infty)\1,
	\end{equation}
where \(\1=(1,1)\) and \(I\bu\defeq\set{t\bu:t\in I}\) for an interval \(I\subset\R\) and \(\bu\in\R^2\).

\Thm{Phong--Stein \cite{PS97}}{\label{thm:PS@intro}
Let \(\cT^\lambda_\loc\) be defined as in \eqref{eq:T_loc}. If the support of \(\chi\) is sufficiently small, then
	\[
		\norm{\cT^\lambda_\loc}_{L^2(\R)\to L^2(\R)}
		\lesssim \lambda^{-\frac{1}{2(\delta_{\loc}+1)}}
		\quad\text{for }\lambda\ge1.
	\]
Furthermore, if \(\chi(0,0)\neq0\), this estimate is sharp: the reverse inequality holds for \(\lambda\ge1\).
}

\subsection{The global problem and adapted Newton polygons} \label{subsec:glo_prob}

To study the global operator \(\cT^\lambda\) in \eqref{eq:T_glo}, we first localize the kernel to neighborhoods of points in \((\R^*)^2\), where \(\R^*=\R\cup\set{\infty}\) is the one-point compactification of \(\R\). At each finite point in \((\R^*)^2\), \Cref{thm:PS@intro} applies after a translation of the coordinates. At a point at infinity in \((\R^*)^2\), however, even the localized operator may have no bounded extension to \(L^2(\R)\). Even when \(\cT^\lambda\) is bounded, the sharp estimates for large and small \(\lambda\) may have different exponents. The examples in \cite{KK} show that both phenomena already occur for quasi-homogeneous phases, and that the local Newton distances at finite points do not determine the boundedness of \(\cT^\lambda\) or these exponents. We therefore resolve the singularities of the Hessian in a neighborhood of each point at infinity in \((\R^*)^2\) (see \Cref{thm:resolution}) and use the resolution to prove \Cref{thm:main}.

To see how the local Newton polygon \eqref{eq:local_newton_polygon} adapts to points at infinity, we compare the regions near \((0,0)\) and \((\infty,0)\). Near the finite point \((0,0)\in(\R^*)^2\), the region is given by \(|x|\le1\) and \(|y|\le1\), and we have
	\[
		|x|^{b_1}|y|^{b_2}\le1
		\quad\text{for }\fb=(b_1,b_2)\in\cone B,
		\quad\text{where }B=\set{(1,0),(0,1)}.
	\]
Hence \(\abs{x^{m_1+b_1}y^{m_2+b_2}}\le\abs{x^{m_1}y^{m_2}}\) on the region where \(|x|\le1\) and \(|y|\le1\), so \(\cone B\) adds only exponents of monomials that never exceed a monomial of the Hessian. Near the point at infinity \((\infty,0)\in(\R^*)^2\), the region is given by \(|x|\ge1\) and \(|y|\le1\), and we similarly have
	\[
		|x|^{b_1}|y|^{b_2}\le1
		\quad\text{for }\fb=(b_1,b_2)\in\cone B,
		\quad\text{where }B=\set{(-1,0),(0,1)}.
	\]
To systematically treat the regions given by the inequalities \(|x|^{b_1}|y|^{b_2}\le1\) for \(\fb=(b_1,b_2)\) in a finite set \(B\), we use the following adapted regions and domain-adapted Newton polygons of \cite{KK,Kim15,Kim23}.

\Def{Adapted regions}{\label{def:domain}
Let \(B\subset\Q^2\) be a finite nonempty set.
\begin{enumerate}[label=\rm(\roman*)]
	\item
		For a collection \(\bC=(C_\fb)_{\fb\in B}\) of positive constants, define
			\[
				D_{B,\bC}\defeq
				\cl\set[\big]{(x,y)\in(\R\setminus\set{0})^2:
				|x|^{b_1}|y|^{b_2}\le C_\fb\text{ for all }\fb=(b_1,b_2)\in B}.
			\]
		Here \(\cl\) denotes closure in \(\R^2\). When \(C_\fb=1\) for every \(\fb\in B\), we simply write \(D_B\).
	\item
		For a nonempty region \(D\subset\R^2\), we write \(D\simeq D_B\) if there exist collections \(\bC\) and \(\bC^{\prime}\) of positive constants such that \(D_{B,\bC^{\prime}}\subset D\subset D_{B,\bC}\).
\end{enumerate}
We always assume that the regions \(D_{B,\bC}\) under consideration are nonempty.
}

The region \(D_B\) depends only on \(\cone B\): by \cite[Lemma~2.1]{Kim23},
	\[
		D_B=D_{\cone B}
		\defeq\cl\set[\big]{(x,y)\in(\R\setminus\set{0})^2:
			|x|^{b_1}|y|^{b_2}\le1\text{ for all }\fb=(b_1,b_2)\in\cone B}.
	\]
Moreover, if \(D\simeq D_B\) and \(D\simeq D_{B^{\prime}}\), then \(\cone B=\cone B^{\prime}\) by the duality for finitely generated cones; see \cite[Remark~1.1]{KK}. Thus a region \(D\simeq D_B\) determines \(\cone B\), and the following Newton polygon is well defined.

\Def{Domain-adapted Newton polygon}{\label{def:NP}
Let \(D\simeq D_B\) and \(q\in\N\), and let
	\[
		F(x,y)=\sum_{\fm\in\Lambda(F)}a_\fm x^{m_1}y^{m_2},
		\quad\text{where }\Lambda(F)\subset q^{-1}\Z\times\Z,
	\]
be a nonzero fractional Laurent series, with \(a_\fm\neq0\) for every \(\fm=(m_1,m_2)\in\Lambda(F)\). We call \(\Lambda(F)\) the \emph{Taylor support} of \(F\). The \emph{Newton polygon of \(F\) adapted to \(D\)} is
	\[
		\bN(F,D)\defeq\conv\paren[\big]{\Lambda(F)+\cone B}.
	\]
}

Our resolution makes the Hessian normal crossing in suitable coordinates, in the following sense.

\Def{Normal crossing}{\label{def:normal_crossing}
Let \(E\subset\R_{>0}\times\R\), and let \(F\) be a fractional Laurent series as in \Cref{def:NP}, converging absolutely on \(E\). We say that \(F\) is \emph{normal crossing} on \(E\) if there is \(c>0\) such that
	\[
		|F(x,y)|\ge c\sum_{\fm\in\Lambda(F)}\abs[\big]{a_\fm x^{m_1}y^{m_2}}
		\quad\text{for }(x,y)\in E.
	\]
}

\subsection{Resolution of singularities at infinity} \label{subsec:resolution}

\subsubsection{Finite localization} \label{subsubsec:localization}

We first localize \(\cT^\lambda\) in \eqref{eq:T_glo} to finitely many neighborhoods of points in \((\R^*)^2\), where \(\R^*=\R\cup\set{\infty}\). We call a point \((x_i,y_i)\in(\R^*)^2\) a \emph{finite point} if \((x_i,y_i)\in\R^2\), and a \emph{point at infinity} otherwise. To describe neighborhoods in \((\R^*)^2\) as adapted regions of \Cref{def:domain}, we associate to each \((x_i,y_i)\in(\R^*)^2\) the translation
	\begin{equation} \label{eq:translation}
		\tau_{(x_i,y_i)}(x,y)\defeq
		\begin{cases}
			(x+x_i,\, y+y_i),&\text{if }(x_i,y_i)\in\R^2,\\
			(x,\, y+y_i),&\text{if }(x_i,y_i)\in\set{\infty}\times\R,\\
			(x+x_i,\, y),&\text{if }(x_i,y_i)\in\R\times\set{\infty},\\
			(x,\, y),&\text{if }(x_i,y_i)=(\infty,\infty).
		\end{cases}
	\end{equation}
We also associate to each \((x_i,y_i)\in(\R^*)^2\) the set
	\begin{equation} \label{eq:B_i}
		B_i\defeq
		\begin{cases}
			\set{(1,0),(0,1)},&\text{if }(x_i,y_i)\in\R^2,\\
			\set{(-1,0),(0,1)},&\text{if }(x_i,y_i)\in\set{\infty}\times\R,\\
			\set{(1,0),(0,-1)},&\text{if }(x_i,y_i)\in\R\times\set{\infty},\\
			\set{(-1,0),(0,-1)},&\text{if }(x_i,y_i)=(\infty,\infty),
		\end{cases}
	\end{equation}
and, for \(0<\epsilon<1\), set
	\begin{equation} \label{eq:D_B_i}
		D_{B_i}(\epsilon)\defeq
		\cl\set[\big]{(x,y)\in(\R\setminus\set{0})^2:
			|x|^{b_1}|y|^{b_2}\le\epsilon\text{ for all }\fb=(b_1,b_2)\in B_i}.
	\end{equation}
The set \(D_{B_i}(\epsilon)\) is the region \(D_{B_i,\bC}\) of \Cref{def:domain} with \(C_\fb=\epsilon\) for every \(\fb\in B_i\). We define the open neighborhood
	\[
		N\paren[\big]{(x_i,y_i),\epsilon}\defeq
		\begin{cases}
			\set{(x,y)\in\R^2:|x-x_i|<\epsilon,\ |y-y_i|<\epsilon},
				&\text{if }(x_i,y_i)\in\R^2,\\
			\set{(x,y)\in\R^2:|x|>1/\epsilon,\ |y-y_i|<\epsilon},
				&\text{if }(x_i,y_i)\in\set{\infty}\times\R,\\
			\set{(x,y)\in\R^2:|x-x_i|<\epsilon,\ |y|>1/\epsilon},
				&\text{if }(x_i,y_i)\in\R\times\set{\infty},\\
			\set{(x,y)\in\R^2:|x|>1/\epsilon,\ |y|>1/\epsilon},
				&\text{if }(x_i,y_i)=(\infty,\infty).
		\end{cases}
	\]
Under the translation \(\tau_{(x_i,y_i)}\) in \eqref{eq:translation}, the closure of this neighborhood pulls back to an adapted region of \Cref{def:domain}, that is, \(\set[\big]{(x,y):\tau_{(x_i,y_i)}(x,y)\in\cl N((x_i,y_i),\epsilon)}=D_{B_i}(\epsilon)\), where \(B_i\) is given by \eqref{eq:B_i}.

By compactness of \((\R^*)^2\), we can choose a finite set \(\cB=\cB(P)\) and sufficiently small numbers \(\epsilon_i>0\) such that
	\begin{equation} \label{eq:finite_localization}
		\R^2=\bigcup_{(x_i,y_i)\in\cB}
			N\paren[\big]{(x_i,y_i),\epsilon_i/16}.
	\end{equation}
We then choose a nonnegative smooth partition of unity \(\set{\psi_{N((x_i,y_i),\epsilon_i)}}_{(x_i,y_i)\in\cB}\), where each \(\psi_{N((x_i,y_i),\epsilon_i)}\) is supported in \(N((x_i,y_i),\epsilon_i)\). For every \(\lambda>0\), the partition of unity gives the decomposition
	\begin{equation} \label{eq:T_localized_decomposition}
		\cT^\lambda
		=\sum_{(x_i,y_i)\in\cB}\cT^\lambda_{(x_i,y_i)},
		\quad \text{where } 
		\cT^\lambda_{(x_i,y_i)}f(x)
		\defeq\int_\R\ee^{\ii\lambda P(x,y)}
			\psi_{N((x_i,y_i),\epsilon_i)}(x,y)f(y)\dy
	\end{equation}
for \(f\in\cS(\R)\). Here \(\cB\) contains both finite points in \(\R^2\) and points at infinity in \((\R^*)^2\setminus\R^2\).

\subsubsection{Reduction to two regions at infinity} \label{subsubsec:reduction}

At each finite point \((x_i,y_i)\in\cB\cap\R^2\), \Cref{thm:PS@intro} applies to \(\cT^\lambda_{(x_i,y_i)}\) in \eqref{eq:T_localized_decomposition} after a translation. It remains to estimate \(\cT^\lambda_{(x_i,y_i)}\) at each point at infinity \((x_i,y_i)\in\cB\setminus\R^2\). If \((x_i,y_i)\in\R\times\set{\infty}\), the formal adjoint of \(\cT^\lambda_{(x_i,y_i)}\) is
	\[
		(\cT^\lambda_{(x_i,y_i)})^*f(x)
		=\int_\R\ee^{-\ii\lambda P(y,x)}
			\psi_{N((x_i,y_i),\epsilon_i)}(y,x)f(y)\dy,
	\]
and satisfies \(\norm[\big]{\cT^\lambda_{(x_i,y_i)}}_{\op}=\norm[\big]{(\cT^\lambda_{(x_i,y_i)})^*}_{\op}\). Moreover, the cutoff \((x,y)\mapsto\psi_{N((x_i,y_i),\epsilon_i)}(y,x)\) is supported in \(N\paren[\big]{(y_i,x_i),\epsilon_i}\), with \((y_i,x_i)\in\set{\infty}\times\R\). Renaming \((y_i,x_i)\) as \((x_i,y_i)\), we reduce the estimates to operators of the form \eqref{eq:T_localized_decomposition} at points \((x_i,y_i)\in\set{\infty}\times\R^*\), with the phase \(P(x,y)\) or \(P(y,x)\) up to sign.

For \((x_i,y_i)\in\set{\infty}\times\R^*\) and the phase \(P(x,y)\), we split the kernel into the parts on \(\set{x>0}\) and \(\set{x<0}\). On \(\set{x<0}\), the change of variables \(x\mapsto-x\) gives the phase \(P(-x,y)\) and the cutoff \(\psi_{N((x_i,y_i),\epsilon_i)}(-x,y)\) on \(\set{x>0}\). Applying the same argument to \(P(y,x)\), we reduce the estimates to \(x>0\) for the four polynomials
	\begin{equation} \label{eq:four_polynomials}
		P(x,y),\qquad P(-x,y),\qquad P(y,x),\qquad P(y,-x).
	\end{equation}

Finally, for \((x_i,y_i)\in\set{\infty}\times\R^*\), the translation \(\tau_{(x_i,y_i)}\) in \eqref{eq:translation} is
	\[
		\tau_{(x_i,y_i)}(x,y)=
		\begin{cases}
			(x,\, y+y_i),&\text{if }(x_i,y_i)\in\set{\infty}\times\R,\\
			(x,\, y),&\text{if }(x_i,y_i)=(\infty,\infty).
		\end{cases}
	\]
For each polynomial in \eqref{eq:four_polynomials}, composing the corresponding cutoff restricted to \(\set{x>0}\) with \(\tau_{(x_i,y_i)}\) gives a smooth cutoff supported in \(D_{B_i}(\epsilon_i)\cap\set{x>0}\).

Hence, to bound \(\norm[\big]{\cT^\lambda_{(x_i,y_i)}}_{\op}\) at the points at infinity, it suffices to bound the operator norm of
	\begin{equation} \label{eq:T_nbhd}
		T^\lambda_\infty f(x)\defeq\int_\R\ee^{\ii\lambda P(x,y)}
			\psi_\infty(x,y)f(y)\dy,
		\quad\text{with }\supp\psi_\infty\subset D_B(\epsilon)\cap\set{x>0}.
	\end{equation}
Here \(P\) now denotes one of the polynomials in \eqref{eq:four_polynomials} composed with \(\tau_{(x_i,y_i)}\), \(\psi_\infty\) the corresponding cutoff above, \(\epsilon=\epsilon_i\), and \(B=B_i\). By \eqref{eq:B_i},
	\begin{equation} \label{eq:model_B}
		B=
		\begin{cases}
			\set{(-1,0),(0,1)},&\text{at }(\infty,0),\\
			\set{(-1,0),(0,-1)},&\text{at }(\infty,\infty),
		\end{cases}
	\end{equation}
so that
	\[
		D_B(\epsilon)\cap\set{x>0}=
		\begin{cases}
			\set{(x,y):x\ge1/\epsilon,\ |y|\le\epsilon},&\text{at }(\infty,0),\\
			\set{(x,y):x\ge1/\epsilon,\ |y|\ge1/\epsilon},&\text{at }(\infty,\infty).
		\end{cases}
	\]
For the rest of this subsection and throughout the proof of \Cref{thm:resolution}, we consider \(T^\lambda_\infty\) in \eqref{eq:T_nbhd} with either choice of \(B\) in \eqref{eq:model_B}.

\subsubsection{Resolution at infinity} \label{subsubsec:resolution_at_infinity}

In \Cref{thm:Puiseux_factorizations}, we factor \(P_{xy}\) in a neighborhood of \((\infty,0)\) or \((\infty,\infty)\), according to the choice of \(B\) in \eqref{eq:model_B}, as
	\begin{equation} \label{eq:puiseux_factorization@intro}
		P_{xy}(x,y)=U(x,y)x^My^N
		\prod_{\gamma\in\cR}\paren[\big]{y-\gamma(x)}^{k_\gamma},
	\end{equation}
where \(U\) is nonvanishing and \(\cR\) is a finite family of distinct nonzero convergent Puiseux series in \(x^{-1}\) with complex coefficients. As \(x\toinf\), every \(\gamma\in\cR\) satisfies \(|\gamma(x)|\to0\) at \((\infty,0)\) and \(|\gamma(x)|\toinf\) at \((\infty,\infty)\). We write
	\[
		\gamma(x)=\sum_s c_s(\gamma)x^{\beta_s(\gamma)},
		\quad\text{where }c_s(\gamma)\neq0
		\text{ and }\beta_1(\gamma)>\beta_2(\gamma)>\dotsb.
	\]
For each \(\gamma\in\cR\), define
	\[
		\gamma_\R(x)\defeq
		\sum_{s:\,c_1(\gamma),\dotsc,c_s(\gamma)\in\R}
			c_s(\gamma)x^{\beta_s(\gamma)}
		\quad\text{and}\quad
		\cR_\R\defeq\set{\gamma_\R:\gamma\in\cR}\setminus\set{0}.
	\]
Thus \(\gamma_\R\) is the initial part preceding the first term with a nonreal coefficient, or all of \(\gamma\) if every coefficient of \(\gamma\) is real. We write the distinct members of \(\cR_\R\) as \(\gamma_\nu\). We denote the sum of the first \(t\) terms of a series by \([\cdot]_{\le t}\), with \([\cdot]_{\le0}=0\).

The construction in \Cref{def:descending_chains} yields \emph{clusters} \(\cR_{\nu_1\dotsb\nu_t}\) with representatives \(\gamma_{\nu_t}\in\cR_{\nu_1\dotsb\nu_t}\). Every member \(\gamma_\nu\) of \(\cR_{\nu_1\dotsb\nu_t}\) has at least \(t\) terms and satisfies
	\[
		[\gamma_\nu]_{\le t}=[\gamma_{\nu_t}]_{\le t}.
	\]
We do not subdivide a cluster \(\cR_{\nu_1\dotsb\nu_t}\) that is a singleton. Starting from \(\cR_0\defeq\cR_\R\), which we also call a cluster, we obtain \emph{descending chains of \(P_{xy}\)}
	\[
		\fR[\nu_1\dotsb\nu_t]
		\defeq\set[\big]{\cR_0\supseteq\cR_{\nu_1}
			\supseteq\cR_{\nu_1\nu_2}\supseteq\dotsb
			\supseteq\cR_{\nu_1\dotsb\nu_t}},
	\]
in which each cluster is a subcluster of the preceding cluster. We denote the family of all such chains by
	\begin{equation} \label{eq:chain_family}
		\mathcal{DC}(\cR_\R)\defeq
		\set[\big]{\fR[0]}\cup
		\set[\big]{\fR[\nu_1\dotsb\nu_t]:t\ge1\text{ and }\cR_{\nu_1\dotsb\nu_t}\text{ is a cluster}},
	\end{equation}
where \(\fR[0]\defeq\set{\cR_0}\). A chain is \emph{nontrivial} if it is not \(\fR[0]\), and \emph{maximal} if it cannot be extended. Since every cluster with at least two members has subclusters, every maximal chain ends at a singleton when \(\cR_\R\neq\emptyset\).

\Def{Adapted coordinates}{\label{def:adapted_coordinates}
Let \(\cR_{\nu_1\dotsb\nu_t}\) be a cluster with \(t\ge1\). We define the \emph{quasi-translation} associated with \(\cR_{\nu_1\dotsb\nu_t}\) by
	\begin{equation} \label{eq:adapted_coordinate}
		\Phi_{\nu_1\dotsb\nu_t}(x,y)
		\defeq
		\begin{cases}
			(x,y-\gamma_{\nu_t}(x)),
				&\text{if }\cR_{\nu_1\dotsb\nu_t}
					=\set{\gamma_{\nu_t}},\\
			(x,y-[\gamma_{\nu_t}]_{\le t}(x)),
				&\text{otherwise},
		\end{cases}
	\end{equation}
for \(x\ge1/\epsilon\) and \(y\in\R\), where \(\epsilon>0\) is sufficiently small. Then \(\Phi_{\nu_1\dotsb\nu_t}\) is a diffeomorphism of \(\set{(x,y):x\ge1/\epsilon}\) onto itself, and we call
	\[
		(x,Y)=\Phi_{\nu_1\dotsb\nu_t}(x,y)
	\]
the \emph{adapted coordinates} of \(\cR_{\nu_1\dotsb\nu_t}\).
}

Since \(\cR_\R=\set{\gamma_\R:\gamma\in\cR}\setminus\set{0}\) is finite and two distinct series share only finitely many initial terms, the lengths of the descending chains are bounded in terms of \(\cR_\R\). Hence the family \(\mathcal{DC}(\cR_\R)\) of descending chains in \eqref{eq:chain_family} is finite; see \Cref{subsec:descending_chains}. Using the finitely many descending chains and the adapted coordinates of the clusters in these chains, we resolve the singularities of \(P_{xy}\) near \((\infty,0)\) and \((\infty,\infty)\) as follows.

\begin{main}[Resolution of singularities at infinity] \label{thm:resolution}
Let \(P\in\R[x,y]\) satisfy \(P_{xy}\not\equiv0\), and let \(B=\set{(-1,0),(0,1)}\) or \(B=\set{(-1,0),(0,-1)}\) as in \eqref{eq:model_B}. Let \(\mathcal{DC}(\cR_\R)\) be the finite family \eqref{eq:chain_family} of descending chains of \(P_{xy}\) at the corresponding point at infinity, \((\infty,0)\) or \((\infty,\infty)\), respectively. For every sufficiently small \(\epsilon>0\), there exist a smooth function \(\Psi_0\) on \(\set{x>0}\) and, for each nontrivial chain \(\fR[\nu_1\dotsb\nu_t]\in\mathcal{DC}(\cR_\R)\), a smooth function \(\Psi_{\nu_1\dotsb\nu_t}\) on \(\set{x>0}\), forming a finite partition of unity
	\begin{equation} \label{eq:resolution_partition}
		1=\Psi_0+\sum_{\substack{\fR[\nu_1\dotsb\nu_t]\in\mathcal{DC}(\cR_\R)\\{}[\nu_1\dotsb\nu_t]\neq[0]}}\Psi_{\nu_1\dotsb\nu_t}
		\quad\text{on }\set{(x,y)\in\R^2:x\ge1/\epsilon}.
	\end{equation}
Consequently, for every smooth cutoff \(\psi_\infty\) supported in \(D_B(\epsilon)\cap\set{x>0}\) and every \(\lambda>0\), the operator \(T^\lambda_\infty\) of the form \eqref{eq:T_nbhd} decomposes in the original coordinates \((x,y)\) as the finite sum
	\begin{equation} \label{eq:resolution_decomposition}
		T^\lambda_\infty
		=T^\lambda_0
		+\sum_{\substack{\fR[\nu_1\dotsb\nu_t]\in\mathcal{DC}(\cR_\R)\\{}[\nu_1\dotsb\nu_t]\neq[0]}}
			T^\lambda_{\nu_1\dotsb\nu_t},
	\end{equation}
where, for \(f\in\cS(\R)\),
	\[
		\begin{aligned}
			T^\lambda_0f(x)
			&\defeq\int_\R\ee^{\ii\lambda P(x,y)}
				\psi_\infty(x,y)\Psi_0(x,y)f(y)\dy,\\
			T^\lambda_{\nu_1\dotsb\nu_t}f(x)
			&\defeq\int_\R\ee^{\ii\lambda P(x,y)}
				\psi_\infty(x,y)\Psi_{\nu_1\dotsb\nu_t}(x,y)f(y)\dy.
		\end{aligned}
	\]
Moreover, the partition \eqref{eq:resolution_partition} has the following properties.
	\begin{enumerate}[label=\rm(R\arabic*)]
		\item \label{item:resolution_regions}
			\textup{(Preservation of adapted regions)} For every nontrivial chain \(\fR[\nu_1\dotsb\nu_t]\in\mathcal{DC}(\cR_\R)\), in the adapted coordinates \((x,Y)=\Phi_{\nu_1\dotsb\nu_t}(x,y)\) of \Cref{def:adapted_coordinates},
				\begin{equation} \label{eq:resolution_regions}
					\supp\paren[\big]{\Psi_{\nu_1\dotsb\nu_t}\circ\Phi_{\nu_1\dotsb\nu_t}^{-1}}\cap\set{x\ge1/\epsilon}
					\subset D_{B_{\nu_1\dotsb\nu_t}},
				\end{equation}
			where \(B_{\nu_1\dotsb\nu_t}\defeq\set[\big]{(-1,0),\ (-\beta_t(\gamma_{\nu_t}),1)}\). Here
				\[
					D_{B_{\nu_1\dotsb\nu_t}}
					=\set[\big]{(x,Y):|x|\ge1,\ |Y|\le|x|^{\beta_t(\gamma_{\nu_t})}}
				\]
			is the region \(D_B\) of \Cref{def:domain}.
		\item \label{item:resolution_comparable}
			\textup{(Normal crossing)} The Hessian \(P_{xy}\) is normal crossing on \(\supp\Psi_0\cap D_B(\epsilon)\). For every nontrivial chain \(\fR[\nu_1\dotsb\nu_t]\in\mathcal{DC}(\cR_\R)\), the resolved Hessian \(P_{xy}\circ\Phi_{\nu_1\dotsb\nu_t}^{-1}\) is normal crossing on \(\supp\paren[\big]{\Psi_{\nu_1\dotsb\nu_t}\circ\Phi_{\nu_1\dotsb\nu_t}^{-1}}\cap\set{x\ge1/\epsilon}\), in the sense of \Cref{def:normal_crossing}.
	\end{enumerate}
\end{main}

Along a chain \(\fR[\nu_1\dotsb\nu_t]=\set{\cR_0\supseteq\cR_{\nu_1}\supseteq\cR_{\nu_1\nu_2}\supseteq\dotsb\supseteq\cR_{\nu_1\dotsb\nu_t}}\), \Cref{thm:resolution}\,\ref{item:resolution_regions} gives, in the adapted coordinates \((x,Y)\) of each cluster,
	\[
		\begin{gathered}
			\text{the kernel of }T^\lambda_{\nu_1}\text{ is supported in }D_{B_{\nu_1}},
			\text{ where }B_{\nu_1}=\set[\big]{(-1,0),\ (-\beta_1(\gamma_{\nu_1}),1)},\\
			\text{the kernel of }T^\lambda_{\nu_1\nu_2}\text{ is supported in }D_{B_{\nu_1\nu_2}},
			\text{ where }B_{\nu_1\nu_2}=\set[\big]{(-1,0),\ (-\beta_2(\gamma_{\nu_2}),1)},\\
			\vdots\\
			\text{the kernel of }T^\lambda_{\nu_1\dotsb\nu_t}\text{ is supported in }D_{B_{\nu_1\dotsb\nu_t}},
			\text{ where }B_{\nu_1\dotsb\nu_t}=\set[\big]{(-1,0),\ (-\beta_t(\gamma_{\nu_t}),1)}.
		\end{gathered}
	\]
These regions all have the form \(D_B\) of \Cref{def:domain}. Hence, at each cluster \(\cR_{\nu_1\dotsb\nu_t}\), \Cref{def:NP} gives the Newton polygon
	\[
		\bN\paren[\big]{P_{xy}\circ\Phi_{\nu_1\dotsb\nu_t}^{-1},\,D_{B_{\nu_1\dotsb\nu_t}}}
	\]
of the resolved Hessian, adapted to the region of the piece.

\subsection{Newton pairs and sharp estimates} \label{subsec:main_results}

We return to the original polynomial \(P\) in \eqref{eq:T_glo} and construct, from the finite set \(\cB\) in \eqref{eq:finite_localization}, a finite family of Newton pairs of \(P\). As in \cite{KK}, we use two estimates on an axis-parallel box \(Q\) of side lengths \(\Delta x\) and \(\Delta y\):
	\[
		\begin{aligned}
			&\text{the oscillatory estimate of order}&&(\lambda\inf_Q\abs{P_{xy}})^{-1/2},\\
			&\text{the size estimate of order}&&(\Delta x\Delta y)^{1/2}.
		\end{aligned}
	\]
The polygon \(\P\) of a Newton pair \((\P,\bv)\) determines the Hessian scale in the oscillatory estimate, and the vector \(\bv\) records the area scale in the size estimate.

\Def{Newton pairs}{\label{def:newton_family}
Let \(\cB\) be the finite set in \eqref{eq:finite_localization}, and let \(\tau_{(x_i,y_i)}\) and \(B_i\) be as in \eqref{eq:translation} and \eqref{eq:B_i}, respectively. We denote by \(\fN_\cB(P)\) the finite family of all \emph{Newton pairs} defined below that occur at points of \(\cB\), with each of the polynomials in \eqref{eq:four_polynomials} in place of \(P\).
\begin{enumerate}[label=\rm(\roman*)]
	\item \label{item:pairs_finite}
		At a finite point \((x_i,y_i)\in\R^2\), the Newton pair is \(\paren[\big]{\P_\loc(x_i,y_i),\bv_\loc}\), where
			\[
				\P_\loc(x_i,y_i)\defeq\bN\paren[\big]{P_{xy}\circ\tau_{(x_i,y_i)},\,D_{B_i}},
				\qquad \bv_\loc\defeq(1,1).
			\]
		Here \(B_i=\set{(1,0),(0,1)}\), and \(\P_\loc(x_i,y_i)\) is the local Newton polygon \eqref{eq:local_newton_polygon} of \(P_{xy}\circ\tau_{(x_i,y_i)}\).
	\item \label{item:pairs_infinity}
		At a point at infinity \((x_i,y_i)\in\set{\infty}\times\R^*\), consider the phase \(P\circ\tau_{(x_i,y_i)}\) and take \(B=B_i\). Let the clusters, the quasi-translations \(\Phi_{\nu_1\dotsb\nu_t}\), and the regions \(D_{B_{\nu_1\dotsb\nu_t}}\) be as in \Cref{def:descending_chains}, \eqref{eq:adapted_coordinate}, and \eqref{eq:resolution_regions}, respectively. The Newton pair of \(\cR_0\) is \((\P_0,\bv_0)\), where
			\[
				\P_0\defeq\bN\paren[\big]{P_{xy}\circ\tau_{(x_i,y_i)},\,D_{B_i}},
				\qquad \bv_0\defeq(1,1).
			\]
		The Newton pair of each cluster \(\cR_{\nu_1\dotsb\nu_t}\) with \(t\ge1\) is \((\P_{\nu_1\dotsb\nu_t},\bv_{\nu_1\dotsb\nu_t})\), where
			\[
				\P_{\nu_1\dotsb\nu_t}
				\defeq\bN\paren[\big]{
					P_{xy}\circ\tau_{(x_i,y_i)}\circ\Phi_{\nu_1\dotsb\nu_t}^{-1},
					\,D_{B_{\nu_1\dotsb\nu_t}}},
				\qquad
				\bv_{\nu_1\dotsb\nu_t}
				\defeq(1-\beta_1(\gamma_{\nu_t}),2).
			\]
\end{enumerate}
}

The family \(\fN_\cB(P)\) is finite because \(\cB\) is finite and there are only finitely many clusters at each point at infinity. Let \(\fN(P)\) denote the family of all Newton pairs of \(P\) defined in \Cref{def:newton_family}, taken over all points of \(\R^2\cup(\set{\infty}\times\R^*)\) and all clusters. If the numbers \(\epsilon_i\) in \eqref{eq:finite_localization} are sufficiently small, then
	\begin{equation} \label{eq:newton_family}
		\fN_\cB(P)=\fN(P).
	\end{equation}
Thus \(\fN(P)\) is finite, and \(\fN_\cB(P)\) is determined by \(P\) alone; see \Cref{prop:newton_family}.

The intersections \(\P\cap\cone(\bv)\) for the Newton pairs \((\P,\bv)\in\fN(P)\) determine both the boundedness of \(\cT^\lambda\) in \eqref{eq:T_glo} and the sharp exponents.

\Def{Balancedness}{\label{def:balance}
A Newton pair \((\P,\bv)\) is \emph{balanced} if
	\[
		\P\cap\cone(\bv)\neq\emptyset,
	\]
and \emph{unbalanced} otherwise. The family \(\fN(P)\) of Newton pairs is \emph{balanced} if every Newton pair in \(\fN(P)\) is balanced, and \emph{unbalanced} if at least one Newton pair is unbalanced.
}
Our notion of balancedness is weaker than the balancedness condition in \cite[Definition~2.4]{Kim23}.

\Def{Newton distances}{\label{def:distance}
For a balanced Newton pair \((\P,\bv)\), the \emph{forward and backward Newton distances} \(\df(\P,\bv)\) and \(\db(\P,\bv)\) are the numbers satisfying
	\[
		\P\cap\cone(\bv)
		=\bracket[\big]{\df(\P,\bv),\db(\P,\bv)}\bv,
	\]
with the convention \(\db(\P,\bv)=+\infty\) when the intersection is unbounded. If \(\fN(P)\) is balanced, the \emph{global Newton distances} are
	\begin{equation} \label{eq:global_newton_distances}
		\df(P)\defeq\max_{(\P,\bv)\in\fN(P)}\df(\P,\bv),
		\qquad
		\db(P)\defeq\min_{(\P,\bv)\in\fN(P)}\db(\P,\bv).
	\end{equation}
}

\Rmk{}{\label{rmk:distances_finite}
At a finite point, the Newton pair \((\P_\loc,\bv_\loc)\) is always balanced by \eqref{eq:local_newton_distance}, and \(\db(\P_\loc,\bv_\loc)=+\infty\). At a point at infinity, a Newton pair may be unbalanced. At \((\infty,\infty)\), however, the Newton pair \((\P_0,\bv_0)\) is always balanced: \eqref{eq:B_i} gives \(B_i=\set{(-1,0),\allowbreak(0,-1)}\), so \(\bm0\in\P_0\cap\cone(\bv_0)\). Moreover, \(\P_0\subset\set{\fp\in\R^2:p_1+p_2\le\deg P_{xy}}\) and \(\bv_0=(1,1)\), so \(\db(\P_0,\bv_0)\le(\deg P_{xy})/2\). Hence, if \(\fN(P)\) is balanced, then \(\db(P)<\infty\), and \(\df(P)<\infty\) because \(\fN(P)\) is finite.
}

With balancedness and the global Newton distances \eqref{eq:global_newton_distances}, we state our second main theorem.

\begin{main}[Global \(L^2\)-boundedness and sharp estimates]\label{thm:main}
Let \(P\in\R[x,y]\) satisfy \(P_{xy}\not\equiv0\), and let \(\fN(P)\) be the family of Newton pairs in \eqref{eq:newton_family}. For the operator \(\cT^\lambda\) defined in \eqref{eq:T_glo}, the following dichotomy holds.
\begin{enumerate}[label=\rm(\Alph*)]
	\item
		If \(\fN(P)\) is balanced, then \(\cT^\lambda\) extends to a bounded operator on \(L^2(\R)\) for every \(\lambda>0\). Moreover, there exists a constant \(C_P>0\), depending only on \(P\), such that the operator norm \(\norm{\cT^\lambda}_{\op}\) on \(L^2(\R)\) satisfies
			\[
				\norm{\cT^\lambda}_{\op}
				\le
				\begin{cases}
					C_P\lambda^{-\frac{1}{2(\df(P)+1)}}, & \text{if }\lambda\ge1,\\[1ex]
					C_P\lambda^{-\frac{1}{2(\db(P)+1)}}, & \text{if }0<\lambda<1.
				\end{cases}
			\]
		Here, \(\df(P)\) and \(\db(P)\) are defined as in \eqref{eq:global_newton_distances}. These bounds are sharp: the corresponding reverse inequalities hold with a positive constant depending only on \(P\).
	\item
		If \(\fN(P)\) is unbalanced, then, for every \(\lambda>0\),
			\[
				\sup_{0\neq f\in\cS(\R)}
				\frac{\norm{\cT^\lambda f}_2}{\norm{f}_2}
				=+\infty.
			\]
\end{enumerate}
\end{main}

\subsection{Relation to the quasi-homogeneous case and an example} \label{subsec:qh_case}

The framework of Newton pairs, balancedness, and the forward and backward Newton distances comes from \cite{KK}, which treats quasi-homogeneous phases. When \(P\) is quasi-homogeneous, the members of \(\cR_\R\) are monomials \(cx^\beta\). Distinct members of \(\cR_\R\) have distinct first terms, so every nontrivial maximal chain has the form \(\fR[\nu_1]\), and a single shear along each curve \(y=cx^\beta\) makes the Hessian normal crossing. In this case, \Cref{thm:main} recovers the boundedness criterion and the sharp estimates of \cite{KK}.

For a general polynomial, distinct members of \(\cR_\R\) may share one or more initial terms, so several shears may be needed along a maximal chain. Along such a chain, the Newton polygon \(\P_{\nu_1\dotsb\nu_t}\) may change at each step, while the vector \(\bv_{\nu_1\dotsb\nu_t}\) remains the same for \(t\ge1\). Accordingly, both the boundedness criterion and the sharp estimates in \Cref{thm:main} involve the Newton pairs at every step of the chain. In particular, the Newton pair \(\paren{\P_{\nu_1\dotsb\nu_t}, \bv_{\nu_1\dotsb\nu_t}}\) of a cluster \(\cR_{\nu_1\dotsb\nu_t}\) with \(t\ge2\) may determine a sharp exponent or may be unbalanced even if all preceding Newton pairs in the chain are balanced. The following example illustrates the unbalanced case.

\Ex{}{\label{ex:intro}
Consider a polynomial phase \(P\) with Hessian
	\[
		P_{xy}(x,y)=xy\paren[\big]{(xy^2-1)^3-xy^3}.
	\]
At \((\infty,0)\), let \(\gamma_1\) be the positive root of \(P_{xy}\) and \(\gamma_2\) the common real initial part of the two nonreal roots with positive leading coefficient. Then
	\[
		\gamma_1(x)=x^{-1/2}+\frac12x^{-2/3}+O(x^{-5/6}),
		\qquad
		\gamma_2(x)=x^{-1/2}.
	\]
Hence the descending chain with first term \(x^{-1/2}\) is
	\[
		\cR_0\supseteq\cR_1=\set{\gamma_1,\gamma_2}
		\supseteq\cR_{11}=\set{\gamma_1}.
	\]
At every finite point, the Newton pair \((\P_\loc,\bv_\loc)\) is balanced. At every point at infinity, the Newton pairs \((\P_0,\bv_0)\) and \((\P_{\nu_1},\bv_{\nu_1})\) in \(\fN(P)\) are also balanced. For \(\cR_{11}\) at \((\infty,0)\), however, we have
	\[
		\P_{11}=\paren[\big]{\tfrac23,1}
			+\cone\set[\Big]{(-1,0),\paren[\big]{\tfrac23,1}},
		\qquad
		\bv_{11}=\paren[\big]{\tfrac32,2},
	\]
so that \(\P_{11}\cap\cone(\bv_{11})=\emptyset\). By \Cref{thm:main}, the operator \(\cT^\lambda\) has no bounded extension to \(L^2(\R)\) for any \(\lambda>0\). We give the computations in \Cref{app:example}.
}

\subsection{Further related work} \label{subsec:related_work}

\paragraph{Global estimates.}
H\"ormander \cite{Hor73} proved the sharp local \(L^2\) decay estimate for nondegenerate phases. Asada and Fujiwara \cite{AF78}, and later Ruzhansky and Sugimoto \cite{RS06}, established global \(L^2\)-boundedness under global nondegeneracy conditions and suitable derivative bounds. Phong and Stein \cite{PS92,PS94} studied polynomial phases and homogeneous models. For a homogeneous phase of degree \(n\), Phong and Stein observed that the local \(L^2\) decay estimate of order \(\lambda^{-1/n}\) is equivalent by scaling to global \(L^2\)-boundedness with amplitude \(1\) \cite[Remark~2.1]{PS94}.

For oscillatory singular integral operators with Calder\'on--Zygmund kernels, Ricci and Stein \cite{RicSte87} proved \(L^p\) bounds for \(1<p<\infty\) that depend on the polynomial phase only through the degree of the polynomial. For operators with amplitude \(1\), Shi and Yan \cite{SY17} characterized \(L^p\)-boundedness for phases \(S(x^{m_1},y^{m_2})\), where \(S\) is a homogeneous polynomial and \(m_1,m_2\) are positive integers.

\paragraph{\(L^p\) estimates and higher dimensions.}
In one dimension, Yang \cite{Yan04} proved sharp endpoint \(L^p\) estimates for certain homogeneous polynomial phases. For real-analytic phases, Xiao \cite{Xia17} proved endpoint estimates, and Shi, Xu, and Yan \cite{SXY19} proved damping estimates. In higher dimensions, Tang \cite{Tan06} studied decay rates for homogeneous phases in \(1+2\) dimensions. Greenleaf, Pramanik, and Tang \cite{GPT07} treated homogeneous polynomial phases in several variables under genericity assumptions, and Xu and Yan \cite{XY19} proved \(L^p\) decay estimates for certain homogeneous polynomial phases. Xu \cite{Xu26} recently determined the optimal power of \(\lambda\) in the local \(L^2\) decay, with a possible logarithmic loss in the upper bound, for \((2+1)\)-dimensional operators with phase \(Q(x,y)t^k\), where \(Q\) is real analytic.

\paragraph{Degenerate canonical relations.}
Oscillatory integral operators with degenerate phases are closely related to Fourier integral operators with degenerate canonical relations. Pan and Sogge \cite{PanSog90} treated canonical relations whose two projections are folds, and Greenleaf and Seeger \cite{GS94} treated canonical relations with one projection a fold. Seeger \cite{See93} studied finite-type degeneracies in the plane, and Cuccagna \cite{Cuc97} proved \(L^2\) estimates for averaging operators with two-sided \(k\)-fold singularities. Greenleaf and Seeger also studied cusp singularities \cite{GS98} and other low-order degeneracies \cite{GS02b}; see the survey \cite{GS02a}. Christ, Nagel, Stein, and Wainger \cite{CNSW99} studied singular and maximal Radon transforms under finite-type hypotheses.

\paragraph{Scalar and weighted integrals.}
Varchenko \cite{Var76} described the decay of scalar oscillatory integrals by the Newton polyhedron of the phase under a nondegeneracy condition, and Vassiliev \cite{Vas77} used Newton diagrams to study the asymptotic behavior of exponential integrals. Phong, Stein, and Sturm \cite{PSS01} applied Newton polyhedra to multilinear level set operators, and Greenblatt \cite{Gre10} related the decay of scalar oscillatory integrals and the growth of sublevel sets to Newton polyhedra. Carbery, Christ, and Wright \cite{CCW99} proved uniform sublevel set and van der Corput estimates. Cluckers and Miller \cite{CM16} obtained decay bounds for oscillatory integrals with integrable constructible amplitudes and globally subanalytic phases satisfying the hyperplane condition. For multiple Hilbert transforms associated with polynomials, the second author \cite{Kim15} adapted Newton polyhedra to the domain of integration and decomposed the operators according to the dual faces of these polyhedra. For scalar oscillatory integrals and sublevel sets over global domains, the second author \cite{Kim23} extended this construction to more general domains of integration and introduced the forward and backward Newton distances along the diagonal.

Cho, Kamimoto, and Nose \cite{CKN13} and Kamimoto and Nose \cite{KN16} studied how the decay of local weighted scalar oscillatory integrals depends on the Newton polyhedra of the phase and the weight. For a monomial weight \(x^ay^b\), the weight determines the direction \((1+a,1+b)\) along which the Newton distance is measured. In our setting, the area scale in the size estimate determines the direction \(\bv\) in \Cref{def:distance}. For damped and weighted oscillatory integral operators, see \cite{PS98,PY05}.

\paragraph{Resolution in the local theory.}
Our resolution at infinity draws on several ideas from the local theory. Phong and Stein \cite{PS97} decomposed the Puiseux roots of the Hessian into clusters. Rychkov \cite{Ryc01} used anisotropic Whitney rectangles with aspect ratios determined by the slopes of the branches of \(\set{S_{xy}=0}\). Greenblatt \cite{Gre04} developed a direct method for resolving the singularities of real-analytic functions of two variables and applied the method to oscillatory integral operators with real-analytic phases. For smooth phases, Greenblatt \cite{Gre05} proved sharp \(L^2\) estimates with a simpler resolution scheme. Collins, Greenleaf, and Pramanik \cite{CGP13} developed a resolution procedure in higher dimensions.

Phong, Stein, and Sturm \cite{PSS99} constructed adapted coordinates for real-analytic functions of two variables, and Ikromov and M\"uller \cite{IM11} treated both real-analytic and smooth functions of finite type; see also \cite{IM16}. In the real-analytic case, the shear follows a curve \(y=\psi(x)\), where \(\psi\) is either a root of the function or a partial sum of the Puiseux expansion of a root. In either case, \(\psi\) has only integer exponents. At infinity, we allow fractional exponents in the quasi-translations and retain a Newton polygon at each step of every descending chain.

\paragraph{Newton polygons at infinity.}
Newton polyhedra at infinity also arise in singularity theory. Under a nondegeneracy condition, Kouchnirenko \cite{Kou76} related the total Milnor number of a polynomial to its Newton polyhedron at infinity. Ishikawa, Nguyen, and Pham \cite{INP19} studied bifurcation sets at infinity for real polynomials of two variables using Newton polygons and successive toric modifications. In our setting, we decompose the operator by a partition of unity in the original coordinates instead of modifying the plane.

\subsection*{Idea of the proof and organization}

\paragraph{Idea of the proof.}
The principal geometric difficulty, as in \cite{KK}, is that the Hessian geometry and the operator estimates belong to different coordinate systems. Near a real zero curve at infinity, the Hessian becomes normal crossing in adapted coordinates, and these coordinates determine the adapted Newton polygon \(\P\). However, the size, oscillatory, and almost-orthogonality estimates all act on axis-parallel boxes in the original \((x,y)\)-coordinates. We bridge the two coordinate systems by covering strips along the curve with admissible boxes (\Cref{prop:admissible_box}), choosing each horizontal side so that the vertical variation of the curve matches the strip height. These boxes have bounded overlap, and the area scale of these boxes determines the vector \(\bv\) of the Newton pair \((\P,\bv)\).

For a general polynomial, distinct real initial parts of the Puiseux roots at infinity may share their first several terms, so a single shear need not make the Hessian normal crossing. In \Cref{thm:resolution}, we therefore decompose the operator at infinity along descending chains of clusters. The pieces are defined in the original coordinates, and on each piece the Hessian is normal crossing in the adapted coordinates of the corresponding cluster. Since the Newton pair at any step of a chain may rule out global boundedness or determine a sharp exponent, we retain a separate Newton polygon \(\P\) for each cluster. The vector \(\bv\), by contrast, stays fixed after \(\cR_0\), because all curves along a chain share the same leading term. In the quasi-homogeneous case, the Taylor support of the Hessian remains on a single line under the shear \cite[Lemma~2.1]{KK}. For a general polynomial, the Taylor support need not be collinear, and the Newton polygon may have several vertices even after a shear. We therefore partition the dual cone of each Newton polygon into the dual faces of the vertices. Along each chain, rigidity of supporting lines replaces collinearity: the Newton polygons of two consecutive clusters share a supporting line determined by the next Puiseux exponent, and both polygons touch that line above the horizontal axis (\Cref{lemma:rigidity}).

In the upper bounds, decomposing each cluster operator by the dual faces of \(\P\) introduces two difficulties beyond \cite{KK}. First, at an intermediate cluster, an admissible box may reach the curves of the subclusters, near which the cutoff of the cluster vanishes and the normal-crossing bound fails. Splitting the cutoff onto one side of each such curve keeps every horizontal segment joining two points of the same piece inside the normal-crossing region, by monotonicity of the boundary curves. Second, at a cluster after \(\cR_0\), a vertex on the horizontal axis causes blocks across many vertical scales to share the same Hessian size at a fixed \(x\)-scale, so we combine these blocks into a single strip instead of summing the blocks individually. When the cluster is intermediate, the combination requires the transition widths of the subcluster cutoffs to be at least comparable to the strip height, which follows from convexity and \Cref{lemma:rigidity}.

For the lower bounds and unboundedness, supporting lines of \(\P\) drive the construction of testing boxes (\Cref{lemma:testing_boxes}). In the balanced case, supporting lines through the endpoints of \(\P\cap\cone(\bv)\) yield boxes attaining the sharp high- and low-frequency rates. In the unbalanced case, the normal separating \(\P\) from \(\cone(\bv)\) is orthogonal to \(\bv\) and gives boxes of constant area, so we perturb this normal toward \(-\bv\) inside the dual cone. Stopping at the first unbalanced Newton pair along a chain keeps the separating normal in the interior of the dual cone, directly at \(\cR_0\) and by \Cref{cor:balanced_inheritance} (a consequence of \Cref{lemma:rigidity}) at any later cluster. A small perturbation then yields boxes \(Q_\alpha\) with \(|Q_\alpha|\to\infty\) and \(\lambda|Q_\alpha|\sup_{Q_\alpha}|P_{xy}|\to0\) as \(\alpha\to\infty\), so \Cref{lemma:box_test} shows that \(\cT^\lambda\) in \eqref{eq:T_glo} has no bounded extension to \(L^2(\R)\).

\paragraph{Organization of the paper.}
In \Cref{sec:resolutions}, we construct the cutoff decomposition at infinity and prove \Cref{thm:resolution}. In \Cref{sec:convex}, we first show that \(\fN_\cB(P)\) does not depend on the choice of \(\cB\). We then connect each operator in this decomposition to the corresponding Newton pair, describe the dual faces of the Newton polygons, and prove the rigidity of supporting lines along descending chains. In \Cref{sec:upper_bounds}, we prove the upper bounds for \(\cT^\lambda\) in \eqref{eq:T_glo}. In \Cref{sec:lower_bounds}, we prove the matching lower bounds in the balanced case and the unboundedness of \(\cT^\lambda\) in the unbalanced case. In \Cref{app:partition}, we construct the cutoffs of the finite localization. In \Cref{app:example}, we verify the assertions about the Newton pairs in \Cref{ex:intro}.

\paragraph{Notation.}
We write \(\R_{\ge 0}\) and \(\Z_{\ge 0}\) for the sets of nonnegative real numbers and nonnegative integers, respectively, and \(\R_{>0}\) for the set of positive real numbers.

For an integral operator \(T\) with a bounded kernel, initially defined on \(\cS(\R)\), we write
	\[
		\norm{T}_{\op}
		\defeq\sup_{\substack{f,g\in\cS(\R)\\ \norm{f}_2=\norm{g}_2=1}}
			\abs{\inn{Tf,g}},
	\]
allowing the value \(+\infty\).

We employ the following auxiliary cutoff functions:
	\begin{itemize}
		\item
			\(\psi \in \cC_0^\infty(\R)\) such that \(0 \le \psi \le 1\), \(\set{\psi>0} = (-1,1)\), and \(\set{\psi=1}=[-1/2, 1/2]\);
		\item
			\(\chi(t)=\psi(t/2)-\psi(t)\);
		\item
			\(\psi^c\defeq1-\psi\), so that \(\set{\psi^c=0}=[-1/2,1/2]\) and \(\set{\psi^c=1}=\R\setminus(-1,1)\).
	\end{itemize}
We allow slight modifications of \(\psi\) and \(\chi\) from line to line. For a set \(D\subset\R^2\), \(\psi_D\) denotes a smooth cutoff function supported in \(D\). For a set \(E\), \(\mathds{1}_E\) denotes the indicator function of \(E\).

For nonnegative quantities \(a\) and \(b\), we write \(a \lesssim b\) if \(a \le Cb\) for some constant \(C>0\). Unless otherwise stated, the implicit constants may depend on the phase \(P\) and the auxiliary cutoff functions, but are independent of the spatial variables \(x,y\), the parameter \(\lambda\), and all dyadic indices. The implicit constants may change from line to line. We write \(a \gtrsim b\) if \(b \lesssim a\), and \(a\approx b\) if both \(a \lesssim b\) and \(b \lesssim a\).


\section{Resolution of singularities at infinity} \label{sec:resolutions}

In this section, we prove \Cref{thm:resolution}. We construct the partition of unity \eqref{eq:resolution_partition},
	\[
		1=\Psi_0+\sum_{\substack{\fR[\nu_1\dotsb\nu_t]\in\mathcal{DC}(\cR_\R)\\{}[\nu_1\dotsb\nu_t]\neq[0]}}\Psi_{\nu_1\dotsb\nu_t}
		\quad\text{for }x\ge1/\epsilon,
	\]
such that the Hessian \(P_{xy}\) is normal crossing on \(\supp\Psi_0\cap D_B(\epsilon)\), and normal crossing on the support of each \(\Psi_{\nu_1\dotsb\nu_t}\) in the adapted coordinates of the cluster \(\cR_{\nu_1\dotsb\nu_t}\).

In \Cref{subsec:puiseux}, we prove the Puiseux factorization \eqref{eq:puiseux_factorization@intro} of \(P_{xy}\) near \((\infty,0)\) and \((\infty,\infty)\). In \Cref{subsec:descending_chains}, we organize the family \(\cR_\R\) of real initial parts into descending chains of clusters. In \Cref{subsec:cutoffs}, we attach a cutoff to each cluster and obtain the partition of unity. In \Cref{subsec:piece_hessian_scales}, we show that the Hessian is normal crossing on the support of each cutoff.

\subsection{Puiseux factorizations at infinity} \label{subsec:puiseux}

A nonzero \emph{convergent Puiseux series} in \(x^{-1}\) has the form
	\[
		\gamma(x)=\sum_{j=j_0}^\infty c_jx^{-j/q},
		\quad\text{where }q\in\N,\ j_0\in\Z,\text{ and }c_{j_0}\neq0,
	\]
and \(\sum_{j\ge j_0}c_js^j\) converges in a punctured neighborhood of \(s=0\). We evaluate fractional powers of positive \(x\) using their positive real values.

\Prop{Local Puiseux factorizations}{\label{thm:Puiseux_factorizations}
Let \(P\in\R[x,y]\) satisfy \(P_{xy}\not\equiv0\).
\begin{enumerate}[label=\rm(\roman*)]
	\item \label{item:factorization_near_infty_0}
		There exist \(0<\epsilon<1\), \(q\in\N\), \(M\in q^{-1}\Z\), \(N\in\Z_{\ge0}\), a finite family \(\cR\) of distinct nonzero convergent Puiseux series in \(x^{-1}\) with common denominator \(q\), multiplicities \(k_\gamma\in\N\) for \(\gamma\in\cR\), and a function \(U(x,y)\) such that
			\begin{equation} \label{eq:local_puiseux_factorization}
				P_{xy}(x,y)=U(x,y)x^My^N
				\prod_{\gamma\in\cR}\paren[\big]{y-\gamma(x)}^{k_\gamma}
				\quad\text{on }\set{(x,y)\in\R^2:x\ge1/\epsilon,\ |y|\le\epsilon}.
			\end{equation}
		Every \(\gamma\in\cR\) tends to \(0\) as \(x\toinf\), and the factor \(U\) is the sum of a convergent power series in \((x^{-1/q},y)\) with nonzero constant term.
	\item \label{item:factorization_near_infty_infty}
		There exist \(\epsilon\), \(q\), \(M\), \(N\), \(\cR\), and \(k_\gamma\) as in \textup{(i)}, and a function \(U(x,y)\), such that the factorization \eqref{eq:local_puiseux_factorization} holds on \(\set{(x,y)\in\R^2:x\ge1/\epsilon,\ |y|\ge1/\epsilon}\). Every \(\gamma\in\cR\) satisfies \(|\gamma(x)|\toinf\) as \(x\toinf\), and the factor \(U\) is the sum of a convergent power series in \((x^{-1/q},y^{-1})\) with nonzero constant term.
\end{enumerate}
In both \textup{(i)} and \textup{(ii)}, the factor \(U\) is normal crossing on the set where the factorization holds, and \(P\) determines the family \(\cR\) and the multiplicities \(k_\gamma\).
}
\pf{
By Weierstrass preparation and the convergent Puiseux theorem \cite[Ch.~2, \S1]{Sie69}, a polynomial \(Q(t,w)\) with \(Q(0,w)\not\equiv0\) admits, after the substitution \(t=s^q\) for some \(q\in\N\), a factorization
	\begin{equation} \label{eq:local_prepared_factorization}
		Q(s^q,w)=V(s,w)w^n
		\prod_\rho\paren[\big]{w-\rho(s)}^{k_\rho}
	\end{equation}
near \((0,0)\), where \(V\) is analytic with \(V(0,0)\neq0\), and the series \(\rho\) are distinct nonzero convergent power series vanishing at \(0\).

Let \(d_1=\deg_x(P_{xy})\) and \(d_2=\deg_y(P_{xy})\). For (i), we apply \eqref{eq:local_prepared_factorization} to \(Q(t,w)=t^{d_1}P_{xy}(t^{-1},w)\) with \(s=x^{-1/q}\) and \(w=y\). Here \(Q(0,w)\) is the leading coefficient of \(P_{xy}\) as a polynomial in \(x\), so \(Q(0,w)\not\equiv0\). Hence \eqref{eq:local_prepared_factorization} gives \eqref{eq:local_puiseux_factorization} with \(\gamma(x)=\rho(x^{-1/q})\) and \(k_\gamma=k_\rho\).

For (ii), we apply \eqref{eq:local_prepared_factorization} to \(Q(t,w)=t^{d_1}w^{d_2}P_{xy}(t^{-1},w^{-1})\) with \(s=x^{-1/q}\) and \(w=y^{-1}\). As in (i), \(Q(0,w)\not\equiv0\). Since \(Q(t,0)\not\equiv0\), we have \(n=0\). We rewrite each factor as
	\[
		y^{-1}-\rho(x^{-1/q})
		=-y^{-1}\rho(x^{-1/q})\paren[\big]{y-\gamma(x)},
		\quad\text{where }\gamma(x)=\rho(x^{-1/q})^{-1},
	\]
and collect the powers of \(x\) and \(y\) into \(x^My^N\). The rewritten factors give \eqref{eq:local_puiseux_factorization} with \(k_\gamma=k_\rho\). Here \(N=d_2-\sum_\rho k_\rho\ge0\), since \(Q\) has degree at most \(d_2\) in \(w\).

In both (i) and (ii), \(U\) is a convergent power series with nonzero constant term, so \(U\) is normal crossing near the origin after we shrink \(\epsilon\).

The family \(\cR\) consists of the nonzero convergent Puiseux series \(\gamma\) in \(x^{-1}\) with \(P_{xy}(x,\gamma(x))\equiv0\), where \(\gamma(x)\to0\) in \textup{(i)} and \(|\gamma(x)|\toinf\) in \textup{(ii)} as \(x\toinf\). Thus \(P\) determines \(\cR\). Since \(k_\gamma\) is the multiplicity of \(y-\gamma(x)\), \(P\) also determines the multiplicities \(k_\gamma\).
}

\subsection{Descending chains of clusters} \label{subsec:descending_chains}

Since \(P\) is a polynomial with \(P_{xy}\not\equiv0\), \Cref{thm:Puiseux_factorizations} applies to \(P\), with \ref{item:factorization_near_infty_0} at \((\infty,0)\) and \ref{item:factorization_near_infty_infty} at \((\infty,\infty)\). We use the notation of the factorization \eqref{eq:local_puiseux_factorization} of \(P_{xy}\), which holds in a fixed neighborhood of \((\infty,0)\) or \((\infty,\infty)\), according to the choice of \(B\). We work on \(\set{x\ge1/\epsilon}\), where \(\epsilon>0\) is so small that \(D_B(\epsilon)\cap\set{x>0}\) lies in this neighborhood, and shrink \(\epsilon\) finitely many times below.

We write a nonzero Puiseux series \(\gamma\) in \(x^{-1}\) with the nonzero terms in decreasing order of size as \(x\toinf\):
	\begin{equation} \label{eq:series_expansion@partial_sum}
		\gamma(x)=\sum_sc_s(\gamma)x^{\beta_s(\gamma)},
		\quad\text{where }\beta_1(\gamma)>\beta_2(\gamma)>\dotsb.
	\end{equation}
If \(\gamma\) has only \(S\) terms, we set \(c_s(\gamma)x^{\beta_s(\gamma)}\defeq0\) and \(c_s(\gamma)\defeq0\) for \(s>S\). For \(\gamma\in\cR\), the exponents \(\beta_s(\gamma)\) lie in \(q^{-1}\Z\). Moreover, \(\beta_1(\gamma)<0\) at \((\infty,0)\), and \(\beta_1(\gamma)>0\) at \((\infty,\infty)\).

\Def{Partial sums and real initial parts}{\label{def:partial_sum}
Let \(\gamma\) be a nonzero Puiseux series in \(x^{-1}\), written as in \eqref{eq:series_expansion@partial_sum}. For \(t\in\Z_{\ge0}\), the \emph{partial sum} of \(\gamma\) is
	\[
		[\gamma]_{\le t}(x)
		=\sum_{s=1}^tc_s(\gamma)x^{\beta_s(\gamma)}
		=c_1(\gamma)x^{\beta_1(\gamma)}+\dotsb+c_t(\gamma)x^{\beta_t(\gamma)}.
	\]
In particular, \([\gamma]_{\le0}=0\). The \emph{real initial part} of \(\gamma\) is the sum of the terms of \(\gamma\) preceding the first term with a nonreal coefficient:
	\[
		\gamma_\R(x)=
		\begin{cases}
			0
				&\text{if }c_1(\gamma)\notin\R,\\
			c_1(\gamma)x^{\beta_1(\gamma)}+\dotsb+c_t(\gamma)x^{\beta_t(\gamma)}
				&\text{if }c_1(\gamma),\dotsc,c_t(\gamma)\in\R\text{ and }c_{t+1}(\gamma)\notin\R,\\
			\gamma(x)
				&\text{if }c_s(\gamma)\in\R\text{ for every }s.
		\end{cases}
	\]
}

Let \(\gamma\in\cR\) with \(\gamma_\R\neq\gamma\), and let \(c_r(\gamma)\) be the first nonreal coefficient of \(\gamma\), so that \(\gamma_\R=[\gamma]_{\le r-1}\). Then \(|\gamma(x)-\gamma_\R(x)|\approx|\Im\gamma(x)|\approx|x|^{\beta_r(\gamma)}\) for sufficiently large \(x\). Hence
	\begin{equation} \label{eq:real_initial_part}
		|y-\gamma(x)|
		\approx|y-\gamma_\R(x)|+|x|^{\beta_r(\gamma)}
		\quad\text{for }y\in\R\text{ and sufficiently large }x.
	\end{equation}
In particular, if \(\gamma_\R=0\), then \(|y-\gamma(x)|\approx|y|+|x|^{\beta_1(\gamma)}\), so the factor \(y-\gamma(x)\), like the factor \(y^N\), needs no cutoff. We therefore take the real initial parts of the roots in \(\cR\) and discard the zero series:
	\[
		\cR_\R=\set{\gamma_\R:\gamma\in\cR}\setminus\set{0}.
	\]
We write the distinct members of \(\cR_\R\) as \(\gamma_1,\dotsc,\gamma_L\). We construct the cutoffs around the real curves given by members of \(\cR_\R\) and the partial sums of these members. As in the cluster decomposition of Phong and Stein \cite[\S5(a)]{PS97}, we collect the members of \(\cR_\R\) into clusters according to common initial terms.

\Def{Descending chains of clusters}{\label{def:descending_chains}
We construct subsets \(\cR_{\nu_1\dotsb\nu_t}\subseteq\cR_\R\), called \emph{clusters}, as follows. We call \(\cR_0=\cR_\R\) itself a cluster.

First, we collect the members of \(\cR_\R=\set{\gamma_1,\dotsc,\gamma_L}\) sharing their first term into clusters. In each cluster, the member with the smallest index is the \emph{representative}. We denote the representative by \(\gamma_{\nu_1}\), and the cluster by
	\[
		\cR_{\nu_1}
		\defeq\set[\big]{\gamma_\nu\in\cR_\R:
			[\gamma_\nu]_{\le1}=[\gamma_{\nu_1}]_{\le1}},
		\quad\text{so that}\quad
		\cR_0=\bigcup_{\nu_1}\cR_{\nu_1}.
	\]
We call each \(\cR_{\nu_1}\) a \emph{subcluster} of \(\cR_0\).

Suppose that we have defined \(\cR_{\nu_1\dotsb\nu_t}\) for some \(t\ge1\). If it is a singleton, we do not subdivide it. Otherwise, we collect the members \(\gamma_\nu\in\cR_{\nu_1\dotsb\nu_t}\) with \(c_{t+1}(\gamma_\nu)\neq0\) sharing their \((t+1)\)-th term into clusters. In each of these clusters, the member with the smallest index is again the representative. We denote the representative by \(\gamma_{\nu_{t+1}}\), and the cluster by
	\[
		\cR_{\nu_1\dotsb\nu_t\nu_{t+1}}
		\defeq\set[\big]{\gamma_\nu\in\cR_{\nu_1\dotsb\nu_t}:
			[\gamma_\nu]_{\le t+1}
			=[\gamma_{\nu_{t+1}}]_{\le t+1}},
	\]
so that
	\[
		\bigcup_{\nu_{t+1}}\cR_{\nu_1\dotsb\nu_t\nu_{t+1}}
		=\set[\big]{\gamma_\nu\in\cR_{\nu_1\dotsb\nu_t}:
			c_{t+1}(\gamma_\nu)\neq0}.
	\]
We call \(\cR_{\nu_1\dotsb\nu_t\nu_{t+1}}\) a \emph{subcluster} of \(\cR_{\nu_1\dotsb\nu_t}\).

A \emph{descending chain of \(P_{xy}\)} is a sequence of clusters
	\[
		\cR_0\supseteq\cR_{\nu_1}
		\supseteq\cR_{\nu_1\nu_2}
		\supseteq\dotsb
		\supseteq\cR_{\nu_1\dotsb\nu_t}
	\]
in which each cluster is a subcluster of the preceding cluster. We denote this chain by
	\begin{equation} \label{eq:cluster_chain}
		\fR[\nu_1\dotsb\nu_t]
		=\set[\big]{\cR_0\supseteq\cR_{\nu_1}\supseteq\dotsb\supseteq\cR_{\nu_1\dotsb\nu_t}}.
	\end{equation}
We denote the family of these chains of all lengths, including \(\fR[0]=\set{\cR_0}\), by \(\mathcal{DC}(\cR_\R)\), and call \(\mathcal{DC}(\cR_\R)\) the \emph{family of descending chains of \(P_{xy}\)}. A chain is \emph{nontrivial} if it is not \(\fR[0]\), and \emph{maximal} if it cannot be extended. If \(\cR_\R\neq\emptyset\), each maximal chain ends at a singleton; otherwise, \(\fR[0]\) is the only chain.
}
The inclusions in \eqref{eq:cluster_chain} need not be strict, since all members of a cluster may share the next term. We nevertheless regard clusters with different indices as distinct.

By construction, for every cluster \(\cR_{\nu_1\dotsb\nu_t}\) with \(t\ge1\),
	\[
		\cR_{\nu_1\dotsb\nu_t}
		=\set[\big]{\gamma_\nu\in\cR_\R:
			[\gamma_\nu]_{\le t}
			=[\gamma_{\nu_t}]_{\le t}}.
	\]
To bound the lengths of the descending chains, set
	\[
		t_{\cR_\R}\defeq\max\set[\big]{t\in\Z_{\ge0}:
			[\gamma_\nu]_{\le t}=[\gamma_{\nu^{\prime}}]_{\le t}
			\text{ for some distinct }
			\gamma_\nu,\gamma_{\nu^{\prime}}\in\cR_\R},
	\]
with \(t_{\cR_\R}\defeq0\) if \(\cR_\R\) has at most one member. Since \(\cR_\R\) is finite and two distinct series share only finitely many initial terms, \(t_{\cR_\R}<\infty\). By the definition of \(t_{\cR_\R}\), every cluster \(\cR_{\nu_1\dotsb\nu_t}\) with \(t>t_{\cR_\R}\) is a singleton. Hence every chain \(\fR[\nu_1\dotsb\nu_t]\) satisfies \(t\le t_{\cR_\R}+1\). Since each cluster has only finitely many subclusters, \(\mathcal{DC}(\cR_\R)\) is finite.

In the notation of \cite[\S5(a)]{PS97}, the cluster \(\cR_{\nu_1\dotsb\nu_t}\) corresponds to
\(\left[\begin{smallmatrix}
	\alpha_1&\cdots&\alpha_t\\
	l_1&\cdots&l_t
\end{smallmatrix}\right]\), where \(\alpha_s\) and \(l_s\) specify the coefficient and the exponent of the \(s\)-th common term, respectively. In our notation, \(\nu_s\) specifies both. Phong and Stein form clusters of roots counted with multiplicity, whereas we form clusters of distinct real initial parts.

\Ex{}{\label{ex:chains}
At \((\infty,\infty)\), consider a polynomial phase \(P\) with Hessian
	\[
		P_{xy}(x,y)
		=(y-x^2)\paren[\big]{(y-x^2-x)^2-1}\paren[\big]{(y-x^2-x)^2+1}.
	\]
The roots of \(P_{xy}\) in \(y\) are \(x^2\), \(x^2+x\pm1\), and \(x^2+x\pm\ii\), all tending to \(\infty\) as \(x\toinf\). The two nonreal roots \(x^2+x\pm\ii\) share the real initial part \(x^2+x\), so \(\cR_0=\cR_\R=\set{\gamma_1,\gamma_2,\gamma_3,\gamma_4}\), where
	\[
		\gamma_1(x)=x^2+x+1,
		\qquad \gamma_2(x)=x^2+x-1,
		\qquad \gamma_3(x)=x^2+x,
		\qquad \gamma_4(x)=x^2.
	\]
All four members share the first term \(x^2\), giving \(\cR_1=\cR_0\). Since \(\gamma_4\) has no second term and \(\gamma_1\), \(\gamma_2\), \(\gamma_3\) share the second term \(x\), the cluster \(\cR_1\) has the single subcluster \(\cR_{11}=\set{\gamma_1,\gamma_2,\gamma_3}\). At the third term, \(\gamma_3\) has no third term, while \(\gamma_1\) and \(\gamma_2\) separate into the singletons \(\cR_{111}=\set{\gamma_1}\) and \(\cR_{112}=\set{\gamma_2}\). Thus the maximal chains are
	\[
		\fR[111]=\set[\big]{\cR_0\supseteq\cR_1\supseteq\cR_{11}\supseteq\cR_{111}}
		\quad\text{and}\quad
		\fR[112]=\set[\big]{\cR_0\supseteq\cR_1\supseteq\cR_{11}\supseteq\cR_{112}}.
	\]
}

\subsection{Cutoff decomposition} \label{subsec:cutoffs}

We attach to each cluster \(\cR_{\nu_1\dotsb\nu_t}\) with \(t\ge1\) a cutoff supported near the curve \(y=[\gamma_{\nu_t}]_{\le t}(x)\) and away from the corresponding curves of the subclusters. To choose the widths of the cluster cutoffs, let
	\[
		\begin{aligned}
			C_{\mathrm{chain}}&\defeq\set{0}\cup
				\set[\big]{c_t(\gamma_{\nu_t}):
					\fR[\nu_1\dotsb\nu_t]\in\mathcal{DC}(\cR_\R),\ t\ge1},\\
			E_{\mathrm{chain}}&\defeq
				\set[\big]{\beta_t(\gamma_{\nu_t}):
					\fR[\nu_1\dotsb\nu_t]\in\mathcal{DC}(\cR_\R),\ t\ge1}.
		\end{aligned}
	\]
We choose \(\epsilon_0>0\) so that
	\begin{equation} \label{eq:epsilon_choice@trunc}
		\epsilon_0<\min\paren[\Big]{
			\set[\Big]{\frac{1}{16}}
			\cup\set[\Big]{\frac{|c-\tilde c|}{16}:c,\tilde c\in C_{\mathrm{chain}},\ c\neq\tilde c}
			\cup\set[\big]{2^{-|\beta|-2}:\beta\in E_{\mathrm{chain}}}}.
	\end{equation}
The choice of \(\epsilon_0\) depends only on \(P\). With \(\epsilon_0\) fixed, we take \(\epsilon>0\) so small that, for every \(\beta\in E_{\mathrm{chain}}\) and every \(\gamma\in\cR_\R\),
	\begin{equation} \label{eq:tail_condition}
		\sum_{j:\,\beta_j(\gamma)<\beta}|c_j(\gamma)|x^{\beta_j(\gamma)}
		\le\frac{\epsilon_0}{4}x^\beta
		\quad\text{for }x\ge1/\epsilon.
	\end{equation}
Since the exponents lie in \(q^{-1}\Z\), absolute convergence bounds the sum by \(O(x^{\beta-1/q})\), uniformly over the finitely many choices of \(\beta\) and \(\gamma\).

\Def{Cutoff functions}{\label{def:cutoffs}
We assign a cutoff to each chain in \(\mathcal{DC}(\cR_\R)\), and write \(\beta_t=\beta_t(\gamma_{\nu_t})\). To \(\fR[0]=\set{\cR_0}\in\mathcal{DC}(\cR_\R)\), we assign
	\begin{equation} \label{eq:trunc_piece_cutoff(a)}
		\Psi_0(x,y)
		\defeq1-\sum_{\nu_1:\,\fR[\nu_1]\in\mathcal{DC}(\cR_\R)}
			\psi\paren[\Big]{\frac{y-[\gamma_{\nu_1}]_{\le1}(x)}{\epsilon_0x^{\beta_1}}}.
	\end{equation}
To \(\fR[\nu_1]=\set{\cR_0\supseteq\cR_{\nu_1}}\in\mathcal{DC}(\cR_\R)\) such that \(\cR_{\nu_1}\) is not a singleton, we assign
	\begin{equation} \label{eq:trunc_piece_cutoff(a')}
		\Psi_{\nu_1}(x,y)
		\defeq\psi\paren[\Big]{\frac{y-[\gamma_{\nu_1}]_{\le1}(x)}{\epsilon_0x^{\beta_1}}}
		\paren[\bigg]{1-\sum_{\nu_2:\,\fR[\nu_1\nu_2]\in\mathcal{DC}(\cR_\R)}
			\psi\paren[\Big]{\frac{y-[\gamma_{\nu_2}]_{\le2}(x)}{\epsilon_0x^{\beta_2}}}}.
	\end{equation}
In \eqref{eq:trunc_piece_cutoff(a')}, using \eqref{eq:epsilon_choice@trunc} and \eqref{eq:tail_condition}, observe that
	\[
		\psi\paren[\Big]{\frac{y-[\gamma_{\nu_1}]_{\le1}(x)}{\epsilon_0x^{\beta_1}}}
		\psi\paren[\Big]{\frac{y-[\gamma_{\nu_2}]_{\le2}(x)}{\epsilon_0x^{\beta_2}}}
		=\psi\paren[\Big]{\frac{y-[\gamma_{\nu_2}]_{\le2}(x)}{\epsilon_0x^{\beta_2}}}
		\quad\text{for }x\ge1/\epsilon.
	\]
To \(\fR[\nu_1\nu_2]=\set{\cR_0\supseteq\cR_{\nu_1}\supseteq\cR_{\nu_1\nu_2}}\in\mathcal{DC}(\cR_\R)\) such that \(\cR_{\nu_1\nu_2}\) is not a singleton, we assign
	\[
		\Psi_{\nu_1\nu_2}(x,y)
		\defeq\psi\paren[\Big]{\frac{y-[\gamma_{\nu_2}]_{\le2}(x)}{\epsilon_0x^{\beta_2}}}
		\paren[\bigg]{1-\sum_{\nu_3:\,\fR[\nu_1\nu_2\nu_3]\in\mathcal{DC}(\cR_\R)}
			\psi\paren[\Big]{\frac{y-[\gamma_{\nu_3}]_{\le3}(x)}{\epsilon_0x^{\beta_3}}}}.
	\]
In general, to \(\fR[\nu_1\dotsb\nu_t]=\set{\cR_0\supseteq\cR_{\nu_1}\supseteq\dotsb\supseteq\cR_{\nu_1\dotsb\nu_t}}\in\mathcal{DC}(\cR_\R)\) such that \(\cR_{\nu_1\dotsb\nu_t}\) is not a singleton, we assign
	\begin{equation} \label{eq:trunc_piece_cutoff(b)}
		\Psi_{\nu_1\dotsb\nu_t}(x,y)
		\defeq\psi\paren[\Big]{\frac{y-[\gamma_{\nu_t}]_{\le t}(x)}{\epsilon_0x^{\beta_t}}}
		\paren[\bigg]{1-\sum_{\nu_{t+1}:\,\fR[\nu_1\dotsb\nu_t\nu_{t+1}]\in\mathcal{DC}(\cR_\R)}
			\psi\paren[\Big]{\frac{y-[\gamma_{\nu_{t+1}}]_{\le t+1}(x)}{\epsilon_0x^{\beta_{t+1}}}}}.
	\end{equation}
To \(\fR[\nu_1\dotsb\nu_t]\in\mathcal{DC}(\cR_\R)\) such that \(\cR_{\nu_1\dotsb\nu_t}\) is a singleton, we assign
	\begin{equation} \label{eq:trunc_piece_cutoff(c)}
		\Psi_{\nu_1\dotsb\nu_t}(x,y)
		\defeq\psi\paren[\Big]{\frac{y-[\gamma_{\nu_t}]_{\le t}(x)}{\epsilon_0x^{\beta_t}}}.
	\end{equation}
Note that by \eqref{eq:epsilon_choice@trunc} and \eqref{eq:tail_condition},
	\[
		\set[\big]{\abs{y-[\gamma_{\nu_t}]_{\le t}(x)}\le\epsilon_0x^{\beta_t}}
		\subset
		\set[\big]{\abs{y-[\gamma_{\nu_s}]_{\le s}(x)}\le\tfrac12\epsilon_0x^{\beta_s}}
		\quad\text{for }1\le s\le t-1\text{ and }x\ge1/\epsilon,
	\]
so that
	\begin{equation} \label{eq:trunc_tube_nesting}
		\psi\paren[\Big]{\frac{y-[\gamma_{\nu_t}]_{\le t}(x)}{\epsilon_0x^{\beta_t}}}
		=\prod_{s=1}^t\psi\paren[\Big]{\frac{y-[\gamma_{\nu_s}]_{\le s}(x)}{\epsilon_0x^{\beta_s}}}
		\quad\text{for }x\ge1/\epsilon.
	\end{equation}
}

By \eqref{eq:epsilon_choice@trunc} and \eqref{eq:trunc_tube_nesting}, we have \(|y|\approx|x|^{\beta_1(\gamma_{\nu_1})}\) on each tube
	\[
		\set[\big]{(x,y):x\ge1/\epsilon,\ \abs{y-[\gamma_{\nu_t}]_{\le t}(x)}\le\epsilon_0x^{\beta_t(\gamma_{\nu_t})}},
	\]
where \(\fR[\nu_1\dotsb\nu_t]\in\mathcal{DC}(\cR_\R)\) is nontrivial. Since \(\beta_1(\gamma_{\nu_1})<0\) at \((\infty,0)\) and \(\beta_1(\gamma_{\nu_1})>0\) at \((\infty,\infty)\), we take \(\epsilon\) so small that all tubes lie in the neighborhood where \eqref{eq:local_puiseux_factorization} holds.

For simplicity, we write
	\begin{equation} \label{eq:trunc_tube_cutoff}
		\psi_{\nu_1\dotsb\nu_t}(x,y)
		\defeq\psi\paren[\Big]{\frac{y-[\gamma_{\nu_t}]_{\le t}(x)}{\epsilon_0x^{\beta_t}}}
	\end{equation}
for each cluster \(\cR_{\nu_1\dotsb\nu_t}\) with \(t\ge1\). By \eqref{eq:trunc_tube_nesting}, the cutoffs of \Cref{def:cutoffs} satisfy
	\begin{equation} \label{eq:trunc_partition}
		1=\Psi_0(x,y)+
		\sum_{\substack{\fR[\nu_1\dotsb\nu_t]\in\mathcal{DC}(\cR_\R)\\{}[\nu_1\dotsb\nu_t]\neq[0]}}
			\Psi_{\nu_1\dotsb\nu_t}(x,y)
		\quad\text{for }x\ge1/\epsilon.
	\end{equation}
If \(\cR_\R=\emptyset\), then \eqref{eq:trunc_partition} reduces to \(1=\Psi_0\). We multiply \eqref{eq:trunc_partition} by the kernel of the operator \(T^\lambda_\infty\) in \eqref{eq:T_nbhd}, for any smooth cutoff \(\psi_\infty\) supported in \(D_{B}(\epsilon)\cap\set{x>0}\), and obtain
	\[
		\begin{aligned}
			T^\lambda_\infty f(x)
			&=\int_\R\ee^{\ii\lambda P(x,y)}
				\psi_\infty(x,y)\Psi_0(x,y)f(y)\dy\\
			&\quad+\sum_{\substack{\fR[\nu_1\dotsb\nu_t]\in\mathcal{DC}(\cR_\R)\\{}[\nu_1\dotsb\nu_t]\neq[0]}}
				\int_\R\ee^{\ii\lambda P(x,y)}
				\psi_\infty(x,y)\Psi_{\nu_1\dotsb\nu_t}(x,y)f(y)\dy.
		\end{aligned}
	\]
The integrals on the right-hand side are the operators \(T^\lambda_0\) and \(T^\lambda_{\nu_1\dotsb\nu_t}\) of \eqref{eq:resolution_decomposition}.

Distinct subclusters of the same cluster have cutoffs with disjoint supports on \(x\ge1/\epsilon\). To prove the disjointness, let \(\cR_{\nu_1\dotsb\nu_t\nu_{t+1}}\) and \(\cR_{\nu_1\dotsb\nu_t\tilde\nu_{t+1}}\) be distinct subclusters of \(\cR_{\nu_1\dotsb\nu_t}\), and let \(cx^{\beta_{t+1}}\) and \(\tilde c x^{\tilde\beta_{t+1}}\) be the \((t+1)\)-th common terms of these subclusters, ordered so that
	\[
		\beta_{t+1}=\beta_{t+1}(\gamma_{\nu_{t+1}})
		\ge\beta_{t+1}(\gamma_{\tilde\nu_{t+1}})=\tilde\beta_{t+1}.
	\]
Write \(Y=y-[\gamma_{\nu_t}]_{\le t}(x)\), with \(Y=y\) at \(\cR_0\) when \(t=0\). By \eqref{eq:trunc_tube_cutoff}, the two cutoffs are
	\begin{equation} \label{eq:subcluster_cutoff_adapted}
		\psi_{\nu_1\dotsb\nu_t\nu_{t+1}}(x,y)
		=\psi\paren[\Big]{\frac{Y-cx^{\beta_{t+1}}}{\epsilon_0x^{\beta_{t+1}}}}, \qquad
		\psi_{\nu_1\dotsb\nu_t\tilde\nu_{t+1}}(x,y)
		=\psi\paren[\Big]{\frac{Y-\tilde c x^{\tilde\beta_{t+1}}}{\epsilon_0x^{\tilde\beta_{t+1}}}}.
	\end{equation}
By \eqref{eq:epsilon_choice@trunc}, together with \eqref{eq:tail_condition} if \(\beta_{t+1}>\tilde\beta_{t+1}\), we have
	\begin{equation} \label{eq:subcluster_separation}
		|cx^{\beta_{t+1}}-\tilde c x^{\tilde\beta_{t+1}}|
		>8\epsilon_0x^{\beta_{t+1}}
		>\epsilon_0(x^{\beta_{t+1}}+x^{\tilde\beta_{t+1}}),
	\end{equation}
so the two supports are disjoint. \Cref{fig:cutoff_supports} shows the supports of the resulting cutoffs.

\begin{figure}[htbp]
\centering
	\def\tubeg{(0.000,4.700) -- (0.125,4.790) -- (0.250,4.876) -- (0.375,4.959) -- (0.500,5.038) -- (0.625,5.114) -- (0.750,5.187) -- (0.875,5.257) -- (1.000,5.324) -- (1.125,5.388) -- (1.250,5.450) -- (1.375,5.509) -- (1.500,5.566) -- (1.625,5.620) -- (1.750,5.672) -- (1.875,5.722) -- (2.000,5.770) -- (2.125,5.817) -- (2.250,5.861) -- (2.375,5.903) -- (2.500,5.944) -- (2.625,5.983) -- (2.750,6.020) -- (2.875,6.056) -- (3.000,6.091) -- (3.125,6.124) -- (3.250,6.155) -- (3.375,6.186) -- (3.500,6.215) -- (3.625,6.243) -- (3.750,6.270) -- (3.875,6.295) -- (4.000,6.320) -- (4.125,6.344) -- (4.250,6.366) -- (4.375,6.388) -- (4.500,6.409) -- (4.625,6.429) -- (4.750,6.448) -- (4.875,6.467) -- (5.000,6.484) -- (5.125,6.501) -- (5.250,6.518) -- (5.375,6.533) -- (5.500,6.548) -- (5.625,6.563) -- (5.750,6.576) -- (5.875,6.590) -- (6.000,6.602) -- (6.000,2.402) -- (5.875,2.390) -- (5.750,2.376) -- (5.625,2.363) -- (5.500,2.348) -- (5.375,2.333) -- (5.250,2.318) -- (5.125,2.301) -- (5.000,2.284) -- (4.875,2.267) -- (4.750,2.248) -- (4.625,2.229) -- (4.500,2.209) -- (4.375,2.188) -- (4.250,2.166) -- (4.125,2.144) -- (4.000,2.120) -- (3.875,2.095) -- (3.750,2.070) -- (3.625,2.043) -- (3.500,2.015) -- (3.375,1.986) -- (3.250,1.955) -- (3.125,1.924) -- (3.000,1.891) -- (2.875,1.856) -- (2.750,1.820) -- (2.625,1.783) -- (2.500,1.744) -- (2.375,1.703) -- (2.250,1.661) -- (2.125,1.617) -- (2.000,1.570) -- (1.875,1.522) -- (1.750,1.472) -- (1.625,1.420) -- (1.500,1.366) -- (1.375,1.309) -- (1.250,1.250) -- (1.125,1.188) -- (1.000,1.124) -- (0.875,1.057) -- (0.750,0.987) -- (0.625,0.914) -- (0.500,0.838) -- (0.375,0.759) -- (0.250,0.676) -- (0.125,0.590) -- (0.000,0.500) -- cycle}
	\def\topg{(0.000,4.700) -- (0.125,4.790) -- (0.250,4.876) -- (0.375,4.959) -- (0.500,5.038) -- (0.625,5.114) -- (0.750,5.187) -- (0.875,5.257) -- (1.000,5.324) -- (1.125,5.388) -- (1.250,5.450) -- (1.375,5.509) -- (1.500,5.566) -- (1.625,5.620) -- (1.750,5.672) -- (1.875,5.722) -- (2.000,5.770) -- (2.125,5.817) -- (2.250,5.861) -- (2.375,5.903) -- (2.500,5.944) -- (2.625,5.983) -- (2.750,6.020) -- (2.875,6.056) -- (3.000,6.091) -- (3.125,6.124) -- (3.250,6.155) -- (3.375,6.186) -- (3.500,6.215) -- (3.625,6.243) -- (3.750,6.270) -- (3.875,6.295) -- (4.000,6.320) -- (4.125,6.344) -- (4.250,6.366) -- (4.375,6.388) -- (4.500,6.409) -- (4.625,6.429) -- (4.750,6.448) -- (4.875,6.467) -- (5.000,6.484) -- (5.125,6.501) -- (5.250,6.518) -- (5.375,6.533) -- (5.500,6.548) -- (5.625,6.563) -- (5.750,6.576) -- (5.875,6.590) -- (6.000,6.602)}
	\def\botg{(0.000,0.500) -- (0.125,0.590) -- (0.250,0.676) -- (0.375,0.759) -- (0.500,0.838) -- (0.625,0.914) -- (0.750,0.987) -- (0.875,1.057) -- (1.000,1.124) -- (1.125,1.188) -- (1.250,1.250) -- (1.375,1.309) -- (1.500,1.366) -- (1.625,1.420) -- (1.750,1.472) -- (1.875,1.522) -- (2.000,1.570) -- (2.125,1.617) -- (2.250,1.661) -- (2.375,1.703) -- (2.500,1.744) -- (2.625,1.783) -- (2.750,1.820) -- (2.875,1.856) -- (3.000,1.891) -- (3.125,1.924) -- (3.250,1.955) -- (3.375,1.986) -- (3.500,2.015) -- (3.625,2.043) -- (3.750,2.070) -- (3.875,2.095) -- (4.000,2.120) -- (4.125,2.144) -- (4.250,2.166) -- (4.375,2.188) -- (4.500,2.209) -- (4.625,2.229) -- (4.750,2.248) -- (4.875,2.267) -- (5.000,2.284) -- (5.125,2.301) -- (5.250,2.318) -- (5.375,2.333) -- (5.500,2.348) -- (5.625,2.363) -- (5.750,2.376) -- (5.875,2.390) -- (6.000,2.402)}
	\def\ceng{(0.000,2.600) -- (0.125,2.690) -- (0.250,2.776) -- (0.375,2.859) -- (0.500,2.938) -- (0.625,3.014) -- (0.750,3.087) -- (0.875,3.157) -- (1.000,3.224) -- (1.125,3.288) -- (1.250,3.350) -- (1.375,3.409) -- (1.500,3.466) -- (1.625,3.520) -- (1.750,3.572) -- (1.875,3.622) -- (2.000,3.670) -- (2.125,3.717) -- (2.250,3.761) -- (2.375,3.803) -- (2.500,3.844) -- (2.625,3.883) -- (2.750,3.920) -- (2.875,3.956) -- (3.000,3.991) -- (3.125,4.024) -- (3.250,4.055) -- (3.375,4.086) -- (3.500,4.115) -- (3.625,4.143) -- (3.750,4.170) -- (3.875,4.195) -- (4.000,4.220) -- (4.125,4.244) -- (4.250,4.266) -- (4.375,4.288) -- (4.500,4.309) -- (4.625,4.329) -- (4.750,4.348) -- (4.875,4.367) -- (5.000,4.384) -- (5.125,4.401) -- (5.250,4.418) -- (5.375,4.433) -- (5.500,4.448) -- (5.625,4.463) -- (5.750,4.476) -- (5.875,4.490) -- (6.000,4.502)}
	\def\tubeo{(0.000,4.460) -- (0.125,4.516) -- (0.250,4.570) -- (0.375,4.621) -- (0.500,4.671) -- (0.625,4.719) -- (0.750,4.766) -- (0.875,4.811) -- (1.000,4.854) -- (1.125,4.895) -- (1.250,4.935) -- (1.375,4.974) -- (1.500,5.011) -- (1.625,5.047) -- (1.750,5.081) -- (1.875,5.114) -- (2.000,5.146) -- (2.125,5.177) -- (2.250,5.207) -- (2.375,5.235) -- (2.500,5.263) -- (2.625,5.289) -- (2.750,5.315) -- (2.875,5.340) -- (3.000,5.363) -- (3.125,5.386) -- (3.250,5.408) -- (3.375,5.429) -- (3.500,5.449) -- (3.625,5.469) -- (3.750,5.488) -- (3.875,5.506) -- (4.000,5.523) -- (4.125,5.540) -- (4.250,5.556) -- (4.375,5.572) -- (4.500,5.587) -- (4.625,5.601) -- (4.750,5.615) -- (4.875,5.629) -- (5.000,5.641) -- (5.125,5.654) -- (5.250,5.666) -- (5.375,5.677) -- (5.500,5.688) -- (5.625,5.699) -- (5.750,5.709) -- (5.875,5.719) -- (6.000,5.728) -- (6.000,4.621) -- (5.875,4.609) -- (5.750,4.596) -- (5.625,4.582) -- (5.500,4.568) -- (5.375,4.554) -- (5.250,4.538) -- (5.125,4.523) -- (5.000,4.506) -- (4.875,4.489) -- (4.750,4.471) -- (4.625,4.452) -- (4.500,4.433) -- (4.375,4.412) -- (4.250,4.391) -- (4.125,4.369) -- (4.000,4.346) -- (3.875,4.322) -- (3.750,4.297) -- (3.625,4.271) -- (3.500,4.244) -- (3.375,4.216) -- (3.250,4.186) -- (3.125,4.156) -- (3.000,4.123) -- (2.875,4.090) -- (2.750,4.055) -- (2.625,4.019) -- (2.500,3.981) -- (2.375,3.942) -- (2.250,3.901) -- (2.125,3.858) -- (2.000,3.813) -- (1.875,3.767) -- (1.750,3.718) -- (1.625,3.668) -- (1.500,3.615) -- (1.375,3.560) -- (1.250,3.503) -- (1.125,3.444) -- (1.000,3.381) -- (0.875,3.317) -- (0.750,3.249) -- (0.625,3.179) -- (0.500,3.106) -- (0.375,3.029) -- (0.250,2.949) -- (0.125,2.866) -- (0.000,2.780) -- cycle}
	\def\topo{(0.000,4.460) -- (0.125,4.516) -- (0.250,4.570) -- (0.375,4.621) -- (0.500,4.671) -- (0.625,4.719) -- (0.750,4.766) -- (0.875,4.811) -- (1.000,4.854) -- (1.125,4.895) -- (1.250,4.935) -- (1.375,4.974) -- (1.500,5.011) -- (1.625,5.047) -- (1.750,5.081) -- (1.875,5.114) -- (2.000,5.146) -- (2.125,5.177) -- (2.250,5.207) -- (2.375,5.235) -- (2.500,5.263) -- (2.625,5.289) -- (2.750,5.315) -- (2.875,5.340) -- (3.000,5.363) -- (3.125,5.386) -- (3.250,5.408) -- (3.375,5.429) -- (3.500,5.449) -- (3.625,5.469) -- (3.750,5.488) -- (3.875,5.506) -- (4.000,5.523) -- (4.125,5.540) -- (4.250,5.556) -- (4.375,5.572) -- (4.500,5.587) -- (4.625,5.601) -- (4.750,5.615) -- (4.875,5.629) -- (5.000,5.641) -- (5.125,5.654) -- (5.250,5.666) -- (5.375,5.677) -- (5.500,5.688) -- (5.625,5.699) -- (5.750,5.709) -- (5.875,5.719) -- (6.000,5.728)}
	\def\boto{(0.000,2.780) -- (0.125,2.866) -- (0.250,2.949) -- (0.375,3.029) -- (0.500,3.106) -- (0.625,3.179) -- (0.750,3.249) -- (0.875,3.317) -- (1.000,3.381) -- (1.125,3.444) -- (1.250,3.503) -- (1.375,3.560) -- (1.500,3.615) -- (1.625,3.668) -- (1.750,3.718) -- (1.875,3.767) -- (2.000,3.813) -- (2.125,3.858) -- (2.250,3.901) -- (2.375,3.942) -- (2.500,3.981) -- (2.625,4.019) -- (2.750,4.055) -- (2.875,4.090) -- (3.000,4.123) -- (3.125,4.156) -- (3.250,4.186) -- (3.375,4.216) -- (3.500,4.244) -- (3.625,4.271) -- (3.750,4.297) -- (3.875,4.322) -- (4.000,4.346) -- (4.125,4.369) -- (4.250,4.391) -- (4.375,4.412) -- (4.500,4.433) -- (4.625,4.452) -- (4.750,4.471) -- (4.875,4.489) -- (5.000,4.506) -- (5.125,4.523) -- (5.250,4.538) -- (5.375,4.554) -- (5.500,4.568) -- (5.625,4.582) -- (5.750,4.596) -- (5.875,4.609) -- (6.000,4.621)}
	\def\ceno{(0.000,3.620) -- (0.125,3.691) -- (0.250,3.760) -- (0.375,3.825) -- (0.500,3.888) -- (0.625,3.949) -- (0.750,4.008) -- (0.875,4.064) -- (1.000,4.118) -- (1.125,4.169) -- (1.250,4.219) -- (1.375,4.267) -- (1.500,4.313) -- (1.625,4.357) -- (1.750,4.400) -- (1.875,4.441) -- (2.000,4.480) -- (2.125,4.518) -- (2.250,4.554) -- (2.375,4.589) -- (2.500,4.622) -- (2.625,4.654) -- (2.750,4.685) -- (2.875,4.715) -- (3.000,4.743) -- (3.125,4.771) -- (3.250,4.797) -- (3.375,4.822) -- (3.500,4.847) -- (3.625,4.870) -- (3.750,4.893) -- (3.875,4.914) -- (4.000,4.935) -- (4.125,4.955) -- (4.250,4.974) -- (4.375,4.992) -- (4.500,5.010) -- (4.625,5.027) -- (4.750,5.043) -- (4.875,5.059) -- (5.000,5.074) -- (5.125,5.088) -- (5.250,5.102) -- (5.375,5.115) -- (5.500,5.128) -- (5.625,5.140) -- (5.750,5.152) -- (5.875,5.164) -- (6.000,5.174)}
	\def\tubeb{(0.000,2.300) -- (0.125,2.395) -- (0.250,2.487) -- (0.375,2.574) -- (0.500,2.658) -- (0.625,2.739) -- (0.750,2.816) -- (0.875,2.890) -- (1.000,2.961) -- (1.125,3.029) -- (1.250,3.094) -- (1.375,3.156) -- (1.500,3.216) -- (1.625,3.274) -- (1.750,3.329) -- (1.875,3.382) -- (2.000,3.432) -- (2.125,3.481) -- (2.250,3.528) -- (2.375,3.572) -- (2.500,3.615) -- (2.625,3.656) -- (2.750,3.695) -- (2.875,3.733) -- (3.000,3.769) -- (3.125,3.804) -- (3.250,3.837) -- (3.375,3.869) -- (3.500,3.900) -- (3.625,3.929) -- (3.750,3.957) -- (3.875,3.984) -- (4.000,4.010) -- (4.125,4.035) -- (4.250,4.058) -- (4.375,4.081) -- (4.500,4.103) -- (4.625,4.124) -- (4.750,4.144) -- (4.875,4.163) -- (5.000,4.182) -- (5.125,4.199) -- (5.250,4.216) -- (5.375,4.233) -- (5.500,4.248) -- (5.625,4.263) -- (5.750,4.278) -- (5.875,4.291) -- (6.000,4.305) -- (6.000,3.197) -- (5.875,3.181) -- (5.750,3.164) -- (5.625,3.147) -- (5.500,3.128) -- (5.375,3.109) -- (5.250,3.089) -- (5.125,3.068) -- (5.000,3.046) -- (4.875,3.024) -- (4.750,3.000) -- (4.625,2.975) -- (4.500,2.949) -- (4.375,2.922) -- (4.250,2.893) -- (4.125,2.864) -- (4.000,2.833) -- (3.875,2.800) -- (3.750,2.767) -- (3.625,2.731) -- (3.500,2.694) -- (3.375,2.656) -- (3.250,2.616) -- (3.125,2.573) -- (3.000,2.530) -- (2.875,2.484) -- (2.750,2.436) -- (2.625,2.386) -- (2.500,2.333) -- (2.375,2.279) -- (2.250,2.221) -- (2.125,2.162) -- (2.000,2.099) -- (1.875,2.034) -- (1.750,1.966) -- (1.625,1.895) -- (1.500,1.821) -- (1.375,1.743) -- (1.250,1.662) -- (1.125,1.577) -- (1.000,1.488) -- (0.875,1.396) -- (0.750,1.299) -- (0.625,1.198) -- (0.500,1.092) -- (0.375,0.982) -- (0.250,0.867) -- (0.125,0.746) -- (0.000,0.620) -- cycle}
	\def\topb{(0.000,2.300) -- (0.125,2.395) -- (0.250,2.487) -- (0.375,2.574) -- (0.500,2.658) -- (0.625,2.739) -- (0.750,2.816) -- (0.875,2.890) -- (1.000,2.961) -- (1.125,3.029) -- (1.250,3.094) -- (1.375,3.156) -- (1.500,3.216) -- (1.625,3.274) -- (1.750,3.329) -- (1.875,3.382) -- (2.000,3.432) -- (2.125,3.481) -- (2.250,3.528) -- (2.375,3.572) -- (2.500,3.615) -- (2.625,3.656) -- (2.750,3.695) -- (2.875,3.733) -- (3.000,3.769) -- (3.125,3.804) -- (3.250,3.837) -- (3.375,3.869) -- (3.500,3.900) -- (3.625,3.929) -- (3.750,3.957) -- (3.875,3.984) -- (4.000,4.010) -- (4.125,4.035) -- (4.250,4.058) -- (4.375,4.081) -- (4.500,4.103) -- (4.625,4.124) -- (4.750,4.144) -- (4.875,4.163) -- (5.000,4.182) -- (5.125,4.199) -- (5.250,4.216) -- (5.375,4.233) -- (5.500,4.248) -- (5.625,4.263) -- (5.750,4.278) -- (5.875,4.291) -- (6.000,4.305)}
	\def\botb{(0.000,0.620) -- (0.125,0.746) -- (0.250,0.867) -- (0.375,0.982) -- (0.500,1.092) -- (0.625,1.198) -- (0.750,1.299) -- (0.875,1.396) -- (1.000,1.488) -- (1.125,1.577) -- (1.250,1.662) -- (1.375,1.743) -- (1.500,1.821) -- (1.625,1.895) -- (1.750,1.966) -- (1.875,2.034) -- (2.000,2.099) -- (2.125,2.162) -- (2.250,2.221) -- (2.375,2.279) -- (2.500,2.333) -- (2.625,2.386) -- (2.750,2.436) -- (2.875,2.484) -- (3.000,2.530) -- (3.125,2.573) -- (3.250,2.616) -- (3.375,2.656) -- (3.500,2.694) -- (3.625,2.731) -- (3.750,2.767) -- (3.875,2.800) -- (4.000,2.833) -- (4.125,2.864) -- (4.250,2.893) -- (4.375,2.922) -- (4.500,2.949) -- (4.625,2.975) -- (4.750,3.000) -- (4.875,3.024) -- (5.000,3.046) -- (5.125,3.068) -- (5.250,3.089) -- (5.375,3.109) -- (5.500,3.128) -- (5.625,3.147) -- (5.750,3.164) -- (5.875,3.181) -- (6.000,3.197)}
	\def\cenb{(0.000,1.460) -- (0.125,1.571) -- (0.250,1.677) -- (0.375,1.778) -- (0.500,1.875) -- (0.625,1.968) -- (0.750,2.057) -- (0.875,2.143) -- (1.000,2.225) -- (1.125,2.303) -- (1.250,2.378) -- (1.375,2.450) -- (1.500,2.519) -- (1.625,2.584) -- (1.750,2.648) -- (1.875,2.708) -- (2.000,2.766) -- (2.125,2.821) -- (2.250,2.874) -- (2.375,2.925) -- (2.500,2.974) -- (2.625,3.021) -- (2.750,3.066) -- (2.875,3.108) -- (3.000,3.149) -- (3.125,3.189) -- (3.250,3.226) -- (3.375,3.262) -- (3.500,3.297) -- (3.625,3.330) -- (3.750,3.362) -- (3.875,3.392) -- (4.000,3.421) -- (4.125,3.449) -- (4.250,3.476) -- (4.375,3.501) -- (4.500,3.526) -- (4.625,3.549) -- (4.750,3.572) -- (4.875,3.593) -- (5.000,3.614) -- (5.125,3.634) -- (5.250,3.653) -- (5.375,3.671) -- (5.500,3.688) -- (5.625,3.705) -- (5.750,3.721) -- (5.875,3.736) -- (6.000,3.751)}
	\def\tubeu{(0.000,4.3040) -- (0.125,4.3480) -- (0.250,4.3915) -- (0.375,4.4345) -- (0.500,4.4760) -- (0.625,4.5170) -- (0.750,4.5570) -- (0.875,4.5960) -- (1.000,4.6340) -- (1.125,4.6715) -- (1.250,4.7070) -- (1.375,4.7425) -- (1.500,4.7770) -- (1.625,4.8105) -- (1.750,4.8425) -- (1.875,4.8740) -- (2.000,4.9045) -- (2.125,4.9340) -- (2.250,4.9620) -- (2.375,4.9895) -- (2.500,5.0165) -- (2.625,5.0430) -- (2.750,5.0680) -- (2.875,5.0915) -- (3.000,5.1150) -- (3.125,5.1380) -- (3.250,5.1595) -- (3.375,5.1805) -- (3.500,5.2010) -- (3.625,5.2210) -- (3.750,5.2395) -- (3.875,5.2580) -- (4.000,5.2755) -- (4.125,5.2925) -- (4.250,5.3085) -- (4.375,5.3250) -- (4.500,5.3395) -- (4.625,5.3550) -- (4.750,5.3685) -- (4.875,5.3825) -- (5.000,5.3960) -- (5.125,5.4085) -- (5.250,5.4205) -- (5.375,5.4320) -- (5.500,5.4430) -- (5.625,5.4540) -- (5.750,5.4650) -- (5.875,5.4750) -- (6.000,5.4850) -- (6.000,5.2450) -- (5.875,5.2340) -- (5.750,5.2240) -- (5.625,5.2130) -- (5.500,5.2020) -- (5.375,5.1900) -- (5.250,5.1775) -- (5.125,5.1645) -- (5.000,5.1520) -- (4.875,5.1385) -- (4.750,5.1235) -- (4.625,5.1090) -- (4.500,5.0935) -- (4.375,5.0780) -- (4.250,5.0605) -- (4.125,5.0435) -- (4.000,5.0255) -- (3.875,5.0070) -- (3.750,4.9875) -- (3.625,4.9670) -- (3.500,4.9470) -- (3.375,4.9255) -- (3.250,4.9025) -- (3.125,4.8790) -- (3.000,4.8550) -- (2.875,4.8305) -- (2.750,4.8040) -- (2.625,4.7780) -- (2.500,4.7495) -- (2.375,4.7205) -- (2.250,4.6910) -- (2.125,4.6600) -- (2.000,4.6275) -- (1.875,4.5940) -- (1.750,4.5595) -- (1.625,4.5245) -- (1.500,4.4880) -- (1.375,4.4495) -- (1.250,4.4100) -- (1.125,4.3695) -- (1.000,4.3280) -- (0.875,4.2850) -- (0.750,4.2400) -- (0.625,4.1940) -- (0.500,4.1470) -- (0.375,4.0985) -- (0.250,4.0475) -- (0.125,3.9970) -- (0.000,3.9440) -- cycle}
	\def\topu{(0.000,4.3040) -- (0.125,4.3480) -- (0.250,4.3915) -- (0.375,4.4345) -- (0.500,4.4760) -- (0.625,4.5170) -- (0.750,4.5570) -- (0.875,4.5960) -- (1.000,4.6340) -- (1.125,4.6715) -- (1.250,4.7070) -- (1.375,4.7425) -- (1.500,4.7770) -- (1.625,4.8105) -- (1.750,4.8425) -- (1.875,4.8740) -- (2.000,4.9045) -- (2.125,4.9340) -- (2.250,4.9620) -- (2.375,4.9895) -- (2.500,5.0165) -- (2.625,5.0430) -- (2.750,5.0680) -- (2.875,5.0915) -- (3.000,5.1150) -- (3.125,5.1380) -- (3.250,5.1595) -- (3.375,5.1805) -- (3.500,5.2010) -- (3.625,5.2210) -- (3.750,5.2395) -- (3.875,5.2580) -- (4.000,5.2755) -- (4.125,5.2925) -- (4.250,5.3085) -- (4.375,5.3250) -- (4.500,5.3395) -- (4.625,5.3550) -- (4.750,5.3685) -- (4.875,5.3825) -- (5.000,5.3960) -- (5.125,5.4085) -- (5.250,5.4205) -- (5.375,5.4320) -- (5.500,5.4430) -- (5.625,5.4540) -- (5.750,5.4650) -- (5.875,5.4750) -- (6.000,5.4850)}
	\def\botu{(0.000,3.9440) -- (0.125,3.9970) -- (0.250,4.0475) -- (0.375,4.0985) -- (0.500,4.1470) -- (0.625,4.1940) -- (0.750,4.2400) -- (0.875,4.2850) -- (1.000,4.3280) -- (1.125,4.3695) -- (1.250,4.4100) -- (1.375,4.4495) -- (1.500,4.4880) -- (1.625,4.5245) -- (1.750,4.5595) -- (1.875,4.5940) -- (2.000,4.6275) -- (2.125,4.6600) -- (2.250,4.6910) -- (2.375,4.7205) -- (2.500,4.7495) -- (2.625,4.7780) -- (2.750,4.8040) -- (2.875,4.8305) -- (3.000,4.8550) -- (3.125,4.8790) -- (3.250,4.9025) -- (3.375,4.9255) -- (3.500,4.9470) -- (3.625,4.9670) -- (3.750,4.9875) -- (3.875,5.0070) -- (4.000,5.0255) -- (4.125,5.0435) -- (4.250,5.0605) -- (4.375,5.0780) -- (4.500,5.0935) -- (4.625,5.1090) -- (4.750,5.1235) -- (4.875,5.1385) -- (5.000,5.1520) -- (5.125,5.1645) -- (5.250,5.1775) -- (5.375,5.1900) -- (5.500,5.2020) -- (5.625,5.2130) -- (5.750,5.2240) -- (5.875,5.2340) -- (6.000,5.2450)}
	\def\cenu{(0.000,4.124) -- (0.125,4.172) -- (0.250,4.220) -- (0.375,4.266) -- (0.500,4.311) -- (0.625,4.356) -- (0.750,4.398) -- (0.875,4.440) -- (1.000,4.481) -- (1.125,4.521) -- (1.250,4.559) -- (1.375,4.596) -- (1.500,4.632) -- (1.625,4.667) -- (1.750,4.701) -- (1.875,4.734) -- (2.000,4.766) -- (2.125,4.797) -- (2.250,4.827) -- (2.375,4.855) -- (2.500,4.883) -- (2.625,4.910) -- (2.750,4.936) -- (2.875,4.961) -- (3.000,4.985) -- (3.125,5.009) -- (3.250,5.031) -- (3.375,5.053) -- (3.500,5.074) -- (3.625,5.094) -- (3.750,5.114) -- (3.875,5.132) -- (4.000,5.151) -- (4.125,5.168) -- (4.250,5.185) -- (4.375,5.201) -- (4.500,5.217) -- (4.625,5.232) -- (4.750,5.246) -- (4.875,5.260) -- (5.000,5.274) -- (5.125,5.287) -- (5.250,5.299) -- (5.375,5.311) -- (5.500,5.323) -- (5.625,5.334) -- (5.750,5.344) -- (5.875,5.355) -- (6.000,5.365)}
	\def\tubel{(0.000,3.2960) -- (0.125,3.3855) -- (0.250,3.4715) -- (0.375,3.5525) -- (0.500,3.6300) -- (0.625,3.7040) -- (0.750,3.7750) -- (0.875,3.8420) -- (1.000,3.9070) -- (1.125,3.9685) -- (1.250,4.0280) -- (1.375,4.0845) -- (1.500,4.1385) -- (1.625,4.1905) -- (1.750,4.2395) -- (1.875,4.2870) -- (2.000,4.3325) -- (2.125,4.3750) -- (2.250,4.4165) -- (2.375,4.4565) -- (2.500,4.4945) -- (2.625,4.5310) -- (2.750,4.5660) -- (2.875,4.5990) -- (3.000,4.6310) -- (3.125,4.6620) -- (3.250,4.6915) -- (3.375,4.7195) -- (3.500,4.7470) -- (3.625,4.7730) -- (3.750,4.7975) -- (3.875,4.8210) -- (4.000,4.8435) -- (4.125,4.8660) -- (4.250,4.8865) -- (4.375,4.9070) -- (4.500,4.9260) -- (4.625,4.9450) -- (4.750,4.9625) -- (4.875,4.9795) -- (5.000,4.9960) -- (5.125,5.0115) -- (5.250,5.0265) -- (5.375,5.0405) -- (5.500,5.0540) -- (5.625,5.0675) -- (5.750,5.0805) -- (5.875,5.0930) -- (6.000,5.1040) -- (6.000,4.8640) -- (5.875,4.8520) -- (5.750,4.8395) -- (5.625,4.8265) -- (5.500,4.8130) -- (5.375,4.7985) -- (5.250,4.7835) -- (5.125,4.7675) -- (5.000,4.7520) -- (4.875,4.7355) -- (4.750,4.7175) -- (4.625,4.6990) -- (4.500,4.6800) -- (4.375,4.6600) -- (4.250,4.6385) -- (4.125,4.6170) -- (4.000,4.5945) -- (3.875,4.5700) -- (3.750,4.5455) -- (3.625,4.5190) -- (3.500,4.4930) -- (3.375,4.4645) -- (3.250,4.4345) -- (3.125,4.4040) -- (3.000,4.3720) -- (2.875,4.3380) -- (2.750,4.3030) -- (2.625,4.2660) -- (2.500,4.2275) -- (2.375,4.1875) -- (2.250,4.1455) -- (2.125,4.1010) -- (2.000,4.0555) -- (1.875,4.0070) -- (1.750,3.9565) -- (1.625,3.9045) -- (1.500,3.8495) -- (1.375,3.7915) -- (1.250,3.7310) -- (1.125,3.6675) -- (1.000,3.6010) -- (0.875,3.5310) -- (0.750,3.4580) -- (0.625,3.3810) -- (0.500,3.3010) -- (0.375,3.2165) -- (0.250,3.1275) -- (0.125,3.0345) -- (0.000,2.9360) -- cycle}
	\def\topl{(0.000,3.2960) -- (0.125,3.3855) -- (0.250,3.4715) -- (0.375,3.5525) -- (0.500,3.6300) -- (0.625,3.7040) -- (0.750,3.7750) -- (0.875,3.8420) -- (1.000,3.9070) -- (1.125,3.9685) -- (1.250,4.0280) -- (1.375,4.0845) -- (1.500,4.1385) -- (1.625,4.1905) -- (1.750,4.2395) -- (1.875,4.2870) -- (2.000,4.3325) -- (2.125,4.3750) -- (2.250,4.4165) -- (2.375,4.4565) -- (2.500,4.4945) -- (2.625,4.5310) -- (2.750,4.5660) -- (2.875,4.5990) -- (3.000,4.6310) -- (3.125,4.6620) -- (3.250,4.6915) -- (3.375,4.7195) -- (3.500,4.7470) -- (3.625,4.7730) -- (3.750,4.7975) -- (3.875,4.8210) -- (4.000,4.8435) -- (4.125,4.8660) -- (4.250,4.8865) -- (4.375,4.9070) -- (4.500,4.9260) -- (4.625,4.9450) -- (4.750,4.9625) -- (4.875,4.9795) -- (5.000,4.9960) -- (5.125,5.0115) -- (5.250,5.0265) -- (5.375,5.0405) -- (5.500,5.0540) -- (5.625,5.0675) -- (5.750,5.0805) -- (5.875,5.0930) -- (6.000,5.1040)}
	\def\botl{(0.000,2.9360) -- (0.125,3.0345) -- (0.250,3.1275) -- (0.375,3.2165) -- (0.500,3.3010) -- (0.625,3.3810) -- (0.750,3.4580) -- (0.875,3.5310) -- (1.000,3.6010) -- (1.125,3.6675) -- (1.250,3.7310) -- (1.375,3.7915) -- (1.500,3.8495) -- (1.625,3.9045) -- (1.750,3.9565) -- (1.875,4.0070) -- (2.000,4.0555) -- (2.125,4.1010) -- (2.250,4.1455) -- (2.375,4.1875) -- (2.500,4.2275) -- (2.625,4.2660) -- (2.750,4.3030) -- (2.875,4.3380) -- (3.000,4.3720) -- (3.125,4.4040) -- (3.250,4.4345) -- (3.375,4.4645) -- (3.500,4.4930) -- (3.625,4.5190) -- (3.750,4.5455) -- (3.875,4.5700) -- (4.000,4.5945) -- (4.125,4.6170) -- (4.250,4.6385) -- (4.375,4.6600) -- (4.500,4.6800) -- (4.625,4.6990) -- (4.750,4.7175) -- (4.875,4.7355) -- (5.000,4.7520) -- (5.125,4.7675) -- (5.250,4.7835) -- (5.375,4.7985) -- (5.500,4.8130) -- (5.625,4.8265) -- (5.750,4.8395) -- (5.875,4.8520) -- (6.000,4.8640)}
	\def\cenl{(0.000,3.116) -- (0.125,3.210) -- (0.250,3.299) -- (0.375,3.384) -- (0.500,3.465) -- (0.625,3.543) -- (0.750,3.617) -- (0.875,3.687) -- (1.000,3.754) -- (1.125,3.818) -- (1.250,3.879) -- (1.375,3.938) -- (1.500,3.994) -- (1.625,4.047) -- (1.750,4.098) -- (1.875,4.147) -- (2.000,4.194) -- (2.125,4.238) -- (2.250,4.281) -- (2.375,4.322) -- (2.500,4.361) -- (2.625,4.398) -- (2.750,4.434) -- (2.875,4.469) -- (3.000,4.501) -- (3.125,4.533) -- (3.250,4.563) -- (3.375,4.592) -- (3.500,4.620) -- (3.625,4.646) -- (3.750,4.671) -- (3.875,4.696) -- (4.000,4.719) -- (4.125,4.741) -- (4.250,4.763) -- (4.375,4.783) -- (4.500,4.803) -- (4.625,4.822) -- (4.750,4.840) -- (4.875,4.857) -- (5.000,4.874) -- (5.125,4.890) -- (5.250,4.905) -- (5.375,4.920) -- (5.500,4.934) -- (5.625,4.947) -- (5.750,4.960) -- (5.875,4.972) -- (6.000,4.984)}
	\definecolor{cA}{gray}{0.93}
	\definecolor{cB}{gray}{0.80}
	\definecolor{cC}{gray}{0.58}
	\definecolor{cE}{gray}{0.25}
	\newcommand\axes{
		\draw[->,>=stealth,semithick] (0,0)--(6.35,0) node[right]{$x$};
		\draw[->,>=stealth,semithick] (0,0)--(0,7.3) node[above]{$y$};
	}
	\newcommand\edges[2]{
		\draw[#2] \csname top#1\endcsname; \draw[#2] \csname bot#1\endcsname;
	}
	\newcommand\faded{%
	  \edges{g}{black!25,very thin}
	  \foreach \k in {o,u,l}{\edges{\k}{black!25,very thin}}%
	}
\resizebox{0.65\textwidth}{!}{%
\begin{tikzpicture}[line cap=round,line join=round]
	\begin{scope}[xscale=1.85,yscale=0.74]
	 \fill[cA] \tubeg; \edges{g}{cE}
	 \fill[cB] \tubeo; \edges{o}{cE}
	 \fill[cB] \tubeb; \edges{b}{cE}
	 \fill[cC] \tubeu; \edges{u}{cE}
	 \fill[cC] \tubel; \edges{l}{cE}
	 \draw[dashed] \ceno;
	 \draw[dashed] \cenu; \draw[dashed] \cenl; \draw[dashed] \cenb;
	 \axes
	 \begin{scope}[font=\small,>=stealth]
	 \node (a1) at (0.75,6.75) {$\supp\psi_{\nu_1}$}; \draw[->] (a1)--(1.150,5.107);
	 \node (a2) at (2.15,7.0) {$\supp\psi_{\nu_1\nu_2}$}; \draw[->] (a2)--(2.300,5.036);
	 \node (a3) at (4.0,7.0) {$\supp\psi_{\nu_1\nu_2\nu_3}$}; \draw[->] (a3)--(4.100,5.191);
	 \node (a4) at (3.55,0.75) {$\supp\psi_{\nu_1\nu_2\tilde\nu_3}$}; \draw[->] (a4)--(3.200,4.532);
	 \node (a5) at (5.35,1.25) {$\supp\psi_{\nu_1\tilde\nu_2}$}; \draw[->] (a5)--(5.000,3.387);
	 \end{scope}
	 \node[font=\small] at (3.1,-0.75)
	   {(a) \(\supp\psi_{\nu_1\dotsb\nu_t}\) for \(1\le t\le3\)};
	\end{scope}
	\begin{scope}[yshift=-5.8cm,xscale=0.88,yscale=0.6]
	 \faded
	 \fill[cB] \tubeo;
	 \fill[white] (0.000,4.21400) -- (0.125,4.26000) -- (0.250,4.30575) -- (0.375,4.35025) -- (0.500,4.39350) --
	  (0.625,4.43650) -- (0.750,4.47750) -- (0.875,4.51800) -- (1.000,4.55750) -- (1.125,4.59625) --
	  (1.250,4.63300) -- (1.375,4.66925) -- (1.500,4.70450) -- (1.625,4.73875) -- (1.750,4.77175) --
	  (1.875,4.80400) -- (2.000,4.83525) -- (2.125,4.86550) -- (2.250,4.89450) -- (2.375,4.92225) --
	  (2.500,4.94975) -- (2.625,4.97650) -- (2.750,5.00200) -- (2.875,5.02625) -- (3.000,5.05000) --
	  (3.125,5.07350) -- (3.250,5.09525) -- (3.375,5.11675) -- (3.500,5.13750) -- (3.625,5.15750) --
	  (3.750,5.17675) -- (3.875,5.19500) -- (4.000,5.21325) -- (4.125,5.23025) -- (4.250,5.24675) --
	  (4.375,5.26300) -- (4.500,5.27825) -- (4.625,5.29350) -- (4.750,5.30725) -- (4.875,5.32125) --
	  (5.000,5.33500) -- (5.125,5.34775) -- (5.250,5.35975) -- (5.375,5.37150) -- (5.500,5.38300) --
	  (5.625,5.39400) -- (5.750,5.40450) -- (5.875,5.41500) -- (6.000,5.42500) -- (6.000,5.30500) --
	  (5.875,5.29450) -- (5.750,5.28400) -- (5.625,5.27350) -- (5.500,5.26250) -- (5.375,5.25050) --
	  (5.250,5.23825) -- (5.125,5.22575) -- (5.000,5.21300) -- (4.875,5.19925) -- (4.750,5.18475) --
	  (4.625,5.17050) -- (4.500,5.15525) -- (4.375,5.13950) -- (4.250,5.12275) -- (4.125,5.10575) --
	  (4.000,5.08825) -- (3.875,5.06950) -- (3.750,5.05075) -- (3.625,5.03050) -- (3.500,5.01050) --
	  (3.375,4.98925) -- (3.250,4.96675) -- (3.125,4.94400) -- (3.000,4.92000) -- (2.875,4.89575) --
	  (2.750,4.87000) -- (2.625,4.84400) -- (2.500,4.81625) -- (2.375,4.78775) -- (2.250,4.75900) --
	  (2.125,4.72850) -- (2.000,4.69675) -- (1.875,4.66400) -- (1.750,4.63025) -- (1.625,4.59575) --
	  (1.500,4.56000) -- (1.375,4.52275) -- (1.250,4.48450) -- (1.125,4.44525) -- (1.000,4.40450) --
	  (0.875,4.36250) -- (0.750,4.31900) -- (0.625,4.27500) -- (0.500,4.22900) -- (0.375,4.18225) --
	  (0.250,4.13375) -- (0.125,4.08450) -- (0.000,4.03400) -- cycle;
	 \fill[white] (0.000,3.20600) -- (0.125,3.29775) -- (0.250,3.38525) -- (0.375,3.46825) -- (0.500,3.54750) --
	  (0.625,3.62350) -- (0.750,3.69600) -- (0.875,3.76450) -- (1.000,3.83050) -- (1.125,3.89325) --
	  (1.250,3.95350) -- (1.375,4.01125) -- (1.500,4.06625) -- (1.625,4.11875) -- (1.750,4.16875) --
	  (1.875,4.21700) -- (2.000,4.26325) -- (2.125,4.30650) -- (2.250,4.34875) -- (2.375,4.38925) --
	  (2.500,4.42775) -- (2.625,4.46450) -- (2.750,4.50000) -- (2.875,4.53400) -- (3.000,4.56600) --
	  (3.125,4.59750) -- (3.250,4.62725) -- (3.375,4.65575) -- (3.500,4.68350) -- (3.625,4.70950) --
	  (3.750,4.73425) -- (3.875,4.75850) -- (4.000,4.78125) -- (4.125,4.80350) -- (4.250,4.82475) --
	  (4.375,4.84500) -- (4.500,4.86450) -- (4.625,4.88350) -- (4.750,4.90125) -- (4.875,4.91825) --
	  (5.000,4.93500) -- (5.125,4.95075) -- (5.250,4.96575) -- (5.375,4.98025) -- (5.500,4.99400) --
	  (5.625,5.00725) -- (5.750,5.02025) -- (5.875,5.03250) -- (6.000,5.04400) -- (6.000,4.92400) --
	  (5.875,4.91200) -- (5.750,4.89975) -- (5.625,4.88675) -- (5.500,4.87350) -- (5.375,4.85925) --
	  (5.250,4.84425) -- (5.125,4.82875) -- (5.000,4.81300) -- (4.875,4.79625) -- (4.750,4.77875) --
	  (4.625,4.76050) -- (4.500,4.74150) -- (4.375,4.72150) -- (4.250,4.70075) -- (4.125,4.67900) --
	  (4.000,4.65675) -- (3.875,4.63300) -- (3.750,4.60825) -- (3.625,4.58250) -- (3.500,4.55650) --
	  (3.375,4.52825) -- (3.250,4.49875) -- (3.125,4.46850) -- (3.000,4.43650) -- (2.875,4.40350) --
	  (2.750,4.36850) -- (2.625,4.33200) -- (2.500,4.29425) -- (2.375,4.25475) -- (2.250,4.21325) --
	  (2.125,4.16950) -- (2.000,4.12475) -- (1.875,4.07700) -- (1.750,4.02725) -- (1.625,3.97575) --
	  (1.500,3.92175) -- (1.375,3.86475) -- (1.250,3.80500) -- (1.125,3.74275) -- (1.000,3.67750) --
	  (0.875,3.60900) -- (0.750,3.53750) -- (0.625,3.46200) -- (0.500,3.38300) -- (0.375,3.30025) --
	  (0.250,3.21325) -- (0.125,3.12225) -- (0.000,3.02600) -- cycle;
	 \edges{o}{cE}
	 \edges{u}{black!30,very thin}
	 \edges{l}{black!30,very thin}
	 \axes
	 \node[font=\small] at (3.1,-1.05)
	   {(b) \(\supp\Psi_{\nu_1\nu_2}\)};
	\end{scope}
	\begin{scope}[yshift=-5.8cm,xshift=6.1cm,xscale=0.88,yscale=0.6]
	 \faded
	 \fill[cC] \tubeu;
	 \edges{u}{cE}
	 \axes
	 \node[font=\small] at (3.1,-1.05)
	   {(c) \(\supp\Psi_{\nu_1\nu_2\nu_3}\)};
	\end{scope}
\end{tikzpicture}%
}
\caption{The supports of the cutoffs for sufficiently large \(x\). The dashed curves in (a) are the curves \(y=[\gamma_{\nu_t}]_{\le t}(x)\) of the clusters.}
\label{fig:cutoff_supports}
\end{figure}

\subsection{Adapted coordinates and normal crossing} \label{subsec:piece_hessian_scales}

For each cluster \(\cR_{\nu_1\dotsb\nu_t}\) with \(t\ge1\), we use the adapted coordinates \((x,Y)=\Phi_{\nu_1\dotsb\nu_t}(x,y)\) defined by \eqref{eq:adapted_coordinate}:
	\[
		\Phi_{\nu_1\dotsb\nu_t}(x,y)
		=
		\begin{cases}
			(x,y-\gamma_{\nu_t}(x)),
				&\text{if }\cR_{\nu_1\dotsb\nu_t}=\set{\gamma_{\nu_t}},\\
			(x,y-[\gamma_{\nu_t}]_{\le t}(x)),
				&\text{otherwise}.
		\end{cases}
	\]
In the adapted coordinates \((x,Y)\), the Hessian has the absolutely convergent expansion
	\begin{equation} \label{eq:adapted_expansion}
		\paren[\big]{P_{xy}\circ\Phi_{\nu_1\dotsb\nu_t}^{-1}}(x,Y)
		=\sum_{\fm\in\Lambda_{\nu_1\dotsb\nu_t}}
			a_\fm x^{m_1}Y^{m_2}
		\quad\text{for }x\ge1/\epsilon\text{ and }Y\in\R,
	\end{equation}
where \(\Lambda_{\nu_1\dotsb\nu_t}\defeq\Lambda\paren[\big]{P_{xy}\circ\Phi_{\nu_1\dotsb\nu_t}^{-1}}\) is the Taylor support of the resolved Hessian.

\Lemma{Normal crossing on the cutoff supports}{\label{lemma:normal_crossing_pieces}
The Hessian \(P_{xy}\) is normal crossing in suitable coordinates on the support of each cutoff:
\begin{enumerate}[label=\rm(N\arabic*)]
	\item \label{item:NC1}
		The Hessian \(P_{xy}\) is normal crossing on \(\supp\Psi_0\cap D_{B}(\epsilon)\).
	\item \label{item:NC2}
		For every cluster \(\cR_{\nu_1\dotsb\nu_t}\) with \(t\ge1\), the function \(P_{xy}\circ\Phi_{\nu_1\dotsb\nu_t}^{-1}\) is normal crossing on \(\supp\paren[\big]{\Psi_{\nu_1\dotsb\nu_t}\circ\Phi_{\nu_1\dotsb\nu_t}^{-1}}\cap\set{x\ge1/\epsilon}\), that is, in view of \eqref{eq:adapted_expansion},
			\[
				\abs[\big]{\paren[\big]{P_{xy}\circ\Phi_{\nu_1\dotsb\nu_t}^{-1}}(x,Y)}
				\approx
				\sum_{\fm\in\Lambda_{\nu_1\dotsb\nu_t}}
					\abs[\big]{a_\fm x^{m_1}Y^{m_2}}.
			\]
\end{enumerate}
}
\pf{
By our choices of \(\epsilon\) in \Cref{subsec:descending_chains,subsec:cutoffs}, the factorization
	\[
		P_{xy}(x,y)
		=U(x,y)\,x^My^N\prod_{\gamma\in\cR}\paren[\big]{y-\gamma(x)}^{k_\gamma}
	\]
holds on \(\supp\Psi_0\cap D_{B}(\epsilon)\) and on \(\supp\Psi_{\nu_1\dotsb\nu_t}\cap\set{x\ge1/\epsilon}\) for every cluster \(\cR_{\nu_1\dotsb\nu_t}\) with \(t\ge1\). For \(\gamma\in\cR\) with \(\gamma\neq\gamma_\R\), let \(c_r(\gamma)\) be the first nonreal coefficient of \(\gamma\). By \eqref{eq:real_initial_part}, each such \(\gamma\) satisfies \(|y-\gamma(x)|\approx|y-\gamma_\R(x)|+|x|^{\beta_r(\gamma)}\), and \(|x|^{\beta_r(\gamma)}\) is comparable to the sum of the absolute values of the terms of \(\gamma-\gamma_\R\). Therefore it suffices to show that each factor of
	\begin{equation} \label{eq:real_hessian}
		U(x,y)\,x^My^N\prod_{\gamma_\nu\in\cR_\R}\paren[\big]{y-\gamma_\nu(x)}^{k_\nu}
	\end{equation}
is normal crossing on the sets in \ref{item:NC1} and \ref{item:NC2}, where \(k_\nu\defeq\sum_{\gamma\in\cR:\,\gamma_\R=\gamma_\nu}k_\gamma\).

We first prove \ref{item:NC1}. By the definition \eqref{eq:trunc_piece_cutoff(a)}, the cutoff is
	\[
		\Psi_0(x,y)
		=1-\sum_{\nu_1}
			\psi\paren[\Big]{\frac{y-c_1(\gamma_{\nu_1})x^{\beta_1(\gamma_{\nu_1})}}{\epsilon_0x^{\beta_1(\gamma_{\nu_1})}}}.
	\]
The factor \(U(x,y)\) is normal crossing by \Cref{thm:Puiseux_factorizations}, and \(x^My^N\) is a monomial. It remains to show that each factor \(y-\gamma_\nu(x)\) in \eqref{eq:real_hessian} is normal crossing. Let \(\gamma_\nu\in\cR_\R\). Then \(\gamma_\nu\) shares its first term with \(\gamma_{\nu_1}\) for some \(\nu_1\), so the cutoff \(\Psi_0\) gives \(\abs[\big]{y-c_1(\gamma_\nu)x^{\beta_1(\gamma_\nu)}}\ge\frac{\epsilon_0}{2}|x|^{\beta_1(\gamma_\nu)}\). Hence, by \eqref{eq:tail_condition},
	\[
		|y-\gamma_\nu(x)|
		=\abs[\Big]{y-c_1(\gamma_\nu)x^{\beta_1(\gamma_\nu)}-\sum_{j\ge2}c_j(\gamma_\nu)x^{\beta_j(\gamma_\nu)}}
		\approx\abs[\big]{y-c_1(\gamma_\nu)x^{\beta_1(\gamma_\nu)}}
		\approx|y|+|x|^{\beta_1(\gamma_\nu)}.
	\]
Therefore every factor of \eqref{eq:real_hessian} is normal crossing on \(\supp\Psi_0\cap D_{B}(\epsilon)\), which proves \ref{item:NC1}.

We next prove \ref{item:NC2}. Fix a cluster \(\cR_{\nu_1\dotsb\nu_t}\) with \(t\ge1\).

\textbf{Case 1: \(\cR_{\nu_1\dotsb\nu_t}\) is not a singleton.}
Here,
	\[
		\Phi_{\nu_1\dotsb\nu_t}^{-1}(x,Y)=(x,Y+[\gamma_{\nu_t}]_{\le t}(x)).
	\]
Substituting \(y=Y+[\gamma_{\nu_t}]_{\le t}(x)\) in \eqref{eq:real_hessian}, we need to show that each factor of
	\begin{equation} \label{eq:real_hessian@Y}
		U\paren[\big]{x,Y+[\gamma_{\nu_t}]_{\le t}(x)}\,
		x^M\paren[\big]{Y+[\gamma_{\nu_t}]_{\le t}(x)}^N
		\prod_{\gamma_\nu\in\cR_\R}
			\paren[\big]{Y+[\gamma_{\nu_t}]_{\le t}(x)-\gamma_\nu(x)}^{k_\nu}
	\end{equation}
is normal crossing. By the definition \eqref{eq:trunc_piece_cutoff(b)}, the cutoff is
	\begin{equation} \label{eq:adapted_cutoff}
		\paren[\big]{\Psi_{\nu_1\dotsb\nu_t}\circ\Phi_{\nu_1\dotsb\nu_t}^{-1}}(x,Y)
		=\psi\paren[\Big]{\frac{Y}{\epsilon_0x^{\beta_t(\gamma_{\nu_t})}}}
			\paren[\bigg]{1-\sum_{\nu_{t+1}}
				\psi\paren[\Big]{
					\frac{Y-c_{t+1}(\gamma_{\nu_{t+1}})x^{\beta_{t+1}(\gamma_{\nu_{t+1}})}}
					{\epsilon_0x^{\beta_{t+1}(\gamma_{\nu_{t+1}})}}}},
	\end{equation}
because \([\gamma_{\nu_{t+1}}]_{\le t+1}-[\gamma_{\nu_t}]_{\le t}=c_{t+1}(\gamma_{\nu_{t+1}})x^{\beta_{t+1}(\gamma_{\nu_{t+1}})}\). Since \(\abs[\big]{[\gamma_{\nu_t}]_{\le t}(x)}\approx|x|^{\beta_1(\gamma_{\nu_t})}\) and the first factor in \eqref{eq:adapted_cutoff} gives \(|Y|\le\epsilon_0|x|^{\beta_t(\gamma_{\nu_t})}\), we have \(\abs[\big]{Y+[\gamma_{\nu_t}]_{\le t}(x)}\approx|x|^{\beta_1(\gamma_{\nu_t})}\). Hence the first three factors in \eqref{eq:real_hessian@Y} are normal crossing. It remains to show that each factor \(Y+[\gamma_{\nu_t}]_{\le t}(x)-\gamma_\nu(x)\) of the product
	\[
		\begin{aligned}
			&\prod_{\gamma_\nu\in\cR_\R}
				\paren[\big]{Y+[\gamma_{\nu_t}]_{\le t}(x)-\gamma_\nu(x)}^{k_\nu}\\
			&=\prod_{\gamma_\nu\notin\cR_{\nu_1\dotsb\nu_t}}
				\paren[\big]{Y+[\gamma_{\nu_t}]_{\le t}(x)-\gamma_\nu(x)}^{k_\nu}
			\times\prod_{\gamma_\nu\in\cR_{\nu_1\dotsb\nu_t}}
				\paren[\big]{Y+[\gamma_{\nu_t}]_{\le t}(x)-\gamma_\nu(x)}^{k_\nu}
		\end{aligned}
	\]
is normal crossing. We treat the factors of the two products on the right-hand side in turn.

\emph{Case 1-1: \(\gamma_\nu\notin\cR_{\nu_1\dotsb\nu_t}\).}
In this case, \(\gamma_\nu\) shares only its first \(s\) terms with \(\gamma_{\nu_t}\) for some \(0\le s\le t-1\). Then
	\[
		\begin{aligned}
			\abs[\big]{Y+[\gamma_{\nu_t}]_{\le t}(x)-\gamma_\nu(x)}
			&=\abs[\Big]{Y+\sum_{j=s+1}^tc_j(\gamma_{\nu_t})x^{\beta_j(\gamma_{\nu_t})}
				-\sum_{j\ge s+1}c_j(\gamma_\nu)x^{\beta_j(\gamma_\nu)}}\\
			&\approx|Y|+|x|^{\beta_{s+1}(\gamma_{\nu_t})}+|c_{s+1}(\gamma_\nu)||x|^{\beta_{s+1}(\gamma_\nu)}
		\end{aligned}
	\]
by \eqref{eq:epsilon_choice@trunc} and \eqref{eq:tail_condition}, because \(|Y|\le\epsilon_0|x|^{\beta_t(\gamma_{\nu_t})}\le\epsilon_0|x|^{\beta_{s+1}(\gamma_{\nu_t})}\). Here \(c_{s+1}(\gamma_\nu)=0\) if \(\gamma_\nu=[\gamma_{\nu_t}]_{\le s}\).

\emph{Case 1-2: \(\gamma_\nu\in\cR_{\nu_1\dotsb\nu_t}\).}
In this case, \(\gamma_\nu\) shares its first \(t\) terms with \(\gamma_{\nu_t}\). Then
	\[
		\begin{aligned}
			\abs[\big]{Y+[\gamma_{\nu_t}]_{\le t}(x)-\gamma_\nu(x)}
			&=\abs[\Big]{Y-c_{t+1}(\gamma_\nu)x^{\beta_{t+1}(\gamma_\nu)}-\sum_{j\ge t+2}c_j(\gamma_\nu)x^{\beta_j(\gamma_\nu)}}\\
			&\approx\abs[\big]{Y-c_{t+1}(\gamma_\nu)x^{\beta_{t+1}(\gamma_\nu)}}
			\approx|Y|+|c_{t+1}(\gamma_\nu)||x|^{\beta_{t+1}(\gamma_\nu)}
		\end{aligned}
	\]
by \eqref{eq:tail_condition}, because the second factor in \eqref{eq:adapted_cutoff} gives \(\abs[\big]{Y-c_{t+1}(\gamma_\nu)x^{\beta_{t+1}(\gamma_\nu)}}\ge\frac{\epsilon_0}{2}|x|^{\beta_{t+1}(\gamma_\nu)}\) whenever \(c_{t+1}(\gamma_\nu)\neq0\). Here \(c_{t+1}(\gamma_\nu)=0\) if \(\gamma_\nu=[\gamma_{\nu_t}]_{\le t}\).

Therefore every factor of \eqref{eq:real_hessian@Y} is normal crossing, which gives \ref{item:NC2} in Case 1.

\textbf{Case 2: \(\cR_{\nu_1\dotsb\nu_t}=\set{\gamma_{\nu_t}}\) is a singleton.}
Here,
	\[
		\Phi_{\nu_1\dotsb\nu_t}^{-1}(x,Y)=(x,Y+\gamma_{\nu_t}(x)).
	\]
Substituting \(y=Y+\gamma_{\nu_t}(x)\) in \eqref{eq:real_hessian}, we need to show that each factor of
	\begin{equation} \label{eq:real_hessian@Y_singleton}
		U\paren[\big]{x,Y+\gamma_{\nu_t}(x)}\,
		x^M\paren[\big]{Y+\gamma_{\nu_t}(x)}^N
		\prod_{\gamma_\nu\in\cR_\R}
			\paren[\big]{Y+\gamma_{\nu_t}(x)-\gamma_\nu(x)}^{k_\nu}
	\end{equation}
is normal crossing. By the definition \eqref{eq:trunc_piece_cutoff(c)}, the cutoff is
	\[
		\paren[\big]{\Psi_{\nu_1\dotsb\nu_t}\circ\Phi_{\nu_1\dotsb\nu_t}^{-1}}(x,Y)
		=\psi\paren[\Big]{
			\frac{Y+\gamma_{\nu_t}(x)-[\gamma_{\nu_t}]_{\le t}(x)}
			{\epsilon_0x^{\beta_t(\gamma_{\nu_t})}}}.
	\]
On \(\supp\paren[\big]{\Psi_{\nu_1\dotsb\nu_t}\circ\Phi_{\nu_1\dotsb\nu_t}^{-1}}\cap\set{x\ge1/\epsilon}\), this cutoff gives \(\abs[\big]{Y+\gamma_{\nu_t}(x)-[\gamma_{\nu_t}]_{\le t}(x)}\le\epsilon_0|x|^{\beta_t(\gamma_{\nu_t})}\), so \eqref{eq:tail_condition} with \(\beta=\beta_t(\gamma_{\nu_t})\) yields
	\begin{equation} \label{eq:adapted_support_bound}
		|Y|
		\le\epsilon_0|x|^{\beta_t(\gamma_{\nu_t})}
			+\abs[\big]{\gamma_{\nu_t}(x)-[\gamma_{\nu_t}]_{\le t}(x)}
		\le2\epsilon_0|x|^{\beta_t(\gamma_{\nu_t})}.
	\end{equation}
As in Case~1, the first three factors in \eqref{eq:real_hessian@Y_singleton} are normal crossing. It remains to show that each factor \(Y+\gamma_{\nu_t}(x)-\gamma_\nu(x)\) of the product
	\[
		\begin{aligned}
			&\prod_{\gamma_\nu\in\cR_\R}
				\paren[\big]{Y+\gamma_{\nu_t}(x)-\gamma_\nu(x)}^{k_\nu}\\
			&=\prod_{\gamma_\nu\notin\cR_{\nu_1\dotsb\nu_t}}
				\paren[\big]{Y+\gamma_{\nu_t}(x)-\gamma_\nu(x)}^{k_\nu}
			\times\prod_{\gamma_\nu\in\cR_{\nu_1\dotsb\nu_t}}
				\paren[\big]{Y+\gamma_{\nu_t}(x)-\gamma_\nu(x)}^{k_\nu}
		\end{aligned}
	\]
is normal crossing. We treat the factors of the two products on the right-hand side in turn.

\emph{Case 2-1: \(\gamma_\nu\notin\cR_{\nu_1\dotsb\nu_t}\).}
In this case, \(\gamma_\nu\) shares only its first \(s\) terms with \(\gamma_{\nu_t}\) for some \(0\le s\le t-1\). Then
	\[
		\begin{aligned}
			\abs[\big]{Y+\gamma_{\nu_t}(x)-\gamma_\nu(x)}
			&=\abs[\Big]{Y+\sum_{j\ge s+1}c_j(\gamma_{\nu_t})x^{\beta_j(\gamma_{\nu_t})}
				-\sum_{j\ge s+1}c_j(\gamma_\nu)x^{\beta_j(\gamma_\nu)}}\\
			&\approx|Y|+|x|^{\beta_{s+1}(\gamma_{\nu_t})}+|c_{s+1}(\gamma_\nu)||x|^{\beta_{s+1}(\gamma_\nu)}
		\end{aligned}
	\]
by \eqref{eq:epsilon_choice@trunc} and \eqref{eq:tail_condition}, because \(|Y|\le2\epsilon_0|x|^{\beta_t(\gamma_{\nu_t})}\le2\epsilon_0|x|^{\beta_{s+1}(\gamma_{\nu_t})}\) by \eqref{eq:adapted_support_bound}. Here \(c_{s+1}(\gamma_\nu)=0\) if \(\gamma_\nu=[\gamma_{\nu_t}]_{\le s}\).

\emph{Case 2-2: \(\gamma_\nu\in\cR_{\nu_1\dotsb\nu_t}\).}
In this case, \(\gamma_\nu=\gamma_{\nu_t}\), so the second product on the right-hand side is the monomial \(Y^{k_{\nu_t}}\).

Therefore every factor of \eqref{eq:real_hessian@Y_singleton} is normal crossing, which gives \ref{item:NC2} in Case 2.
}

We now prove \Cref{thm:resolution} by combining the partition of unity \eqref{eq:trunc_partition} with \Cref{lemma:normal_crossing_pieces}.

\Pf{Proof of \Cref{thm:resolution}}{
Fix \(\epsilon>0\) so small that the conclusions of \Cref{subsec:descending_chains,subsec:cutoffs} and \Cref{lemma:normal_crossing_pieces} hold. For the cutoffs \(\Psi_0\) and \(\Psi_{\nu_1\dotsb\nu_t}\) in \Cref{def:cutoffs}, the partition \eqref{eq:trunc_partition} is precisely \eqref{eq:resolution_partition}. Since \(\psi_\infty\) is supported in \(D_B(\epsilon)\cap\set{x>0}\) and hence vanishes for \(x<1/\epsilon\), this partition gives the decomposition \eqref{eq:resolution_decomposition}.

By the first factor in \eqref{eq:adapted_cutoff} for a nonsingleton cluster and by \eqref{eq:adapted_support_bound} for a singleton, we have
	\[
		\supp\paren[\big]{\Psi_{\nu_1\dotsb\nu_t}
			\circ\Phi_{\nu_1\dotsb\nu_t}^{-1}}
			\cap\set{x\ge1/\epsilon}
		\subset
			\set[\big]{(x,Y):x\ge1/\epsilon,\,
				|Y|\le2\epsilon_0|x|^{\beta_t(\gamma_{\nu_t})}}
		\subset D_{B_{\nu_1\dotsb\nu_t}},
	\]
which proves \ref{item:resolution_regions}. Finally, \Cref{lemma:normal_crossing_pieces} gives \ref{item:resolution_comparable}.
}


\section{Newton pairs and convex geometry} \label{sec:convex}

We first show that the family \(\fN_\cB(P)\) in \Cref{def:newton_family} does not depend on the choice of \(\cB\).

\Prop{}{\label{prop:newton_family}
Let \(P\in\R[x,y]\) satisfy \(P_{xy}\not\equiv0\), and let \(\fN(P)\) be the family of all Newton pairs of \(P\) defined in \Cref{def:newton_family}, taken over all points of \(\R^2\cup(\set{\infty}\times\R^*)\) and all clusters.
\begin{enumerate}[label=\rm(P\arabic*)]
	\item \label{item:newton_family_exist}
		The family \(\fN(P)\) is finite. Moreover, there exist a finite set \(F\subset\R^2\cup(\set{\infty}\times\R^*)\) and a function \(\epsilon^*\colon(\R^*)^2\to(0,1)\), both depending only on \(P\), such that every Newton pair in \(\fN(P)\) occurs at some point of \(F\), and
			\begin{equation} \label{eq:separation}
				N\paren[\big]{(x,y),\epsilon^*(x,y)}
				\cap N\paren[\big]{(x_0,y_0),\epsilon^*(x,y)}
				=\emptyset
			\end{equation}
		for every \((x,y)\in(\R^*)^2\) and every \((x_0,y_0)\in F\setminus\set{(x,y)}\).
	\item \label{item:newton_family_indep}
		Let \(\epsilon^*\) be as in \ref{item:newton_family_exist}. For all finite sets \(\cB\subset(\R^*)^2\) and all radii \(\epsilon_i\) satisfying
			\begin{equation} \label{eq:cover_B}
				\R^2=\bigcup_{(x_i,y_i)\in\cB}
					N\paren[\big]{(x_i,y_i),\epsilon_i/16},
				\quad\text{where }0<\epsilon_i\le\epsilon^*(x_i,y_i),
			\end{equation}
		we have \(\fN_\cB(P)=\fN(P)\). In particular, the families \(\fN_\cB(P)\) of Newton pairs in \Cref{def:newton_family} coincide for all choices of \(\cB\) and \(\epsilon_i\) satisfying \eqref{eq:cover_B}.
\end{enumerate}
}
\pf{
To prove \ref{item:newton_family_exist}, we first consider \(P(x,y)\) among the four polynomials in \eqref{eq:four_polynomials}. Recall from \Cref{def:newton_family} that the Newton pairs at finite points and the Newton pairs of the clusters \(\cR_0\) at points at infinity are given by
	\[
		\begin{aligned}
			&\P_\loc(x_i,y_i)
			=\bN\paren[\big]{P_{xy}\circ\tau_{(x_i,y_i)},\,D_{B_i}},
			\qquad &\bv_\loc&=(1,1),\\
			&\P_0
			=\bN\paren[\big]{P_{xy}\circ\tau_{(x_i,y_i)},\,D_{B_i}},
			\qquad &\bv_0&=(1,1).
		\end{aligned}
	\]
By \Cref{def:NP}, each of these polygons depends only on the Taylor support \(\Lambda\paren[\big]{P_{xy}\circ\tau_{(x_i,y_i)}}\) and on \(B_i\). Each Taylor support is a subset of the finite set \(\set[\big]{\fm\in\Z_{\ge0}^2:m_1+m_2\le\deg P_{xy}}\), and \(B_i\) is one of the sets in \eqref{eq:B_i}. Hence only finitely many Newton pairs of these two types occur. For each such pair, choose a point at which the pair occurs, and denote the chosen points by \((a_1,b_1),\dotsc,(a_M,b_M)\).

It remains to consider the Newton pairs of clusters \(\cR_{\nu_1\dotsb\nu_t}\) with \(t\ge1\) at points at infinity. Recall from \Cref{def:newton_family} that
	\[
		\P_{\nu_1\dotsb\nu_t}
		=\bN\paren[\big]{
			P_{xy}\circ\tau_{(x_i,y_i)}\circ\Phi_{\nu_1\dotsb\nu_t}^{-1},
			\,D_{B_{\nu_1\dotsb\nu_t}}},
		\qquad
		\bv_{\nu_1\dotsb\nu_t}
		=(1-\beta_1(\gamma_{\nu_t}),2).
	\]
Each cluster \(\cR_{\nu_1\dotsb\nu_t}\) consists of real initial parts of the Puiseux series in the factorization of \(P_{xy}\circ\tau_{(x_i,y_i)}\). Suppose that such a cluster occurs at a point \((\infty,b)\) with \(b\in\R\). Since \(P_{xy}\circ\tau_{(\infty,b)}(x,y)=P_{xy}(x,y+b)\), \Cref{thm:Puiseux_factorizations}\,\ref{item:factorization_near_infty_0} gives a convergent Puiseux series \(\gamma\) in \(x^{-1}\) with complex coefficients such that
	\[
		P_{xy}(x,b+\gamma(x))\equiv0
		\quad\text{and}\quad
		\gamma(x)\to0\quad\text{as }x\toinf.
	\]
Write \(P_{xy}(x,y)=\sum_{j=0}^d g_j(y)x^j\), where each \(g_j\) is a polynomial in \(y\) and \(g_d\not\equiv0\). Then
	\[
		g_d(b)=\lim_{x\toinf}g_d(b+\gamma(x))
		=\lim_{x\toinf}x^{-d}P_{xy}(x,b+\gamma(x))=0.
	\]
Since \(g_d\) is a nonzero polynomial in \(y\), \(g_d\) has only finitely many real zeros. Denote the real zeros of \(g_d\) by \(b_1^{\prime},\dotsc,b_{M^{\prime}}^{\prime}\), and set
	\[
		F_1\defeq\set{(a_1,b_1),\dotsc,(a_M,b_M)}
		\cup\set{(\infty,b_1^{\prime}),\dotsc,
			(\infty,b_{M^{\prime}}^{\prime}),(\infty,\infty)}.
	\]
Then every Newton pair for \(P(x,y)\) occurs at some point of the finite set \(F_1\). Since there are only finitely many clusters at each point at infinity by \Cref{subsec:descending_chains}, the Newton pairs for \(P(x,y)\) form a finite family.

The same argument gives finite sets \(F_2\), \(F_3\), and \(F_4\) for the other three polynomials \(P(-x,y)\), \(P(y,x)\), and \(P(y,-x)\) in \eqref{eq:four_polynomials}. Set \(F\defeq F_1\cup F_2\cup F_3\cup F_4\). Then \(\fN(P)\) is finite, and every Newton pair in \(\fN(P)\) occurs at some point of \(F\). Since \(F\) is finite, for each \((x,y)\in(\R^*)^2\) we may choose \(\epsilon^*(x,y)\in(0,1)\) so small that \eqref{eq:separation} holds for every \((x_0,y_0)\in F\setminus\set{(x,y)}\). This proves \ref{item:newton_family_exist}.

We next prove \ref{item:newton_family_indep}. Let \(\cB\) and the radii \(\epsilon_i\) be as in \eqref{eq:cover_B}, and set
	\[
		\epsilon_{\min}\defeq\min\set{\epsilon_i : (x_i,y_i)\in\cB}>0.
	\]
For each \((x_0,y_0)\in F\), \eqref{eq:cover_B} implies that \(N\paren[\big]{(x_0,y_0),\epsilon_{\min}}\) meets \(N\paren[\big]{(x_i,y_i),\epsilon_i/16}\) for some \((x_i,y_i)\in\cB\). Since \(\epsilon_{\min}\le\epsilon_i\le\epsilon^*(x_i,y_i)\), it follows that
	\[
		N\paren[\big]{(x_i,y_i),\epsilon^*(x_i,y_i)}
		\cap N\paren[\big]{(x_0,y_0),\epsilon^*(x_i,y_i)}
		\neq\emptyset,
	\]
so \eqref{eq:separation} with \((x,y)=(x_i,y_i)\) gives \((x_i,y_i)=(x_0,y_0)\). Hence \(F\subseteq\cB\). By the choice of \(F\), every Newton pair in \(\fN(P)\) occurs at some point of \(\cB\), so \(\fN_\cB(P)=\fN(P)\).

Since we chose \(F\) and \(\epsilon^*\) in terms of the four polynomials in \eqref{eq:four_polynomials} alone, the equality \(\fN_\cB(P)=\fN(P)\) holds for every finite set \(\cB\) and all radii \(\epsilon_i\) satisfying \eqref{eq:cover_B}. In particular, \(\fN_\cB(P)\) is independent of both the choice of the radii \(\epsilon_i\) and the choice of the finite set \(\cB\).
}

Recall from \Cref{subsubsec:reduction} that the phase of each operator \(T^\lambda_\infty\) in \eqref{eq:T_nbhd} is obtained by composing one of the polynomials \(P(x,y)\), \(P(-x,y)\), \(P(y,x)\), and \(P(y,-x)\) in \eqref{eq:four_polynomials} with the translation \(\tau_{(x_i,y_i)}\) in \eqref{eq:translation}. For the rest of this section, we fix one such operator and write \(P\) for its phase. As in \eqref{eq:model_B}, we have \(B=\set{(-1,0),(0,1)}\) at \((\infty,0)\) and \(B=\set{(-1,0),(0,-1)}\) at \((\infty,\infty)\).

In \Cref{subsec:pairs_boxes}, we connect each operator in \eqref{eq:resolution_decomposition} to the corresponding Newton pair. In \Cref{subsec:dual_faces}, we describe the dual cones and the dual faces of the Newton polygons \(\P_0\) and \(\P_{\nu_1\dotsb\nu_t}\). In \Cref{subsec:pairs_along_chains}, we establish the rigidity of supporting lines along descending chains of clusters.

\subsection{Newton pairs and admissible boxes} \label{subsec:pairs_boxes}

By \Cref{thm:resolution}, the operator \(T^\lambda_\infty\) in \eqref{eq:T_nbhd} is the sum \eqref{eq:resolution_decomposition} of the operators
	\[
		\begin{aligned}
			T^\lambda_0f(x)
			&=\int_\R\ee^{\ii\lambda P(x,y)}
				\psi_\infty(x,y)\Psi_0(x,y)f(y)\dy,\\
			T^\lambda_{\nu_1\dotsb\nu_t}f(x)
			&=\int_\R\ee^{\ii\lambda P(x,y)}
				\psi_\infty(x,y)\Psi_{\nu_1\dotsb\nu_t}(x,y)f(y)\dy.
		\end{aligned}
	\]
We associate with \(T^\lambda_0\) the Newton pair \((\P_0,\bv_0)\), and with each \(T^\lambda_{\nu_1\dotsb\nu_t}\) the Newton pair \((\P_{\nu_1\dotsb\nu_t},\allowbreak\bv_{\nu_1\dotsb\nu_t})\) in \Cref{def:newton_family}. We now verify, for each operator, that the Newton polygon \(\P\) records the exponents of the Hessian in the corresponding coordinates and that the vector \(\bv\) records the area scale of the boxes used to estimate the operator in the original coordinates.

\emph{The operator \(T^\lambda_0\).}
The cutoff \(\psi_\infty\) is supported in \(D_{B}(\epsilon)\simeq D_{B}\), and by \Cref{thm:resolution}\,\ref{item:resolution_comparable}, the Hessian \(P_{xy}\) is normal crossing on \(\supp\Psi_0\cap D_{B}(\epsilon)\). Hence the Newton polygon of \(T^\lambda_0\) is
	\[
		\P_0
		=\bN\paren[\big]{P_{xy},D_{B}}.
	\]
A dyadic box where \(|x|\approx2^{-j_1}\) and \(|y|\approx2^{-j_2}\) has area \(\approx2^{-j_1}2^{-j_2}=2^{-J\cdot(1,1)}\) for \(J=(j_1,j_2)\), which justifies the choice of \(\bv_0=(1,1)\) in \Cref{def:newton_family}.

\emph{The operators \(T^\lambda_{\nu_1\dotsb\nu_t}\) with \(t\ge1\).}
In the adapted coordinates \((x,Y)=\Phi_{\nu_1\dotsb\nu_t}(x,y)\) defined in \eqref{eq:adapted_coordinate}, \Cref{thm:resolution}\,\ref{item:resolution_regions} places \(\supp\paren[\big]{\Psi_{\nu_1\dotsb\nu_t}\circ\Phi_{\nu_1\dotsb\nu_t}^{-1}}\) in \(D_{B_{\nu_1\dotsb\nu_t}}\), where \(B_{\nu_1\dotsb\nu_t}=\set[\big]{(-1,0),(-\beta_t(\gamma_{\nu_t}),1)}\). Moreover, \Cref{thm:resolution}\,\ref{item:resolution_comparable} gives normal crossing of \(P_{xy}\circ\Phi_{\nu_1\dotsb\nu_t}^{-1}\), that is,
	\[
		\abs[\big]{\paren[\big]{P_{xy}\circ\Phi_{\nu_1\dotsb\nu_t}^{-1}}(x,Y)}
		\approx\sum_{\fm\in\Lambda_{\nu_1\dotsb\nu_t}}\abs[\big]{a_\fm x^{m_1}Y^{m_2}}
	\]
on this support, where \(\Lambda_{\nu_1\dotsb\nu_t}=\Lambda\paren[\big]{P_{xy}\circ\Phi_{\nu_1\dotsb\nu_t}^{-1}}\). Hence the Newton polygon of \(T^\lambda_{\nu_1\dotsb\nu_t}\) is
	\[
		\P_{\nu_1\dotsb\nu_t}
		=\bN\paren[\big]{P_{xy}\circ\Phi_{\nu_1\dotsb\nu_t}^{-1},\,D_{B_{\nu_1\dotsb\nu_t}}}.
	\]
Write \(Y=y-g(x)\) in \eqref{eq:adapted_coordinate}. Since \(|g^{\prime}(x)|\approx|x|^{\beta_1(\gamma_{\nu_t})-1}\) for sufficiently large \(x\), \Cref{prop:admissible_box} below with \(h=2^{-j_2}\) covers the region where \(|x|\approx2^{-j_1}\) and \(|Y|\approx2^{-j_2}\) by axis-parallel boxes of area comparable to
	\[
		2^{-j_1(1-\beta_1(\gamma_{\nu_t}))}2^{-2j_2}
		=2^{-J\cdot(1-\beta_1(\gamma_{\nu_t}),2)}
	\]
for \(J=(j_1,j_2)\), which justifies the choice of \(\bv_{\nu_1\dotsb\nu_t}=(1-\beta_1(\gamma_{\nu_t}),2)\) in \Cref{def:newton_family}.

The construction of the boxes is from \cite[Proposition~2.1]{KK}, and we include the proof.

\Prop{Geometry of admissible boxes}{\label{prop:admissible_box}
Let \(\beta_1\in\R\), let \(j_1\in\Z\) and \(I_{j_1}=[2^{-j_1-1},2^{-j_1+1}]\), and let \(g\in\cC^1(I_{j_1})\) have derivative of constant sign satisfying \(|g^{\prime}(x)|\approx|x|^{\beta_1-1}\). For \(0<h\le2^{-j_1\beta_1}\), let
	\[
		R_h\defeq\set[\big]{(x,y):x\in I_{j_1},\ |y-g(x)|\le2h}.
	\]
Then there is a partition of \(I_{j_1}\) into consecutive closed intervals \([x_\mu,x_{\mu+1}]\) such that
	\[
		|g(x_{\mu+1})-g(x_\mu)|\approx h
		\quad\text{for every }\mu.
	\]
For each \(\mu\), define the curved piece
	\[
		R_{\mu,h}\defeq\set[\big]{(x,y):x\in [x_\mu,x_{\mu+1}],\ |y-g(x)|\le2h}
	\]
and the \emph{admissible box}
	\[
		B_{\mu,h}\defeq
		[x_\mu,x_{\mu+1}] \times
		\bracket[\Big]{\,\min_{x\in [x_\mu,x_{\mu+1}]}g(x)-2h,\ \max_{x\in [x_\mu,x_{\mu+1}]}g(x)+2h\,}.
	\]
Then the following hold.
\begin{enumerate}[label=\rm (A\arabic*)]
	\item \label{item:A1}
		The side lengths of \(B_{\mu,h}\) satisfy
			\[
				\Delta x_\mu\approx2^{-j_1(1-\beta_1)}h
				\quad\text{and}\quad
				\Delta y_\mu\approx h,
			\]
		so that \(|B_{\mu,h}|\approx2^{-j_1(1-\beta_1)}h^2\).
	\item \label{item:A2}
		We have \(R_{\mu,h}\subset B_{\mu,h}\) for every \(\mu\). The \(x\)-projections of the boxes are at most \(2\)-overlapping, and the \(y\)-projections of the boxes are at most \(34\)-overlapping.
\end{enumerate}
Consequently, \(R_h\) is covered by axis-parallel boxes \(B_{\mu,h}\), whose \(x\)- and \(y\)-projections have uniformly bounded overlap and which satisfy
	\[
		|B_{\mu,h}|\approx|R_{\mu,h}|
		\quad\text{for every }\mu.
	\]
The implicit constants are independent of \(j_1\), \(h\), and \(\mu\).
}
\pf{
It suffices to consider the case where \(g\) is increasing on \(I_{j_1}\). We take successive intervals on which \(g\) increases by \(h/2^3\), merging any final interval of smaller increase with the preceding interval if such an interval exists. If the total increase on \(I_{j_1}\) is at least \(h/2^3\), the construction gives
	\begin{equation} \label{eq:partition_variation}
		\frac h{2^3}\le g(x_{\mu+1})-g(x_\mu)\le\frac h{2^2}
		\quad\text{for every }\mu.
	\end{equation}
If the total increase is less than \(h/2^3\), the partition consists of \(I_{j_1}\) alone, and the mean value theorem and \(g^{\prime}(x)\approx2^{-j_1(\beta_1-1)}\) on \(I_{j_1}\) give
	\[
		g(2^{-j_1+1})-g(2^{-j_1-1})\gtrsim2^{-j_1\beta_1}\ge h.
	\]
Thus \(g(x_{\mu+1})-g(x_\mu)\approx h\) in both cases. Since \(g\) is increasing,
	\[
		B_{\mu,h}=[x_\mu,x_{\mu+1}]\times
		\bracket[\big]{g(x_\mu)-2h,\ g(x_{\mu+1})+2h}.
	\]

For \ref{item:A1}, the mean value theorem gives
	\[
		h\approx g(x_{\mu+1})-g(x_\mu)
		\approx2^{-j_1(\beta_1-1)}\Delta x_\mu,
	\]
so \(\Delta x_\mu\approx2^{-j_1(1-\beta_1)}h\). Since \(\Delta y_\mu=g(x_{\mu+1})-g(x_\mu)+4h\approx h\), we obtain \(|B_{\mu,h}|\approx2^{-j_1(1-\beta_1)}h^2\).

For \ref{item:A2}, the inclusion \(R_{\mu,h}\subset B_{\mu,h}\) follows from the definition of \(B_{\mu,h}\). The \(x\)-projections \([x_\mu,x_{\mu+1}]\) overlap only at their endpoints, so their overlap is at most \(2\). For the \(y\)-projections, it suffices to consider the case where the partition contains at least two intervals. Let \(J_\mu=\bracket[\big]{g(x_\mu)-2h,\ g(x_{\mu+1})+2h}\). If \(J_\mu\cap J_{\mu^{\prime}}\neq\emptyset\) for some \(\mu^{\prime}>\mu\), then \(g(x_{\mu^{\prime}})-2h\le g(x_{\mu+1})+2h\). Summing the lower bound in \eqref{eq:partition_variation} over the intervening intervals gives
	\[
		(\mu^{\prime}-\mu-1)\frac h{2^3}
		\le g(x_{\mu^{\prime}})-g(x_{\mu+1})\le4h.
	\]
Hence \(\mu^{\prime}-\mu\le33\), so the \(y\)-projections have overlap at most \(34\).

Finally, by the definition of \(R_{\mu,h}\), \(|R_{\mu,h}|=4h\Delta x_\mu\approx|B_{\mu,h}|\). This completes the proof.
}

\subsection{Dual cones and dual faces} \label{subsec:dual_faces}

We use the following notions from \cite{Kim15,Kim23}. For \(\fq\in\R^2\setminus\set{\bm 0}\) and \(r\in\R\), we define the line and the closed half-plane by
	\[
		\plane{\fq}{r}\defeq\set{\fp\in\R^2:\fq\cdot\fp=r},
		\qquad
		\uplane{\fq}{r}\defeq\set{\fp\in\R^2:\fq\cdot\fp\ge r}.
	\]
A \emph{polygon} is a convex set \(\P\subset\R^2\) with nonempty interior that has the form
	\begin{equation} \label{eq:polygon_half_planes}
		\P=\bigcap_{\mu=1}^M\uplane{\fq_\mu}{r_\mu}
	\end{equation}
for finitely many \(\fq_\mu\in\R^2\setminus\set{\bm 0}\) and \(r_\mu\in\R\). A polygon need not be bounded.

\Def{Supporting lines and dual cones}{\label{def:supporting_line}
Let \(\P\) be a polygon. The line \(\plane{\fq}{r}\) is a \emph{supporting line} of \(\P\), with \emph{inward normal} \(\fq\), if
	\[
		\P\subset\uplane{\fq}{r}
		\quad\text{and}\quad
		\P\cap\plane{\fq}{r}\neq\emptyset.
	\]
The \emph{dual cone} \(\P^\vee\) of \(\P\) consists of the origin and the inward normals of the supporting lines of \(\P\).

For a set \(E\subset\R^2\), define
	\[
		\cone^\vee(E)
		\defeq\set{\fq\in\R^2:
			\fq\cdot\fp\ge0\text{ for every }\fp\in E}.
	\]
}

Recall from \Cref{def:newton_family} that
	\[
		\begin{aligned}
			&\P_0
			=\bN\paren[\big]{P_{xy},\,D_{B}}
			=\conv\paren[\big]{\Lambda_0+\cone B},\\
			&\P_{\nu_1\dotsb\nu_t}
			=\bN\paren[\big]{P_{xy}\circ\Phi_{\nu_1\dotsb\nu_t}^{-1},\,D_{B_{\nu_1\dotsb\nu_t}}}
			=\conv\paren[\big]{\Lambda_{\nu_1\dotsb\nu_t}+\cone B_{\nu_1\dotsb\nu_t}},
		\end{aligned}
	\]
where \(\Lambda_0\defeq\Lambda\paren[\big]{P_{xy}}\) and \(\Lambda_{\nu_1\dotsb\nu_t}=\Lambda\paren[\big]{P_{xy}\circ\Phi_{\nu_1\dotsb\nu_t}^{-1}}\) are the Taylor supports. Also recall from \eqref{eq:model_B} and \eqref{eq:resolution_regions} that
	\[
		B=
		\begin{cases}
			\set{(-1,0),(0,1)},&\text{at }(\infty,0),\\
			\set{(-1,0),(0,-1)},&\text{at }(\infty,\infty),
		\end{cases}
		\qquad
		B_{\nu_1\dotsb\nu_t}=\set[\big]{(-1,0),(-\beta_t(\gamma_{\nu_t}),1)}.
	\]
Since both \(B\) and \(B_{\nu_1\dotsb\nu_t}\) contain \((-1,0)\), only the rightmost point of the Taylor support on each horizontal line can be a vertex; see \Cref{fig:newton_polygons}. Hence \(\P_0\) and \(\P_{\nu_1\dotsb\nu_t}\) have finitely many vertices, and \cite[Lemma~4.1]{Kim23} shows that \(\P_0\) and \(\P_{\nu_1\dotsb\nu_t}\) are polygons of the form \eqref{eq:polygon_half_planes} whose dual cones are
	\begin{equation} \label{eq:dual_cones}
		\P_0^\vee=\cone^\vee(B)
		\quad\text{and}\quad
		\P_{\nu_1\dotsb\nu_t}^\vee
		=\cone^\vee(B_{\nu_1\dotsb\nu_t})
		=\cone\set[\big]{(0,1),(-1,-\beta_t(\gamma_{\nu_t}))}.
	\end{equation}

\begin{figure}[htbp]
\centering
	\begin{tikzpicture}[
	  x=.235cm,y=.5cm,
	  font=\small,
	  >=Latex,
	  axis/.style={->,line width=.4pt,black!60},
	  boundary/.style={line width=.95pt,line cap=round,line join=round},
	  gen/.style={->,line width=1.1pt},
	  ray/.style={->,densely dashed,line width=.6pt,black!65},
	  supp/.style={circle,fill=black!30,inner sep=.7pt},
	  vertex/.style={circle,fill=black,inner sep=1.5pt},
	  every node/.style={inner sep=2pt}
	]
	  \begin{scope}
	    \fill[black!8] (-2,0) -- (6,0) -- (9,3) -- (9,6.5) -- (-2,6.5) -- cycle;
	    \draw[axis] (-2.2,0) -- (11,0) node[right] {$m_1$};
	    \draw[axis] (0,-.4) -- (0,7) node[above] {$m_2$};
	    \foreach \a/\b in {0/0,1/0,2/0,3/0,4/0,5/0,3/1,4/1,5/1,6/1,7/1,6/2,7/2,8/2,4/4,5/5,6/6} \node[supp] at (\a,\b) {};
	    \draw[ray] (0,0) -- (6.5,6.5) node[above,xshift=-3pt] {$\cone(\bv_0)$};
	    \draw[boundary] (6,0) -- (9,3);
	    \draw[gen] (6,0) -- (-2,0) node[below=1pt,xshift=-5pt] {$(-1,0)$};
	    \draw[gen] (9,3) -- (9,6.5) node[right] {$(0,1)$};
	    \node[vertex] at (6,0) {};
	    \node[vertex] at (9,3) {};
	    \node at (4.5,-1.3) {(a) \(\P_0\)};
	  \end{scope}
	  \begin{scope}[xshift=4.3cm]
	    \fill[black!8] (-2.5,0) -- (2,0) -- (5,1) -- (9,3) -- (12.5,6.5) -- (-2.5,6.5) -- cycle;
	    \draw[axis] (-2.7,0) -- (13.5,0) node[right] {$m_1$};
	    \draw[axis] (0,-.4) -- (0,7) node[above] {$m_2$};
	    \foreach \a/\b in {0/0,1/0,1/1,3/1,4/1,2/2,6/2,7/2,3/3,4/4,5/5,6/6} \node[supp] at (\a,\b) {};
	    \draw[ray] (0,0) -- (6.5,6.5) node[above] {$\cone(\bv_{\nu_1})$};
	    \draw[boundary] (2,0) -- (5,1) -- (9,3);
	    \draw[gen] (2,0) -- (-2.5,0) node[below=1pt,xshift=-5pt] {$(-1,0)$};
	    \draw[gen] (9,3) -- (12.5,6.5) node[above,xshift=8pt] {$(-\beta_1,1)$};
	    \node[vertex] at (2,0) {};
	    \node[vertex] at (5,1) {};
	    \node[vertex] at (9,3) {};
	    \node at (5.5,-1.3) {(b) \(\P_{\nu_1}\)};
	  \end{scope}
	  \begin{scope}[xshift=10.1cm]
	    \fill[black!8] (-6.7,0) -- (1,0) -- (7,2) -- (16,6.5) -- (-6.7,6.5) -- cycle;
	    \draw[axis] (-6.9,0) -- (16.5,0) node[right] {$m_1$};
	    \draw[axis] (0,-.4) -- (0,7) node[above] {$m_2$};
	    \foreach \a/\b in {-6/0,-5/0,-4/0,-3/0,-2/0,-1/0,0/0,-4/1,-3/1,-2/1,-1/1,0/1,1/1,3/1,4/1,-2/2,-1/2,0/2,1/2,2/2,6/2,0/3,1/3,2/3,3/3,9/3,2/4,3/4,4/4,4/5,5/5,6/6} \node[supp] at (\a,\b) {};
	    \draw[ray] (0,0) -- (6.5,6.5) node[above] {$\cone(\bv_{\nu_1\nu_2})$};
	    \draw[boundary] (1,0) -- (7,2);
	    \draw[gen] (1,0) -- (-6.7,0) node[below=1pt,xshift=-5pt] {$(-1,0)$};
	    \draw[gen] (7,2) -- (16,6.5) node[above] {$(-\beta_2,1)$};
	    \node[vertex] at (1,0) {};
	    \node[vertex] at (7,2) {};
	    \node at (5,-1.3) {(c) \(\P_{\nu_1\nu_2}\)};
	  \end{scope}
	\end{tikzpicture}
	\caption{Newton polygons along a descending chain \(\cR_0\supseteq\cR_{\nu_1}\supseteq\cR_{\nu_1\nu_2}\) at \((\infty,0)\), where \(\beta_1=\beta_1(\gamma_{\nu_1})\), \(\beta_2=\beta_2(\gamma_{\nu_2})\), \(\bv_0=(1,1)\), and \(\bv_{\nu_1}=\bv_{\nu_1\nu_2}=(1-\beta_1,2)\). The dots form the Taylor support, with the vertices shown in black. The solid arrows along the boundaries indicate the directions of the vectors in \(B\) and \(B_{\nu_1\dotsb\nu_t}\).}
	\label{fig:newton_polygons}
\end{figure}

\Def{Faces and dual faces}{\label{def:dual_face}
Let \(\P\) be a polygon. For a supporting line \(\plane{\fq}{r}\) of \(\P\), the set \(\P\cap\plane{\fq}{r}\) is a \emph{face} of \(\P\). A face is a \emph{vertex} if it consists of a single point, and an \emph{edge} otherwise. The \emph{dual face} \(\F^\vee\) of a face \(\F\) consists of the origin and the inward normals of the supporting lines of \(\P\) that contain \(\F\); that is,
	\[
		\F^\vee
		=\set[\big]{\fq\in\P^\vee:
			\fq\cdot\fp=\min_{\fp^{\prime}\in\P}\fq\cdot\fp^{\prime}
			\text{ for every }\fp\in\F}.
	\]
}
Let \(\P\) be either \(\P_0\) or \(\P_{\nu_1\dotsb\nu_t}\). Write the vertices of \(\P\) as \(\fm_\ell=(m_{\ell,1},m_{\ell,2})\) for \(\ell=1,\dotsc,n\), ordered so that \(m_{1,2}<\dotsb<m_{n,2}\). Since every face of \(\P\) contains a vertex, we have
	\begin{equation} \label{eq:supporting_value}
		\min_{\fp\in\P}\fq\cdot\fp
		=\min_{1\le k\le n}\fq\cdot\fm_k
		\quad\text{for }\fq\in\P^\vee.
	\end{equation}
By \Cref{def:dual_face}, each \(\fq\in\P^\vee\) belongs to the dual face \(\fm_\ell^\vee\defeq\F^\vee\) of the face \(\F=\set{\fm_\ell}\), where \(\fm_\ell\) is a vertex attaining the minimum in \eqref{eq:supporting_value}. Hence
	\begin{equation} \label{eq:dual_face_cover}
		\P^\vee=\bigcup_{\ell=1}^n\fm_\ell^\vee.
	\end{equation}
See also \Cref{fig:dual_faces}.

\begin{figure}[htb]
\centering
	\begin{tikzpicture}[
	  font=\small,
	  >=Latex,
	  axis/.style={->,line width=.4pt,black!60},
	  boundary/.style={line width=.95pt,line cap=round,line join=round},
	  normal/.style={->,line width=.75pt},
	  vertex/.style={circle,fill=black,inner sep=1.5pt},
	  every node/.style={inner sep=2pt}
	]
	  \begin{scope}[x=.6cm,y=.852cm]
	    \fill[black!8] (-4.3,0) -- (-2.5,0) -- (0,.55) -- (2,1.5) -- (5.3,3.7) -- (5.3,5.2) -- (-4.3,5.2) -- cycle;
	    \draw[axis] (-4.5,0) -- (5.6,0) node[right] {$m_1$};
	    \draw[axis] (0,-.4) -- (0,5.6) node[above] {$m_2$};
	    \draw[boundary,<-] (-4.3,0) -- (-2.5,0);
	    \draw[boundary] (-2.5,0) -- (0,.55) -- (2,1.5);
	    \draw[boundary,->] (2,1.5) -- (5.3,3.7);
	    \node[vertex] at (-2.5,0) {};
	    \node[vertex] at (0,.55) {};
	    \node[vertex] at (2,1.5) {};
	    \node[below, xshift=2pt, yshift=-2pt] at (-2.5,0) {$\fm_1$};
	    \node[right, xshift=3pt, yshift=-1pt] at (0,.55) {$\fm_2$};
	    \node[below right, xshift=1pt] at (2,1.5) {$\fm_3$};
	    \draw[normal] (-3.9,0) -- ++(0.0, 0.939) node[above=-1pt] {$(0,1)$};
	    \draw[normal] (-1.25,.275) -- ++(-0.398, 0.896) ;
	    \draw[normal] (1,1.025) -- ++(-0.746, 0.778);
	    \draw[normal] (3.65,2.6) -- ++(-0.917, 0.682) node[above=-1pt] {$(-1,-\beta_t(\gamma_{\nu_t}))$};
	    \node at (-2.6,4.3) {$\P$};
	    \draw[densely dashed,line width=.6pt] (-4.3,-.18) -- (4.7,.72) node[right] {$\plane{\fq}{r}$};
	    \draw[normal,densely dashed] (4.1,.66) -- ++(-0.187, 0.93) node[above=-1pt] {$\fq$};
	    \node at (0.5,-1.15) {(a) \(\P\)};
	  \end{scope}
	  \begin{scope}[xshift=8.9cm,x=1cm,y=1cm]
	    \fill[black!6] (0,0) -- (90:3.2) arc (90:119.60:3.2) -- cycle;
	    \fill[black!22] (0,0) -- (119.60:3.2) arc (119.60:125.37:3.2) -- cycle;
	    \fill[black!12] (0,0) -- (125.37:3.2) arc (125.37:133.43:3.2) -- cycle;
	    \draw[axis] (-2.3,0) -- (1.2,0) node[right] {$q_1$};
	    \draw[axis] (0,-.3) -- (0,4.3) node[above] {$q_2$};
	    \draw[normal] (0,0) -- (90:3.2);
	    \draw[normal] (0,0) -- (119.60:3.2);
	    \draw[normal] (0,0) -- (125.37:3.2);
	    \draw[normal] (0,0) -- (133.43:3.2);
	    \node[right] at (90:3.0) {$(0,1)$};
	    \node[below left=-1pt] at (133.43:3.15) {$(-1,-\beta_t(\gamma_{\nu_t}))$};
	    \draw[|<->|,line width=.5pt] (90:3.6) arc (90:133.43:3.6);
	    \node at (111.7:4.0) {$\P^\vee$};
	    \draw[normal,densely dashed] (0,0) -- (103.32:2.7) node[above=-1pt] {$\fq$};
	    \draw[line width=.4pt] (96.5:2.2) -- (42:2.4) node[right] {$\fm_1^\vee$};
	    \draw[line width=.4pt] (122.5:2.6) -- (152:2.9) node[left] {$\fm_2^\vee$};
	    \draw[line width=.4pt] (129.4:1.8) -- (162:1.6) node[left] {$\fm_3^\vee$};
	    \node at (-0.6,-0.98) {(b) \(\P^\vee=\fm_1^\vee\cup\fm_2^\vee\cup\fm_3^\vee\)};
	  \end{scope}
	\end{tikzpicture}
	\caption{Dual faces of a Newton polygon \(\P=\P_{\nu_1\dotsb\nu_t}=\conv\paren[\big]{\set{\fm_1,\fm_2,\fm_3}+\cone\set{(-1,0),\allowbreak(-\beta_t(\gamma_{\nu_t}),1)}}\). The dashed line is the supporting line of \(\P\) with inward normal \(\fq\in\fm_1^\vee\).}
	\label{fig:dual_faces}
\end{figure}

\subsection{Rigidity of supporting lines} \label{subsec:pairs_along_chains}

In the quasi-homogeneous case, the shear \(y\mapsto y+cx^\beta\) replaces each factor \(y-c_\ell x^\beta\) by \(y+(c-c_\ell)x^\beta\), so the Taylor support of the Hessian stays on the same line with normal \((-1,-\beta)\) \cite[Lemma~2.1]{KK}. For a general polynomial, let \(\cR_{\nu_1\dotsb\nu_s\nu_{s+1}}\) be a subcluster of \(\cR_{\nu_1\dotsb\nu_s}\) for some \(s\ge0\), where \(\cR_{\nu_1\dotsb\nu_s}=\cR_0\) and \(\P_{\nu_1\dotsb\nu_s}=\P_0\) if \(s=0\). By \eqref{eq:model_B} and \eqref{eq:dual_cones}, we have
	\begin{equation} \label{eq:common_normal@rigidity}
		\paren[\big]{-1,-\beta_{s+1}(\gamma_{\nu_{s+1}})}
		\in\P_{\nu_1\dotsb\nu_s}^\vee
		\cap\P_{\nu_1\dotsb\nu_s\nu_{s+1}}^\vee;
	\end{equation}
see also \Cref{fig:dual_cones}. Hence each of the two Newton polygons has a supporting line with inward normal \(\paren[\big]{-1,-\beta_{s+1}(\gamma_{\nu_{s+1}})}\). We show that the two lines coincide; see \Cref{fig:rigidity}. In the local setting, compare \cite[Lemma~3.1 and Theorem~4.2]{IM11}.

\begin{figure}[htb]
\centering
	\begin{tikzpicture}[
	  x=1.9cm,y=1.9cm,
	  font=\small,
	  >=Latex,
	  gen/.style={->,line width=.95pt},
	  dualray/.style={->,line width=.65pt},
	  every node/.style={inner sep=2pt}
	]
	  \fill[black!10] (0,0) -- (90:1.95) arc (90:158.2:1.95) -- cycle;
	  \fill[black!24] (0,0) -- (90:1.50) arc (90:135:1.50) -- cycle;
	  \draw[line width=.4pt,black!60] (-2.5,0) -- (2.2,0);
	  \draw[gen] (0,0) -- (-1.3,0) node[below] {$(-1,0)$};
	  \draw[gen] (0,0) -- (68.2:1.5) node[above right=-2pt] {$(-\beta_s,1)$};
	  \draw[gen] (0,0) -- (45:1.5) node[right] {$(-\beta_{s+1},1)$};
	  \draw[dualray] (0,0) -- (90:2.2);
	  \draw[dualray,line width=1.2pt] (0,0) -- (135:2.2) node[above left=-2pt] {$(-1,-\beta_{s+1})$};
	  \draw[dualray] (0,0) -- (158.2:2.2) node[left] {$(-1,-\beta_s)$};
	  \draw[line width=.4pt] (45:.15) -- ++(135:.15) -- ++(225:.15);
	  \draw[line width=.4pt] (68.2:.21) -- ++(158.2:.21) -- ++(248.2:.21);
	  \node at (115:1.08) {$\P_{\nu_1\dotsb\nu_s\nu_{s+1}}^\vee$};
	  \node at (113:1.7) {$\P_{\nu_1\dotsb\nu_s}^\vee$};
	\end{tikzpicture}
	\caption{The vectors of \(B_{\nu_1\dotsb\nu_s}=\set{(-1,0),(-\beta_s,1)}\) and \(B_{\nu_1\dotsb\nu_s\nu_{s+1}}=\set{(-1,0),(-\beta_{s+1},1)}\), and the dual cones \(\P_{\nu_1\dotsb\nu_s}^\vee\) and \(\P_{\nu_1\dotsb\nu_s\nu_{s+1}}^\vee\).}
	\label{fig:dual_cones}
\end{figure}

\Lemma{}{\label{lemma:rigidity}
Let \(\fR[\nu_1\dotsb\nu_t]\in\mathcal{DC}(\cR_\R)\) be a nontrivial chain, and let \(0\le s\le t-1\), where \(\P_{\nu_1\dotsb\nu_s}=\P_0\) if \(s=0\). Let \(\fq_{s+1}=(-1,-\beta_{s+1}(\gamma_{\nu_{s+1}}))\), and let \(\plane{\fq_{s+1}}{r}\) be the supporting line of \(\P_{\nu_1\dotsb\nu_s}\) with inward normal \(\fq_{s+1}\). Then \(\plane{\fq_{s+1}}{r}\) is also a supporting line of \(\P_{\nu_1\dotsb\nu_s\nu_{s+1}}\), that is,
	\[
		\min_{\fp\in\P_{\nu_1\dotsb\nu_s}}\fq_{s+1}\cdot\fp
		=\min_{\fp\in\P_{\nu_1\dotsb\nu_s\nu_{s+1}}}\fq_{s+1}\cdot\fp
		=r.
	\]
Moreover, the common supporting line \(\plane{\fq_{s+1}}{r}\) meets each of \(\P_{\nu_1\dotsb\nu_s}\) and \(\P_{\nu_1\dotsb\nu_s\nu_{s+1}}\) at a point in \(\R\times\R_{>0}\).
}
\pf{
Fix \(0\le s\le t-1\). If \(s=0\), then \(\Phi_{\nu_1\dotsb\nu_s}\) is the identity, \(\P_{\nu_1\dotsb\nu_s}=\P_0\), and \(B_{\nu_1\dotsb\nu_s}=B\). Write
	\[
		\beta=\beta_{s+1}(\gamma_{\nu_{s+1}}),
		\qquad
		c=c_{s+1}(\gamma_{\nu_{s+1}}),
		\qquad
		\fq=\fq_{s+1}=(-1,-\beta).
	\]
By \eqref{eq:adapted_coordinate},
	\[
		\Phi_{\nu_1\dotsb\nu_{s+1}}^{-1}(x,y)
		=\Phi_{\nu_1\dotsb\nu_s}^{-1}(x,y+h(x)),
		\quad\text{where }h(x)=cx^\beta+o(x^\beta).
	\]
Hence, setting \(\widetilde P\defeq P_{xy}\circ\Phi_{\nu_1\dotsb\nu_s}^{-1}\), we have
	\[
		\begin{aligned}
			\P_{\nu_1\dotsb\nu_s}
			&=\conv\paren[\big]{\Lambda\paren[\big]{\widetilde P(x,y)}+\cone B_{\nu_1\dotsb\nu_s}},\\
			\P_{\nu_1\dotsb\nu_s\nu_{s+1}}
			&=\conv\paren[\big]{\Lambda\paren[\big]{\widetilde P(x,y+h(x))}+\cone B_{\nu_1\dotsb\nu_s\nu_{s+1}}}.
		\end{aligned}
	\]
By \eqref{eq:common_normal@rigidity}, \(\fq\in\P_{\nu_1\dotsb\nu_s}^\vee\cap\P_{\nu_1\dotsb\nu_s\nu_{s+1}}^\vee\). Hence the minimum of \(\fq\cdot\fp\) over each polygon equals the minimum over the corresponding Taylor support. It therefore suffices to find a common exponent in \(\R\times\R_{>0}\) minimizing \(\fq\cdot\fm\) on both Taylor supports.

By the Puiseux theorem \cite[Ch.~2, \S1]{Sie69}, the roots in \(y\) of \(P_{xy}\) are given by Puiseux series in \(x^{-1}\) that converge for sufficiently large \(x\). Since \(\widetilde P(x,y)=P_{xy}\paren[\big]{x,y+[\gamma_{\nu_{s+1}}]_{\le s}(x)}\), the roots of \(\widetilde P\) are precisely the Puiseux roots of \(P_{xy}\) translated by \(-[\gamma_{\nu_{s+1}}]_{\le s}\). Hence
	\begin{equation} \label{eq:product_before@rigidity}
		\widetilde P(x,y)
		=a(x)y^{\widetilde N}
		\prod_\ell\paren[\big]{y-b_\ell x^{\alpha_\ell}
			+o(x^{\alpha_\ell})}^{k_\ell},
		\quad\text{where }a(x)=a_0x^A+o(x^A)\text{ with }a_0\neq0.
	\end{equation}
The product runs over all distinct nonzero Puiseux roots of \(\widetilde P\), with leading terms \(b_\ell x^{\alpha_\ell}\) and multiplicities \(k_\ell\). In particular, a root of \(P_{xy}\) with real initial part \(\gamma_{\nu_{s+1}}\) has leading term \(cx^\beta\) after translation, so \(\alpha_\ell=\beta\) for at least one \(\ell\).

To identify the exponents minimizing \(\fq\cdot\fm\), we consider dyadic boxes where \(|x|\approx2^{-j_1}\) and \(|y|\approx2^{-j_2}\) with \((j_1,j_2)\in\cone(\fq)\setminus\set{\bm0}\). Then \(|y|\approx|x|^\beta\), and every monomial satisfies
	\begin{equation} \label{eq:monomial_size@rigidity}
		|x^{m_1}y^{m_2}|\approx|x|^{m_1+\beta m_2}=|x|^{-\fq\cdot\fm},
	\end{equation}
so the monomials of largest order in \(x\) as \(x\toinf\) are precisely the monomials whose exponents minimize \(\fq\cdot\fm\). On these boxes, each linear factor in \eqref{eq:product_before@rigidity} satisfies
	\[
		y-b_\ell x^{\alpha_\ell}+o(x^{\alpha_\ell})
		=\begin{cases}
			-b_\ell x^{\alpha_\ell}+o(x^{\alpha_\ell}),&\text{if }\alpha_\ell>\beta,\\
			y-b_\ell x^\beta+o(x^\beta),&\text{if }\alpha_\ell=\beta,\\
			y+o(x^\beta),&\text{if }\alpha_\ell<\beta.
		\end{cases}
	\]
From each factor of \eqref{eq:product_before@rigidity}, we keep the terms of largest order in \(x\); the product of these terms is the quasi-homogeneous part of \(\widetilde P\),
	\begin{equation} \label{eq:kept_before@rigidity}
		Q(x,y)\defeq
		a_0x^Ay^{\widetilde N+\sum_{\alpha_\ell<\beta}k_\ell}
		\prod_{\alpha_\ell>\beta}\paren[\big]{-b_\ell x^{\alpha_\ell}}^{k_\ell}
		\prod_{\alpha_\ell=\beta}\paren[\big]{y-b_\ell x^\beta}^{k_\ell}.
	\end{equation}

In \eqref{eq:kept_before@rigidity}, choosing \(y\) in every factor containing \(y\) gives the term of highest degree in \(y\), with nonzero coefficient \(a_0\prod_{\alpha_\ell>\beta}(-b_\ell)^{k_\ell}\) and exponent
	\[
		\fm_*\defeq\paren[\Big]{A+\sum_{\alpha_\ell>\beta}k_\ell\alpha_\ell,\,
			\widetilde N+\sum_{\alpha_\ell\le\beta}k_\ell}
		\in\R\times\R_{>0}.
	\]
Choosing \(-b_\ell x^\beta\) in place of \(y\) in a factor \(y-b_\ell x^\beta\) adds \((\beta,-1)\) to the exponent, so every exponent \(\fm\) of \(Q\) has the form \(\fm=\fm_*+k(\beta,-1)\) for some \(k\in\Z_{\ge0}\). Since \(\fq\cdot(\beta,-1)=0\), all exponents of \(Q\) lie on \(\plane{\fq}{r_*}\), where \(r_*\defeq\fq\cdot\fm_*\). Taking a term of smaller order in \(x\) from even one factor of \eqref{eq:product_before@rigidity} lowers the order in \(x\), so by \eqref{eq:monomial_size@rigidity} every exponent \(\fm\) of \(\widetilde P-Q\) satisfies \(\fq\cdot\fm>r_*\). Hence
	\[
		\fm_*\in\Lambda\paren[\big]{\widetilde P(x,y)}\cap\plane{\fq}{r_*}
		\quad\text{and}\quad
		\min_{\fm\in\Lambda(\widetilde P(x,y))}\fq\cdot\fm=r_*.
	\]

In the expansion of \(x^{m_1}(y+h(x))^{m_2}\), choosing a term of \(h(x)\) with exponent \(\beta^\prime\le\beta\) in place of \(y\) changes \(\fq\cdot\fm\) by
	\[
		\fq\cdot(\beta^\prime,-1)=\beta-\beta^\prime\ge0,
		\quad\text{with equality only for }\beta^\prime=\beta.
	\]
Thus every exponent \(\fm\) of \(\widetilde P(x,y+h(x))\) satisfies \(\fq\cdot\fm\ge r_*\), and the sum of the terms with exponents on \(\plane{\fq}{r_*}\) is
	\begin{equation} \label{eq:kept_after@rigidity}
		Q(x,y+cx^\beta)
		=a_0x^A\paren[\big]{y+cx^\beta}^{\widetilde N+\sum_{\alpha_\ell<\beta}k_\ell}
		\prod_{\alpha_\ell>\beta}\paren[\big]{-b_\ell x^{\alpha_\ell}}^{k_\ell}
		\prod_{\alpha_\ell=\beta}\paren[\big]{y+(c-b_\ell)x^\beta}^{k_\ell}.
	\end{equation}
The substitution \(y\mapsto y+cx^\beta\) preserves the term of highest degree in \(y\), so \(\fm_*\) occurs in \eqref{eq:kept_after@rigidity} with the same nonzero coefficient. Hence
	\[
		\fm_*\in\Lambda\paren[\big]{\widetilde P(x,y+h(x))}\cap\plane{\fq}{r_*}
		\quad\text{and}\quad
		\min_{\fm\in\Lambda(\widetilde P(x,y+h(x)))}\fq\cdot\fm=r_*.
	\]
Therefore \(r=r_*\), and \(\plane{\fq}{r}\) is a supporting line of both Newton polygons and meets each polygon at \(\fm_*\in\R\times\R_{>0}\).
}

\begin{figure}[htbp]
\centering
	\begin{tikzpicture}[
	  x=1cm,y=1cm,
	  font=\small,
	  >=Latex,
	  axis/.style={->,line width=.4pt,black!60},
	  boundary/.style={line width=.95pt,line cap=round,line join=round},
	  supportline/.style={densely dashed,line width=.6pt,black!65},
	  normal/.style={->,line width=.65pt},
	  dot/.style={circle,fill=black,inner sep=1.65pt},
	  every node/.style={inner sep=2pt}
	]

	  \node[inner sep=3pt] (subst) at (5.6,2.62)
	    {$y\mapsto y+c_{s+1}x^{\beta_{s+1}}$};
	  \draw[->,line width=1.5pt,black!70] (subst.south west) -- (subst.south east);

	  \begin{scope}
	    \coordinate (A) at (.95,.75);
	    \coordinate (C) at (2.1,1.9);
	    \coordinate (B) at (3.25,3.05);

	    \fill[black!8] (-.65,.75) -- (A) -- (B) -- (3.81,4.45)
	      -- (-.65,4.45) -- cycle;

	    \draw[axis] (-.82,0) -- (4.96,0) node[right] {$m_1$};
	    \draw[axis] (0,-.2) -- (0,4.83) node[above] {$m_2$};
	    \draw[supportline] (.2,0) -- (4.82,4.62);
	    \node[anchor=west] at (4.04,3.57) {$\pi_{\mathfrak q_{s+1},r}$};

	    \draw[boundary,<-] (-.65,.75) -- (A);
	    \draw[boundary] (A) -- (B);
	    \draw[boundary,->] (B) -- (3.81,4.45);

	    \node[dot] at (B) {};
	    \node[anchor=north west] at (B) {$\mathfrak m_*$};

	    \draw[normal] (C) -- (1.38,2.62)
	      node[above, xshift=-6pt] {$\mathfrak q_{s+1}=(-1,-\beta_{s+1})$};
	    \draw[normal] (3.47,3.6) -- (2.53,3.98)
	      node[left] {$\mathfrak q_s=(-1,-\beta_s)$};
	    \node at (2.15,4.98) {$\P_{\nu_1\dotsb\nu_s}$};
	  \end{scope}

	  \begin{scope}[xshift=8.45cm]
	    \coordinate (Aplus) at (.95,.75);
	    \coordinate (Cplus) at (2.1,1.9);
	    \coordinate (Bplus) at (3.25,3.05);

	    \fill[black!8] (-.65,1.9) -- (Cplus) -- (4.65,4.45)
	      -- (-.65,4.45) -- cycle;

	    \draw[axis] (-.82,0) -- (4.96,0) node[right] {$m_1$};
	    \draw[axis] (0,-.2) -- (0,4.83) node[above] {$m_2$};
	    \draw[supportline] (.2,0) -- (4.82,4.62);
	    \node[anchor=west] at (1.54,1.07) {$\pi_{\mathfrak q_{s+1},r}$};

	    \draw[boundary,<-] (-.65,1.9) -- (Cplus);
	    \draw[boundary,->] (Cplus) -- (4.65,4.45);
	    \node[anchor=south east] at (5.3,3.02) {$(-\beta_{s+1},1)$};

	    \node[dot] at (Bplus) {};
	    \node[anchor=north west] at (Bplus) {$\mathfrak m_*$};

	    \draw[normal] (2.4,2.2) -- (1.68,2.92)
	      node[above] {$\mathfrak q_{s+1}$};
	    \node at (2.15,4.98) {$\P_{\nu_1\dotsb\nu_s\nu_{s+1}}$};
	  \end{scope}
	\end{tikzpicture}

	\caption{The Newton polygons of a cluster and of a subcluster. Both polygons have \(\plane{\fq_{s+1}}{r}\) as a supporting line and meet this line at \(\fm_*\).}
	\label{fig:rigidity}
\end{figure}

By \Cref{lemma:rigidity}, a subcluster inherits balancedness when the ray \(\cone(\bv)\) is parallel to the common supporting line; see also \Cref{fig:rigidity}. Recall that
	\[
		\bv_0=(1,1),
		\qquad
		\bv_{\nu_1\dotsb\nu_s}=(1-\beta_1(\gamma_{\nu_1}),2)
		\quad \text{for } s \ge 1.
	\]

\Cor{}{\label{cor:balanced_inheritance}
Let \(\fR[\nu_1\dotsb\nu_t]\in\mathcal{DC}(\cR_\R)\) be a nontrivial chain, and let \(0\le s\le t-1\), where \((\P_{\nu_1\dotsb\nu_s},\bv_{\nu_1\dotsb\nu_s})=(\P_0,\bv_0)\) when \(s=0\). Let \(\fq_{s+1}=(-1,-\beta_{s+1}(\gamma_{\nu_{s+1}}))\) as in \Cref{lemma:rigidity}. If the Newton pair \((\P_{\nu_1\dotsb\nu_s},\bv_{\nu_1\dotsb\nu_s})\) is balanced and \(\fq_{s+1}\cdot\bv_{\nu_1\dotsb\nu_{s+1}}=0\), then \((\P_{\nu_1\dotsb\nu_{s+1}},\bv_{\nu_1\dotsb\nu_{s+1}})\) is balanced. Consequently, taking \(s=t-1\), if \((\P_{\nu_1\dotsb\nu_{t-1}},\bv_{\nu_1\dotsb\nu_{t-1}})\) is balanced but \((\P_{\nu_1\dotsb\nu_t},\bv_{\nu_1\dotsb\nu_t})\) is unbalanced, then \(\fq_t\cdot\bv_{\nu_1\dotsb\nu_t}\neq0\).
}
\pf{
For \(s=0\), the condition \(\fq_1\cdot\bv_{\nu_1}=0\) gives \(\beta_1(\gamma_{\nu_1})=-1\), so \(\bv_{\nu_1}=2\bv_0\). For \(s\ge1\), \(\bv_{\nu_1\dotsb\nu_s\nu_{s+1}}=\bv_{\nu_1\dotsb\nu_s}\). Thus in both cases
	\[
		\cone(\bv_{\nu_1\dotsb\nu_s})
		=\cone(\bv_{\nu_1\dotsb\nu_{s+1}})
		=\plane{\fq_{s+1}}{0}\cap(\R\times\R_{\ge0}).
	\]
Let \(\plane{\fq_{s+1}}{r}\) be the common supporting line in \Cref{lemma:rigidity}. Since \((\P_{\nu_1\dotsb\nu_s},\bv_{\nu_1\dotsb\nu_s})\) is balanced, \(\P_{\nu_1\dotsb\nu_s}\) meets \(\cone(\bv_{\nu_1\dotsb\nu_{s+1}})\), so \(r\le0\). By \Cref{lemma:rigidity}, \(\P_{\nu_1\dotsb\nu_{s+1}}\) meets \(\plane{\fq_{s+1}}{r}\) at a point \(\fp_0\in\R\times\R_{>0}\). Since \((-1,0)\in B_{\nu_1\dotsb\nu_{s+1}}\) by \eqref{eq:resolution_regions}, the horizontal ray \(\fp_0+\cone\set{(-1,0)}\) lies in \(\P_{\nu_1\dotsb\nu_{s+1}}\). Along \(\fp_0+\cone\set{(-1,0)}\), \(\fq_{s+1}\cdot\fp\) increases from \(r\) to \(+\infty\), so \(\fp_0+\cone\set{(-1,0)}\) meets \(\plane{\fq_{s+1}}{0}\) in \(\R\times\R_{>0}\), that is, in \(\cone(\bv_{\nu_1\dotsb\nu_{s+1}})\). Hence \((\P_{\nu_1\dotsb\nu_{s+1}},\bv_{\nu_1\dotsb\nu_{s+1}})\) is balanced.
}

In the quasi-homogeneous case, \Cref{cor:balanced_inheritance} with \(s=0\) recovers the balancedness assertion of \cite[Corollary~2.1\,(3)]{KK}.

\section{Upper bounds} \label{sec:upper_bounds}

In this section, we prove the upper bound in \Cref{thm:main}\,(A). Assume that \(\fN(P)\) is balanced. We first record two operator estimates. We then specify the neighborhood sizes in \eqref{eq:T_localized_decomposition}, estimate the operators localized at finite points, and fix a descending chain at infinity. For each cluster of the chain, we decompose the operator, compute the Hessian size on the resulting blocks, and combine the size and oscillatory estimates. We sum the blocks of the first cluster by the Cotlar--Stein lemma. For the other clusters, we first sum the blocks over the admissible boxes of \Cref{prop:admissible_box} by bounded overlap, and then sum over the dyadic sizes of these boxes.

\subsection{Analytic lemmas} \label{subsec:analytic}

On each dyadic or admissible box, the size estimate uses the side lengths of the box, and the oscillatory estimate uses a lower bound for the Hessian.

\Lemma{Size estimate, {\cite[Lemma~1.6]{PS94}}}{\label{lemma:size_est}
Let \(Tf(x)=\int K(x,y)f(y)\dy\), and assume that
	\begin{enumerate}[label=\rm (\alph*)]
		\item \(|K(x,y)|\le1\),
		\item for each \(y\), the set \(\set{x:K(x,y)\neq0}\) has measure at most \(\Delta x\),
		\item for each \(x\), the set \(\set{y:K(x,y)\neq0}\) has measure at most \(\Delta y\).
	\end{enumerate}
Then \(\norm{T}_{\op}\le(\Delta x\Delta y)^{1/2}\).
}

\Cref{lemma:size_est} follows from Schur's test. We also use the following variant \cite[Lemma~2.5]{KK} of the operator van der Corput lemma of Phong and Stein \cite{PS97}, and include the proof.

\Lemma{Oscillatory estimate}{\label{lemma:osc_est}
Let
	\[
		Tf(x)=\int\ee^{\ii\lambda P(x,y)}\psi_Q(x,y)f(y)\dy,
	\]
and assume that
	\begin{enumerate}[label=\rm (\alph*)]
		\item \(\psi_Q\) is supported in a box \(Q\) of side lengths \(\Delta x\) and \(\Delta y\),
		\item \(|\partial_y^b\psi_Q|\le C(\Delta y)^{-b}\) for \(b=0,1,2\),
		\item \(|P_{xy}(z,y)|\ge\omega>0\) whenever \((x,y),(x^{\prime},y)\in\supp\psi_Q\) and \(z\) lies between \(x\) and \(x^{\prime}\),
		\item under the same conditions, \(|\partial_y^bP_{xy}(z,y)|\le C\omega(\Delta y)^{-b}\) for \(b=1,2\).
	\end{enumerate}
Then \(\norm{T}_{\op}\lesssim(\lambda\omega)^{-1/2}\), with a constant depending only on \(C\).
}
\pf{
The kernel of \(TT^*\) is
	\[
		K(x,x^{\prime})
		=\int\ee^{\ii\lambda\Theta(x,x^{\prime},y)}A(x,x^{\prime},y)\dy,
	\]
where \(\Theta(x,x^{\prime},y)=P(x,y)-P(x^{\prime},y)\) and \(A(x,x^{\prime},y)=\psi_Q(x,y)\overline{\psi_Q(x^{\prime},y)}\). For \(x\neq x^{\prime}\), assumption (c) shows that \(P_{xy}(\cdot,y)\) has constant sign between \(x^{\prime}\) and \(x\). Hence assumptions (c) and (d) give, on \(\supp A\),
	\[
		|\partial_y\Theta|
		=\abs[\bigg]{\int_{x^{\prime}}^xP_{xy}(z,y)\d z}
		\ge\omega|x-x^{\prime}|
		\quad\text{and}\quad
		|\partial_y^{b+1}\Theta|
		\lesssim\omega|x-x^{\prime}|(\Delta y)^{-b}
		\quad\text{for }b=1,2.
	\]
Together with (a) and (b), two integrations by parts and the bound \(|K|\lesssim\Delta y\) yield
	\[
		|K(x,x^{\prime})|
		\lesssim
		\frac{\Delta y}{1+(\lambda\omega\Delta y|x-x^{\prime}|)^2}.
	\]
Schur's test gives \(\norm{T}_{\op}^2\lesssim(\lambda\omega)^{-1}\).
}

\subsection{Reduction of the upper bounds} \label{subsec:UB_reduction}

We first specify how small the numbers \(\epsilon_i\) in \eqref{eq:finite_localization} must be. We take every \(\epsilon_i\) so small that \Cref{prop:newton_family} applies. For a finite point \((x_i,y_i)\in\R^2\), we take \(\epsilon_i\) so small that \Cref{thm:PS@intro} applies to \(S=P\circ\tau_{(x_i,y_i)}\) and to every amplitude \(\chi\) supported in \([-\epsilon_i,\epsilon_i]^2\).

For a point \((x_i,y_i)\) at infinity, we consider the reduced phases \(P(\pm x,y)\circ\tau_{(x_i,y_i)}\) if \(x_i=\infty\), and \(P(y,\pm x)\circ\tau_{(y_i,x_i)}\) if \(y_i=\infty\). For the admissible boxes in \Cref{subsec:UB_intermediate,subsec:UB_final} and the testing boxes in \Cref{lemma:testing_boxes}, we also need derivative bounds for the Puiseux series in \(\cR_\R\) and the partial sums of these series. For each of these phases, the derivative of every \(\gamma\in\cR_\R\) has leading term \(\beta_1(\gamma)c_1(\gamma)x^{\beta_1(\gamma)-1}\), since \(\beta_1(\gamma)\neq0\). As in \eqref{eq:tail_condition}, since the exponents lie in \(q^{-1}\Z\), absolute convergence bounds the remaining terms by \(O(x^{\beta_1(\gamma)-1-1/q})\). We take \(0<\epsilon_i<1/4\) so small that, for each of these phases, the conclusions of \Cref{subsec:descending_chains,subsec:cutoffs,subsec:piece_hessian_scales} hold with \(\epsilon=\epsilon_i\) and every \(\gamma\in\cR_\R\) satisfies
	\begin{equation} \label{eq:derivative_condition}
		\sum_{j\ge2}|\beta_j(\gamma)c_j(\gamma)|x^{\beta_j(\gamma)-1}
		\le\frac14|\beta_1(\gamma)c_1(\gamma)|x^{\beta_1(\gamma)-1}
		\quad\text{for }x\ge\frac1{4\epsilon_i}.
	\end{equation}

Recall that the finite set \(\cB\subset(\R^*)^2\) in \eqref{eq:finite_localization} satisfies
	\[
		\R^2=\bigcup_{(x_i,y_i)\in\cB}N\paren[\big]{(x_i,y_i),\epsilon_i/16}.
	\]
The partition of unity constructed in \Cref{app:partition} gives the decomposition \eqref{eq:T_localized_decomposition},
	\[
		\cT^\lambda=\sum_{(x_i,y_i)\in\cB}\cT^\lambda_{(x_i,y_i)},
		\quad\text{where }
		\cT^\lambda_{(x_i,y_i)}f(x)
		=\int_\R\ee^{\ii\lambda P(x,y)}
			\psi_{N((x_i,y_i),\epsilon_i)}(x,y)f(y)\dy.
	\]
We first estimate \(\cT^\lambda_{(x_i,y_i)}\) at each finite point \((x_i,y_i)\in\cB\cap\R^2\). Let \(\delta_\loc(x_i,y_i)\) be the local Newton distance \eqref{eq:local_newton_distance} of \(P\circ\tau_{(x_i,y_i)}\), equivalently the forward Newton distance of the Newton pair at \((x_i,y_i)\) in \Cref{def:newton_family}\,\ref{item:pairs_finite}. For \(\lambda\ge1\), after translation by \(\tau_{(x_i,y_i)}\), \Cref{thm:PS@intro} applies by our choice of \(\epsilon_i\). For \(0<\lambda<1\), the amplitude is bounded with compact support, so the norm is \(O(1)\). Hence, for each finite point \((x_i,y_i)\in\cB\cap\R^2\),
	\begin{equation} \label{eq:finite_point_upper_bound}
		\norm{\cT_{(x_i,y_i)}^\lambda}_{\op}
		\lesssim
		\begin{cases}
			\lambda^{-\frac1{2(\delta_\loc(x_i,y_i)+1)}},
				&\text{if }\lambda\ge1,\\[1ex]
			1,&\text{if }0<\lambda<1.
		\end{cases}
	\end{equation}

It remains to estimate \(\cT^\lambda_{(x_i,y_i)}\) at the points at infinity \((x_i,y_i)\in\cB\setminus\R^2\). By the reduction in \Cref{subsubsec:reduction}, each such operator reduces to operators of the form \(T^\lambda_\infty\) in \eqref{eq:T_nbhd}, with one of the reduced phases above, parameter \(\epsilon=\epsilon_i\), and \(B\) as in \eqref{eq:model_B}. For \Cref{subsec:UB_root,subsec:UB_intermediate,subsec:UB_final}, we fix one such operator and write \(P\) for the phase of this operator and \(\epsilon\) for \(\epsilon_i\), so that
	\[
		T^\lambda_\infty f(x)
		=\int_\R\ee^{\ii\lambda P(x,y)}\psi_\infty(x,y)f(y)\dy,
		\quad\text{with }\supp\psi_\infty\subset D_B(\epsilon)\cap\set{x>0}.
	\]
Recall from \eqref{eq:model_B} that
	\[
		D_B(\epsilon)\cap\set{x>0}=
		\begin{cases}
			\set{(x,y):x\ge1/\epsilon,\ |y|\le\epsilon},
				&\text{at }(\infty,0),\\
			\set{(x,y):x\ge1/\epsilon,\ |y|\ge1/\epsilon},
				&\text{at }(\infty,\infty).
		\end{cases}
	\]
The cutoff \(\psi_\infty\) satisfies
	\begin{equation} \label{eq:model_cutoff_bounds}
		|\psi_\infty|\le1,\qquad
		|\partial_x\psi_\infty|\lesssim |x|^{-1},
		\qquad |\partial_y^b\psi_\infty|\lesssim |y|^{-b}
		\quad\text{for }b=1,2
	\end{equation}
for \(x>0\) and \(y\neq0\); see \Cref{app:partition}. \Cref{thm:resolution} decomposes \(T^\lambda_\infty\) into
	\[
		T^\lambda_\infty
		=T^\lambda_0
		+\sum_{\substack{\fR[\nu_1\dotsb\nu_t]\in\mathcal{DC}(\cR_\R)\\{}[\nu_1\dotsb\nu_t]\neq[0]}}
			T^\lambda_{\nu_1\dotsb\nu_t},
	\]
where \(T^\lambda_0\) has amplitude \(\psi_\infty\Psi_0\) for \(\cR_0\), and each \(T^\lambda_{\nu_1\dotsb\nu_t}\) has amplitude \(\psi_\infty\Psi_{\nu_1\dotsb\nu_t}\) for \(\cR_{\nu_1\dotsb\nu_t}\), as in \eqref{eq:resolution_decomposition}. By \Cref{prop:newton_family}, the Newton pairs of \(\cR_0\) and of every cluster \(\cR_{\nu_1\dotsb\nu_t}\) belong to the family of Newton pairs associated with the phase in \eqref{eq:T_glo}, and hence are balanced.

\subsection{The first cluster} \label{subsec:UB_root}

We first estimate the operator
	\[
		T^\lambda_0f(x)
		=\int_\R\ee^{\ii\lambda P(x,y)}
			\psi_\infty(x,y)\Psi_0(x,y)f(y)\dy.
	\]
The Newton pair of \(T^\lambda_0\) is \((\P_0,\bv_0)\), where
	\[
		\P_0=\conv\paren[\big]{\Lambda\paren[\big]{P_{xy}}+\cone B},
		\qquad
		\bv_0=(1,1),
	\]
with \(B=\set{(-1,0),(0,1)}\) at \((\infty,0)\), and \(B=\set{(-1,0),(0,-1)}\) at \((\infty,\infty)\). For \(\lambda>0\), set
	\[
		\delta(\lambda)\defeq
		\begin{cases}
			\df(\P_0,\bv_0),&\text{if }\lambda\ge1,\\
			\db(\P_0,\bv_0),&\text{if }0<\lambda<1
		\end{cases}
	\]
with \(1/(\delta(\lambda)+1)\) read as \(0\) when \(\delta(\lambda)=+\infty\). We prove
	\[
		\norm{T^\lambda_0}_{\op}
		\lesssim\lambda^{-\frac1{2(\delta(\lambda)+1)}}.
	\]

\subsubsection{Operator decomposition}

On \(\set{x\ge1/\epsilon}\), the cutoffs \(\psi_{\nu_1}\) have disjoint supports, so
	\begin{equation} \label{eq:amplitude@root}
		\Psi_0(x,y)
		=\prod_{\nu_1}
			\psi^c\paren[\Big]{
			\frac{y-c_1(\gamma_{\nu_1})x^{\beta_1(\gamma_{\nu_1})}}
			{\epsilon_0x^{\beta_1(\gamma_{\nu_1})}}},
		\quad\text{where }\psi^c=1-\psi.
	\end{equation}
To localize to one side of each curve \(y=c_1(\gamma_{\nu_1})x^{\beta_1(\gamma_{\nu_1})}\), we write
	\[
		\psi^c(u)=\psi^c_+(u)+\psi^c_-(u),
		\quad\text{where }\psi^c_\pm(u)\defeq\psi^c(u)\mathds{1}_{\{\pm u>0\}}.
	\]
The functions \(\psi^c_\pm\) are smooth, with \(\supp\psi^c_+=[1/2,\infty)\) and \(\supp\psi^c_-=(-\infty,-1/2]\). We fix one nonzero term in the expansion of \eqref{eq:amplitude@root} and continue to denote the term by \(\Psi_0\), with \(T^\lambda_0\) denoting the corresponding operator.

We decompose \(T^\lambda_0\) by
	\[
		T^\lambda_0=\sum_{J\in\Z^2}T^\lambda_{0,J},
		\quad\text{where }
		T^\lambda_{0,J}f(x)=\int_\R\ee^{\ii\lambda P(x,y)}A_J(x,y)f(y)\dy
	\]
with \(J=(j_1,j_2)\) and the amplitude
	\[
		A_J(x,y)\defeq\psi_\infty(x,y)\Psi_0(x,y)
			\chi\paren[\Big]{\frac{x}{2^{-j_1}}}
			\chi\paren[\Big]{\frac{y}{2^{-j_2}}}.
	\]
Since \(\psi_\infty\) is supported in \(D_{B}(\epsilon)\), every nonzero block has \(J\cdot\fb\ge0\) for every \(\fb\in B\), that is, \(J\in\cone^\vee(B)=\P_0^\vee\).

Let \(\fm_1,\dotsc,\fm_n\) be the vertices of \(\P_0\), ordered by increasing second coordinate. Since
	\[
		\P_0^\vee=\bigcup_{\ell=1}^n\fm_\ell^\vee
	\]
by \eqref{eq:dual_face_cover}, each nonzero block has \(J\in\fm_\ell^\vee\) for some \(\ell\), so that \(J\cdot\fm_\ell=\min_{\fp\in\P_0}J\cdot\fp\). Assigning each block to the first such vertex, we write
	\[
		T^\lambda_0=\sum_{\ell=1}^nT^\lambda_{0,\fm_\ell},
		\quad\text{where }
		T^\lambda_{0,\fm_\ell}
		\defeq\sum_{\substack{J\in\Z^2\cap\fm_\ell^\vee\\
			J\notin\fm_1^\vee\cup\dotsb\cup\fm_{\ell-1}^\vee}}
			T^\lambda_{0,J}.
	\]
We fix \(\ell\) and estimate \(T^\lambda_{0,\fm_\ell}\).

\subsubsection{Hessian and block estimates}

To fix the sign of \(y\), we write
	\[
		\chi\paren[\Big]{\frac{y}{2^{-j_2}}}
		=\chi_+\paren[\Big]{\frac{y}{2^{-j_2}}}
		+\chi_-\paren[\Big]{\frac{y}{2^{-j_2}}},
		\quad\text{where }\chi_\pm(u)\defeq\chi(u)\mathds{1}_{\{\pm u>0\}}.
	\]
We treat the part with \(\chi_+\), keeping the notation \(A_J\), \(T^\lambda_{0,J}\), and \(T^\lambda_{0,\fm_\ell}\) for the resulting amplitude and operators. The argument for \(\chi_-\) is identical.

For each \(\nu_1\), the chosen factor \(\psi^c_+\) or \(\psi^c_-\) gives, on \(\bigcup_J\supp A_J\),
	\[
		y\ge\paren[\Big]{c_1(\gamma_{\nu_1})+\frac{\epsilon_0}{2}}x^{\beta_1(\gamma_{\nu_1})}
		\quad\text{or}\quad
		y\le\paren[\Big]{c_1(\gamma_{\nu_1})-\frac{\epsilon_0}{2}}x^{\beta_1(\gamma_{\nu_1})},
	\]
respectively. Since each boundary curve is monotone in \(x>0\), every horizontal or vertical segment with endpoints in \(\bigcup_J\supp A_J\) satisfies the same inequality; compare \cite[Lemma~3.1]{KK}. The segment therefore lies in the support of the original cutoff \(\Psi_0\) in \eqref{eq:amplitude@root}. The segment also lies in \(D_{B}(\epsilon)\cap\set{x>0,\ y>0}\), a product of two intervals containing both endpoints. On every such segment, \Cref{lemma:normal_crossing_pieces}\,\ref{item:NC1} gives
	\begin{equation} \label{eq:initial_hessian_scale}
		\abs[\big]{P_{xy}(x,y)}
		\approx\sum_{\fm\in\Lambda}|a_\fm||x|^{m_1}|y|^{m_2},
	\end{equation}
where \(\Lambda=\Lambda\paren[\big]{P_{xy}}\). Differentiating the polynomial term by term and using \eqref{eq:initial_hessian_scale}, we obtain, for \(0\le a+b\le2\),
	\begin{equation} \label{eq:root_symbolic}
		\abs[\big]{\partial_x^a\partial_y^bP_{xy}(x,y)}
		\lesssim|x|^{-a}|y|^{-b}\abs[\big]{P_{xy}(x,y)}
	\end{equation}
on the same segments.

Let \(J\in\fm_\ell^\vee\). The amplitude \(A_J\) is supported in a box where \(|x|\approx2^{-j_1}\) and \(|y|\approx2^{-j_2}\). Since \(\bv_0=(1,1)\), this box has area \(\approx2^{-J\cdot\bv_0}\), and \Cref{lemma:size_est} yields the size estimate
	\[
		\norm{T^\lambda_{0,J}}_{\op}\lesssim2^{-J\cdot\bv_0/2}.
	\]

For the oscillatory estimate, we verify the hypotheses of \Cref{lemma:osc_est} along horizontal segments. Let \((x,y),(x^{\prime},y)\in\supp A_J\), and let \(z\) lie between \(x\) and \(x^{\prime}\). Then \(|z|\approx2^{-j_1}\) and \(|y|\approx2^{-j_2}\). Since \(J\in\fm_\ell^\vee\), we have \(J\cdot\fm_\ell\le J\cdot\fm\) for every \(\fm\in\Lambda\), and therefore \eqref{eq:initial_hessian_scale} gives
	\[
		\abs[\big]{P_{xy}(z,y)}\approx2^{-J\cdot\fm_\ell},
	\]
and \eqref{eq:root_symbolic} gives
	\[
		\abs[\big]{\partial_y^bP_{xy}(z,y)}
		\lesssim2^{-J\cdot\fm_\ell}(2^{-j_2})^{-b}
		\quad\text{for }b=1,2.
	\]
To apply \Cref{lemma:osc_est}, it remains to bound the derivatives of \(A_J\). The bounds in \eqref{eq:model_cutoff_bounds} also hold for each factor \(\psi^c_\pm\) in \eqref{eq:amplitude@root}, since the factor is a smooth function of \(yx^{-\beta_1(\gamma_{\nu_1})}\) and has derivatives supported where \(|y|\approx|x|^{\beta_1(\gamma_{\nu_1})}\) by \eqref{eq:epsilon_choice@trunc}. Including the dyadic cutoffs in \(A_J\), we obtain
	\begin{equation} \label{eq:amplitude_derivatives@root}
		|\partial_xA_J|\lesssim2^{j_1}
		\quad\text{and}\quad
		|\partial_y^bA_J|\lesssim(2^{-j_2})^{-b}
		\quad\text{for }b=1,2.
	\end{equation}
Therefore \Cref{lemma:osc_est} with \(\Delta y\approx2^{-j_2}\) and \(\omega\approx2^{-J\cdot\fm_\ell}\) yields
	\[
		\norm{T^\lambda_{0,J}}_{\op}\lesssim(\lambda2^{-J\cdot\fm_\ell})^{-1/2}.
	\]
We combine the size and oscillatory estimates to obtain
	\begin{equation} \label{eq:block@root}
		\norm{T^\lambda_{0,J}}_{\op}
		\lesssim\min\set[\big]{2^{-J\cdot\bv_0/2},
			(\lambda2^{-J\cdot\fm_\ell})^{-1/2}}.
	\end{equation}

It remains to relate \(J\cdot\fm_\ell\) to the Newton distance. Since \(J\in\fm_\ell^\vee\), we have \(J\cdot\fm_\ell=\min_{\fp\in\P_0}J\cdot\fp\). If \(\delta(\lambda)<\infty\), then \(\delta(\lambda)\bv_0\in\P_0\), and it follows that \(J\cdot\fm_\ell\le\delta(\lambda)J\cdot\bv_0\). We substitute this inequality into \eqref{eq:block@root} and balance the two quantities in the minimum to obtain
	\begin{equation} \label{eq:balanced@root}
		\norm{T^\lambda_{0,J}}_{\op}
		\lesssim\min\set[\big]{2^{-J\cdot\bv_0/2},
			\lambda^{-1/2}2^{\delta(\lambda)J\cdot\bv_0/2}}
		\le\lambda^{-\frac1{2(\delta(\lambda)+1)}}.
	\end{equation}
If \(\delta(\lambda)=\infty\), then \(\sigma\bv_0\in\P_0\) and hence \(J\cdot\fm_\ell\le\sigma J\cdot\bv_0\) for all sufficiently large \(\sigma\). Thus \(J\cdot\bv_0\ge0\), and the size estimate gives \(\norm{T^\lambda_{0,J}}_{\op}\lesssim1=\lambda^{-\frac1{2(\delta(\lambda)+1)}}\).

\subsubsection{Cotlar--Stein summation}

To sum the blocks for a fixed vertex \(\fm_\ell\), we estimate the products \((T^\lambda_{0,J})^*T^\lambda_{0,J^{\prime}}\) and \(T^\lambda_{0,J}(T^\lambda_{0,J^{\prime}})^*\). The \(x\)-supports of \(A_J\) and \(A_{J^{\prime}}\) are disjoint unless \(|j_1-j_1^{\prime}|\le2\), and the \(y\)-supports of \(A_J\) and \(A_{J^{\prime}}\) are disjoint unless \(|j_2-j_2^{\prime}|\le2\). Hence
	\begin{equation} \label{eq:vanishing_products@root}
		(T^\lambda_{0,J})^*T^\lambda_{0,J^{\prime}}=0
		\quad\text{if }|j_1-j_1^{\prime}|>2,
		\qquad
		T^\lambda_{0,J}(T^\lambda_{0,J^{\prime}})^*=0
		\quad\text{if }|j_2-j_2^{\prime}|>2.
	\end{equation}

\Lemma{Off-diagonal estimates}{\label{lemma:off_diagonal@root}
Let \(J,J^{\prime}\in\Z^2\cap\fm_\ell^\vee\).
\begin{enumerate}[label=\rm(\roman*)]
	\item \label{item:off_diagonal1}
		If \(|j_1-j_1^{\prime}|\le2\) and \(j_2^{\prime}\ge j_2+3\), then
			\begin{equation} \label{eq:off_diagonal1@root}
				\norm[\big]{(T^\lambda_{0,J})^*T^\lambda_{0,J^{\prime}}}_{\op}
				\lesssim2^{-|j_2-j_2^{\prime}|/2}
					\min\set[\big]{2^{-J\cdot\bv_0},(\lambda2^{-J\cdot\fm_\ell})^{-1}}.
			\end{equation}
	\item \label{item:off_diagonal2}
		If \(|j_2-j_2^{\prime}|\le2\) and \(j_1^{\prime}\ge j_1+3\), then
			\begin{equation} \label{eq:off_diagonal2@root}
				\norm[\big]{T^\lambda_{0,J}(T^\lambda_{0,J^{\prime}})^*}_{\op}
				\lesssim2^{-|j_1-j_1^{\prime}|/2}
					\min\set[\big]{2^{-J\cdot\bv_0},(\lambda2^{-J\cdot\fm_\ell})^{-1}}.
			\end{equation}
\end{enumerate}
}
\pf{
We prove \eqref{eq:off_diagonal1@root}; interchanging \(x\) and \(y\) gives \eqref{eq:off_diagonal2@root}. The kernel of \((T^\lambda_{0,J})^*T^\lambda_{0,J^{\prime}}\) is
	\[
		K(y,y^{\prime})=\int\ee^{-\ii\lambda\Theta(x,y,y^{\prime})}
			\overline{A_J(x,y)}A_{J^{\prime}}(x,y^{\prime})\dx,
		\quad\text{where }
		\Theta=P(x,y)-P(x,y^{\prime}).
	\]
The amplitude of \(K\) is supported in an interval of length \(O(2^{-j_1})\) and has \(x\)-derivative \(O(2^{j_1})\) by \eqref{eq:amplitude_derivatives@root}. For \(x\) in the support of the integrand, the Hessian has constant sign on the vertical segment from \((x,y^{\prime})\) to \((x,y)\) by \eqref{eq:initial_hessian_scale}. Since \(\supp\chi_+\subset(0,\infty)\) and \(j_2^{\prime}\ge j_2+3\), this segment contains \(\set{x}\times[y/2,y]\). On the subinterval \([y/2,y]\), we have \(z\approx2^{-j_2}\), so \eqref{eq:initial_hessian_scale} and \(J\in\fm_\ell^\vee\) give \(\abs[\big]{P_{xy}(x,z)}\approx2^{-J\cdot\fm_\ell}\). Hence
	\[
		|\partial_x\Theta|
		=\int_{y^{\prime}}^y\abs[\big]{P_{xy}(x,z)}\d z
		\gtrsim2^{-j_2}2^{-J\cdot\fm_\ell}.
	\]
Since the Hessian has constant sign on the segment, \eqref{eq:root_symbolic} gives
	\[
		|\partial_x^2\Theta|
		\lesssim|x|^{-1}\int_{y^{\prime}}^y
			\abs[\big]{P_{xy}(x,z)}\d z
		=|x|^{-1}|\partial_x\Theta|.
	\]
Combining the trivial bound with one integration by parts in \(x\), we obtain
	\[
		|K(y,y^{\prime})|
		\lesssim\min\set[\big]{2^{-j_1},
			2^{j_2}(\lambda2^{-J\cdot\fm_\ell})^{-1}}.
	\]
Since \(|y|\approx2^{-j_2}\) and \(|y^{\prime}|\approx2^{-j_2^{\prime}}\) on \(\supp K\), Schur's test proves \eqref{eq:off_diagonal1@root}.
}

Write \(|J-J^{\prime}|=|j_1-j_1^{\prime}|+|j_2-j_2^{\prime}|\). For \(|J-J^{\prime}|\le4\), we use \eqref{eq:block@root} and \eqref{eq:balanced@root}. Let \(|J-J^{\prime}|>4\). By \eqref{eq:vanishing_products@root}, the product \((T^\lambda_{0,J})^*T^\lambda_{0,J^{\prime}}\) vanishes unless \(|j_1-j_1^{\prime}|\le2\), and then \(|j_2-j_2^{\prime}|\ge3\), so \Cref{lemma:off_diagonal@root}\,\ref{item:off_diagonal1} applies after interchanging \(J\) and \(J^{\prime}\) if necessary. In the same way, \(T^\lambda_{0,J}(T^\lambda_{0,J^{\prime}})^*\) vanishes unless \(|j_2-j_2^{\prime}|\le2\), and then \Cref{lemma:off_diagonal@root}\,\ref{item:off_diagonal2} applies. We balance as in \eqref{eq:balanced@root} to obtain
	\[
		\norm[\big]{(T^\lambda_{0,J})^*T^\lambda_{0,J^{\prime}}}_{\op}
		+\norm[\big]{T^\lambda_{0,J}(T^\lambda_{0,J^{\prime}})^*}_{\op}
		\lesssim\lambda^{-\frac1{\delta(\lambda)+1}}2^{-|J-J^{\prime}|/2}.
	\]
By the Cotlar--Stein lemma \cite{St93}, \(\norm{T^\lambda_{0,\fm_\ell}}_{\op}\lesssim\lambda^{-1/(2(\delta(\lambda)+1))}\). We add the parts with \(\chi_+\) and \(\chi_-\), and sum over \(\ell\) and over the terms of the product \eqref{eq:amplitude@root} to obtain
	\begin{equation} \label{eq:UB_root}
		\norm{T^\lambda_0}_{\op}
		\lesssim\lambda^{-\frac1{2(\delta(\lambda)+1)}}.
	\end{equation}

\subsection{The intermediate clusters} \label{subsec:UB_intermediate}

Fix a nontrivial maximal chain \(\fR[\nu_1\dotsb\nu_t]\) and an index \(1\le s\le t-1\). We estimate the operator
	\[
		T^\lambda_{\nu_1\dotsb\nu_s}f(x)
		=\int_\R\ee^{\ii\lambda P(x,y)}
			\psi_\infty(x,y)\Psi_{\nu_1\dotsb\nu_s}(x,y)f(y)\dy.
	\]
We use the adapted coordinates
	\[
		(x,Y)=(x,y-[\gamma_{\nu_s}]_{\le s}(x))
	\]
and abbreviate \(\beta_1=\beta_1(\gamma_{\nu_s})\), \(\beta_s=\beta_s(\gamma_{\nu_s})\), and \(\Psi=\Psi_{\nu_1\dotsb\nu_s}\). The Newton pair of \(T^\lambda_{\nu_1\dotsb\nu_s}\) is \((\P_{\nu_1\dotsb\nu_s},\bv_{\nu_1\dotsb\nu_s})\), where
	\[
		\P_{\nu_1\dotsb\nu_s}=\conv\paren[\big]{\Lambda_{\nu_1\dotsb\nu_s}+\cone\set{(-1,0),(-\beta_s,1)}},
		\qquad
		\bv_{\nu_1\dotsb\nu_s}=(1-\beta_1,2),
	\]
and \(\Lambda_{\nu_1\dotsb\nu_s}=\Lambda\paren[\big]{P_{xy}\circ\Phi_{\nu_1\dotsb\nu_s}^{-1}}\). For \(\lambda>0\), set
	\[
		\delta(\lambda)\defeq
		\begin{cases}
			\df(\P_{\nu_1\dotsb\nu_s},\bv_{\nu_1\dotsb\nu_s}),&\text{if }\lambda\ge1,\\
			\db(\P_{\nu_1\dotsb\nu_s},\bv_{\nu_1\dotsb\nu_s}),&\text{if }0<\lambda<1
		\end{cases}
	\]
with \(1/(\delta(\lambda)+1)\) read as \(0\) when \(\delta(\lambda)=+\infty\). We prove
	\[
		\norm{T^\lambda_{\nu_1\dotsb\nu_s}}_{\op}
		\lesssim\lambda^{-\frac1{2(\delta(\lambda)+1)}}.
	\]

\subsubsection{Operator decomposition}

On \(\set{x\ge1/\epsilon}\), the cutoffs of the subclusters have disjoint supports, so
	\begin{equation} \label{eq:amplitude@intermediate}
		\Psi(x,y)=
			\psi\paren[\Big]{\frac{y-[\gamma_{\nu_s}]_{\le s}(x)}{\epsilon_0x^{\beta_s}}}
			\prod_{\nu_{s+1}}
				\psi^c\paren[\Big]{
				\frac{y-[\gamma_{\nu_{s+1}}]_{\le s+1}(x)}
				{\epsilon_0x^{\beta_{s+1}(\gamma_{\nu_{s+1}})}}},
			\quad\text{where }\psi^c=1-\psi.
	\end{equation}
To localize to one side of each curve \(y=[\gamma_{\nu_{s+1}}]_{\le s+1}(x)\), we write
	\[
		\psi^c(u)=\psi^c_+(u)+\psi^c_-(u),
		\quad\text{where }\psi^c_\pm(u)\defeq\psi^c(u)\mathds{1}_{\{\pm u>0\}}.
	\]
The functions \(\psi^c_\pm\) are smooth, with \(\supp\psi^c_+=[1/2,\infty)\) and \(\supp\psi^c_-=(-\infty,-1/2]\). We fix one nonzero term in the expansion of \eqref{eq:amplitude@intermediate} and continue to denote the term by \(\Psi\), with \(T^\lambda_{\nu_1\dotsb\nu_s}\) denoting the corresponding operator. On \(\supp\Psi\),
	\begin{equation} \label{eq:sides@intermediate}
		\abs[\big]{y-[\gamma_{\nu_s}]_{\le s}(x)}\le\epsilon_0|x|^{\beta_s}
		\quad\text{and}\quad
		\abs[\big]{y-[\gamma_{\nu_{s+1}}]_{\le s+1}(x)}
		\ge\frac{\epsilon_0}{2}|x|^{\beta_{s+1}(\gamma_{\nu_{s+1}})}
		\quad\text{for every }\nu_{s+1}.
	\end{equation}

We first decompose \(T^\lambda_{\nu_1\dotsb\nu_s}\) by
	\[
		T^\lambda_{\nu_1\dotsb\nu_s}=\sum_{j_1\in\Z}T^\lambda_{j_1},
		\quad \text{where }
		T^\lambda_{j_1}f(x)=\int_\R\ee^{\ii\lambda P(x,y)}
			\psi_\infty(x,y)\Psi(x,y)
			\chi\paren[\Big]{\frac{x}{2^{-j_1}}}f(y)\dy.
	\]
On the support of this amplitude, \(|x|\approx2^{-j_1}\) and \(|y|\approx|x|^{\beta_1}\approx2^{-j_1\beta_1}\). Since \(\beta_1\neq0\), both the \(x\)- and \(y\)-projections of these supports have bounded overlap as \(j_1\) varies, and hence
	\begin{equation} \label{eq:j1_reduction@intermediate}
		\norm{T^\lambda_{\nu_1\dotsb\nu_s}}_{\op}
		\lesssim\sup_{j_1}\norm{T^\lambda_{j_1}}_{\op}.
	\end{equation}

Since \(x\ge1/\epsilon\) on \(\supp\psi_\infty\), \(T^\lambda_{j_1}=0\) unless \(j_1<0\) and \(I_{j_1}\defeq[2^{-j_1-1},2^{-j_1+1}]\subset[1/(4\epsilon),\infty)\). Fix such a \(j_1\). We next decompose \(T^\lambda_{j_1}\) by
	\[
		T^\lambda_{j_1}=\sum_{j_2\in\Z}T^\lambda_{j_1,j_2},
		\quad\text{where }
		T^\lambda_{j_1,j_2}f(x)=\int_\R\ee^{\ii\lambda P(x,y)}A_J(x,y)f(y)\dy
	\]
with \(J=(j_1,j_2)\) and the amplitude
	\[
		A_J(x,y)\defeq\psi_\infty(x,y)\Psi(x,y)
			\chi\paren[\Big]{\frac{x}{2^{-j_1}}}
			\chi\paren[\Big]{\frac{y-[\gamma_{\nu_s}]_{\le s}(x)}{2^{-j_2}}}.
	\]
On \(\supp A_J\), \eqref{eq:sides@intermediate} gives \(2^{-j_2-1}\le|y-[\gamma_{\nu_s}]_{\le s}(x)|\le\epsilon_0|x|^{\beta_s}\) with \(2^{-j_1-1}\le|x|\le2^{-j_1+1}\). Hence, if \(A_J\neq0\), the choice \eqref{eq:epsilon_choice@trunc} of \(\epsilon_0\) gives
	\begin{equation} \label{eq:dyadic_index_cone@intermediate}
		2^{-j_2}\le2^{-j_1\beta_s}\le2^{-j_1\beta_1}.
	\end{equation}
The inequalities \(j_1<0\) and \(2^{-j_2}\le2^{-j_1\beta_s}\) show that \(J\cdot(-1,0)\ge0\) and \(J\cdot(-\beta_s,1)\ge0\), that is, \(J\in\cone^\vee(B_{\nu_1\dotsb\nu_s})=\P_{\nu_1\dotsb\nu_s}^\vee\).

The partial sum \([\gamma_{\nu_s}]_{\le s}\) keeps the first term of \(\gamma_{\nu_s}\), so \eqref{eq:derivative_condition} gives the derivative of \([\gamma_{\nu_s}]_{\le s}\) a constant sign and the size \(\approx|x|^{\beta_1-1}\) on \(I_{j_1}\). Then, by \eqref{eq:dyadic_index_cone@intermediate}, \Cref{prop:admissible_box} applies with \(g=[\gamma_{\nu_s}]_{\le s}\) and \(h=2^{-j_2}\). We finally decompose \(T^\lambda_{j_1,j_2}\) by
	\[
		T^\lambda_{j_1,j_2}=\sum_\mu T^\lambda_{j_2,\mu},
		\quad\text{where }
		T^\lambda_{j_2,\mu}f(x)=\int_\R\ee^{\ii\lambda P(x,y)}A_J(x,y)\mathds{1}_{[x_\mu,x_{\mu+1}]}(x)f(y)\dy.
	\]

Let \(\fm_1,\dotsc,\fm_n\) be the vertices of \(\P_{\nu_1\dotsb\nu_s}\), ordered by increasing second coordinate. Since
	\[
		\P_{\nu_1\dotsb\nu_s}^\vee=\bigcup_{\ell=1}^n\fm_\ell^\vee
	\]
by \eqref{eq:dual_face_cover}, each nonzero \(T^\lambda_{j_1,j_2}\) has \(J\in\fm_\ell^\vee\) for some \(\ell\), so that \(J\cdot\fm_\ell=\min_{\fp\in\P_{\nu_1\dotsb\nu_s}}J\cdot\fp\). Assigning each \(T^\lambda_{j_1,j_2}\) to the first such vertex, we write
	\begin{equation} \label{eq:vertex_decomposition@intermediate}
		T^\lambda_{j_1}=\sum_{\ell=1}^nT^\lambda_{j_1,\fm_\ell},
		\quad\text{where }
		T^\lambda_{j_1,\fm_\ell}
		\defeq\sum_{\substack{j_2:\,(j_1,j_2)\in\fm_\ell^\vee\\
			(j_1,j_2)\notin\fm_1^\vee\cup\dotsb\cup\fm_{\ell-1}^\vee}}
			T^\lambda_{j_1,j_2}.
	\end{equation}
We fix \(\ell\) and estimate \(T^\lambda_{j_1,\fm_\ell}\).

\subsubsection{Hessian and block estimates}

Let \((x,y)\) and \((x^{\prime},y)\) lie in the support of the amplitude of \(T^\lambda_{j_1}\), and let \(z\) lie between \(x\) and \(x^{\prime}\). The regions in \eqref{eq:sides@intermediate} are bounded by the curves
	\[
		y=[\gamma_{\nu_s}]_{\le s}(x)\pm\epsilon_0x^{\beta_s}
		\quad\text{and}\quad
		y=[\gamma_{\nu_{s+1}}]_{\le s+1}(x)\pm\frac{\epsilon_0}2x^{\beta_{s+1}(\gamma_{\nu_{s+1}})}.
	\]
By \eqref{eq:epsilon_choice@trunc} and \eqref{eq:derivative_condition}, each boundary curve is monotone on \(I_{j_1}\). Both endpoints lie between the two curves \(y=[\gamma_{\nu_s}]_{\le s}(x)\pm\epsilon_0x^{\beta_s}\). For each \(\nu_{s+1}\), the chosen factor \(\psi^c_+\) or \(\psi^c_-\) gives, at both endpoints,
	\[
		y\ge[\gamma_{\nu_{s+1}}]_{\le s+1}(x)+\frac{\epsilon_0}2x^{\beta_{s+1}(\gamma_{\nu_{s+1}})}
		\quad\text{or}\quad
		y\le[\gamma_{\nu_{s+1}}]_{\le s+1}(x)-\frac{\epsilon_0}2x^{\beta_{s+1}(\gamma_{\nu_{s+1}})},
	\]
respectively. By monotonicity, the point \((z,y)\) satisfies \eqref{eq:sides@intermediate} and the same inequality for each \(\nu_{s+1}\). The point therefore lies in the support of the original cutoff \(\Psi\) in \eqref{eq:amplitude@intermediate}. Hence \Cref{lemma:normal_crossing_pieces}\,\ref{item:NC2} gives
	\begin{equation} \label{eq:hessian_scale@intermediate}
		\abs[\big]{P_{xy}(z,y)}
		\approx\sum_{\fm\in\Lambda_{\nu_1\dotsb\nu_s}}
			|a_\fm||z|^{m_1}|Y|^{m_2},
		\quad\text{where }Y=y-[\gamma_{\nu_s}]_{\le s}(z).
	\end{equation}

To fix the sign of \(y-[\gamma_{\nu_s}]_{\le s}(x)\), we write
	\[
		\chi\paren[\Big]{\frac{y-[\gamma_{\nu_s}]_{\le s}(x)}{2^{-j_2}}}
		=\chi_+\paren[\Big]{\frac{y-[\gamma_{\nu_s}]_{\le s}(x)}{2^{-j_2}}}
		+\chi_-\paren[\Big]{\frac{y-[\gamma_{\nu_s}]_{\le s}(x)}{2^{-j_2}}},
	\]
where \(\chi_\pm(u)\defeq\chi(u)\mathds{1}_{\{\pm u>0\}}\). We treat the part with \(\chi_+\), keeping the notation \(A_J\) and \(T^\lambda_{j_2,\mu}\) for the resulting amplitude and operators. The argument for \(\chi_-\) is identical.

Let \(J\in\fm_\ell^\vee\). By \Cref{prop:admissible_box}\,\ref{item:A2}, the amplitude of \(T^\lambda_{j_2,\mu}\) is supported in the admissible box \(B_{\mu,h}\), where \(h=2^{-j_2}\). Since \(\bv_{\nu_1\dotsb\nu_s}=(1-\beta_1,2)\), \Cref{prop:admissible_box}\,\ref{item:A1} shows that this box has area \(\approx2^{-j_1(1-\beta_1)}2^{-2j_2}=2^{-J\cdot\bv_{\nu_1\dotsb\nu_s}}\), and \Cref{lemma:size_est} yields the size estimate
	\[
		\norm{T^\lambda_{j_2,\mu}}_{\op}\lesssim2^{-J\cdot\bv_{\nu_1\dotsb\nu_s}/2}.
	\]

For the oscillatory estimate, we verify the hypotheses of \Cref{lemma:osc_est} along horizontal segments. Let \((x,y)\) and \((x^{\prime},y)\) lie in the support of the amplitude of \(T^\lambda_{j_2,\mu}\), and let \(z\) lie between \(x\) and \(x^{\prime}\). The choice of \(\chi_+\) places \(y-[\gamma_{\nu_s}]_{\le s}(x)\) and \(y-[\gamma_{\nu_s}]_{\le s}(x^{\prime})\) in \([2^{-j_2-1},2^{-j_2+1}]\). Since \([\gamma_{\nu_s}]_{\le s}\) is monotone on \(I_{j_1}\), we also have \(Y=y-[\gamma_{\nu_s}]_{\le s}(z)\in[2^{-j_2-1},2^{-j_2+1}]\). The Taylor support \(\Lambda_{\nu_1\dotsb\nu_s}\) is finite because \([\gamma_{\nu_s}]_{\le s}\) is a finite sum. Using \(|z|\approx2^{-j_1}\) and \(|Y|\approx2^{-j_2}\) in \eqref{eq:hessian_scale@intermediate}, we obtain
	\[
		\abs[\big]{P_{xy}(z,y)}
		\approx\max_{\fm\in\Lambda_{\nu_1\dotsb\nu_s}}2^{-J\cdot\fm}
		=2^{-J\cdot\fm_\ell},
	\]
where the equality follows from \(J\in\fm_\ell^\vee\).
We differentiate the expansion \eqref{eq:adapted_expansion} to obtain, for \(b=1,2\),
	\[
		\abs[\big]{\partial_y^bP_{xy}(z,y)}
		\lesssim\sum_{\substack{\fm\in\Lambda_{\nu_1\dotsb\nu_s}\\m_2\ge b}}
			|a_\fm||z|^{m_1}|Y|^{m_2-b}
		\lesssim(2^{-j_2})^{-b}2^{-J\cdot\fm_\ell}.
	\]
To apply \Cref{lemma:osc_est}, it remains to bound the \(y\)-derivatives of \(A_J\), since the factor \(\mathds{1}_{[x_\mu,x_{\mu+1}]}(x)\) does not depend on \(y\). On \(\supp A_J\), \eqref{eq:dyadic_index_cone@intermediate} gives \(2^{-j_2}\le2^{-j_1\beta_s}\approx|x|^{\beta_s}\) and \(2^{-j_2}\le2^{-j_1\beta_1}\approx|y|\). Each \(y\)-derivative of the factor of a subcluster \(\cR_{\nu_1\dotsb\nu_s\nu_{s+1}}\) in \eqref{eq:amplitude@intermediate} contributes \(O(|x|^{-\beta_{s+1}(\gamma_{\nu_{s+1}})})\) and vanishes unless \(|y-[\gamma_{\nu_{s+1}}]_{\le s+1}(x)|\le\epsilon_0|x|^{\beta_{s+1}(\gamma_{\nu_{s+1}})}\), where
	\[
		2^{-j_2}\approx|y-[\gamma_{\nu_s}]_{\le s}(x)|
		\le\paren[\big]{|c_{s+1}(\gamma_{\nu_{s+1}})|+\epsilon_0}|x|^{\beta_{s+1}(\gamma_{\nu_{s+1}})}.
	\]
Hence \eqref{eq:amplitude@intermediate} and \(|\partial_y^b\psi_\infty|\lesssim|y|^{-b}\) give \(|\partial_y^bA_J|\lesssim(2^{-j_2})^{-b}\). Therefore \Cref{lemma:osc_est} with \(\Delta y\approx2^{-j_2}\) and \(\omega\approx2^{-J\cdot\fm_\ell}\) yields
	\[
		\norm{T^\lambda_{j_2,\mu}}_{\op}\lesssim(\lambda2^{-J\cdot\fm_\ell})^{-1/2}.
	\]
We combine the size and oscillatory estimates to obtain
	\begin{equation} \label{eq:block@intermediate}
		\norm{T^\lambda_{j_2,\mu}}_{\op}
		\lesssim\min\set[\big]{2^{-J\cdot\bv_{\nu_1\dotsb\nu_s}/2},
			(\lambda2^{-J\cdot\fm_\ell})^{-1/2}}.
	\end{equation}

It remains to relate \(J\cdot\fm_\ell\) to the Newton distance. Since \(J\in\fm_\ell^\vee\), we have \(J\cdot\fm_\ell=\min_{\fp\in\P_{\nu_1\dotsb\nu_s}}J\cdot\fp\). If \(\delta(\lambda)<\infty\), then \(\delta(\lambda)\bv_{\nu_1\dotsb\nu_s}\in\P_{\nu_1\dotsb\nu_s}\), and it follows that \(J\cdot\fm_\ell\le\delta(\lambda)J\cdot\bv_{\nu_1\dotsb\nu_s}\). We substitute this inequality into \eqref{eq:block@intermediate} and balance the two quantities in the minimum to obtain
	\begin{equation} \label{eq:balanced@intermediate}
		\norm{T^\lambda_{j_2,\mu}}_{\op}
		\lesssim\min\set[\big]{2^{-J\cdot\bv_{\nu_1\dotsb\nu_s}/2},
			\lambda^{-1/2}2^{\delta(\lambda)J\cdot\bv_{\nu_1\dotsb\nu_s}/2}}
		\le\lambda^{-\frac1{2(\delta(\lambda)+1)}}.
	\end{equation}
If \(\delta(\lambda)=\infty\), then \(\sigma\bv_{\nu_1\dotsb\nu_s}\in\P_{\nu_1\dotsb\nu_s}\) and hence \(J\cdot\fm_\ell\le\sigma J\cdot\bv_{\nu_1\dotsb\nu_s}\) for all sufficiently large \(\sigma\). Thus \(J\cdot\bv_{\nu_1\dotsb\nu_s}\ge0\), and the size estimate gives \(\norm{T^\lambda_{j_2,\mu}}_{\op}\lesssim1=\lambda^{-\frac1{2(\delta(\lambda)+1)}}\).

\subsubsection{Summation}

For fixed \(j_2\), both the \(x\)- and \(y\)-projections of the boxes \(B_{\mu,h}\), where \(h=2^{-j_2}\), have bounded overlap by \Cref{prop:admissible_box}\,\ref{item:A2}. Hence
	\begin{equation} \label{eq:box_block@intermediate}
		\norm[\Big]{\sum_\mu T^\lambda_{j_2,\mu}}_{\op}
		\lesssim\sup_\mu\norm{T^\lambda_{j_2,\mu}}_{\op}.
	\end{equation}
The same bound holds for the part with \(\chi_-\). Since \(T^\lambda_{j_1,j_2}\) is the sum of the parts with \(\chi_+\) and \(\chi_-\), \eqref{eq:block@intermediate} gives
	\begin{equation} \label{eq:j2_estimate@intermediate}
		\norm{T^\lambda_{j_1,j_2}}_{\op}
		\lesssim\min\set[\big]{2^{-J\cdot\bv_{\nu_1\dotsb\nu_s}/2},(\lambda2^{-J\cdot\fm_\ell})^{-1/2}}.
	\end{equation}

\emph{The case \(m_{\ell,2}\ge1\).} By \eqref{eq:j2_estimate@intermediate}, we have
	\[
		\begin{aligned}
			\norm{T^\lambda_{j_1,\fm_\ell}}_{\op}
			&\lesssim\sum_{j_2:\,J\in\fm_\ell^\vee}\min\set[\big]{
				2^{-j_1(1-\beta_1)/2}\,2^{-j_2},\
				\lambda^{-1/2}2^{j_1m_{\ell,1}/2}\,2^{j_2m_{\ell,2}/2}}\\
			&\lesssim\sup_{j_2:\,J\in\fm_\ell^\vee}\min\set[\big]{
				2^{-J\cdot\bv_{\nu_1\dotsb\nu_s}/2},
				(\lambda2^{-J\cdot\fm_\ell})^{-1/2}}
			\le\lambda^{-\frac1{2(\delta(\lambda)+1)}}.
		\end{aligned}
	\]
Since \(m_{\ell,2}\ge1\), the geometric sum gives the second inequality, and we obtain the last inequality by balancing as in \eqref{eq:balanced@intermediate}.

\emph{The case \(m_{\ell,2}=0\).} Here \(\fm_\ell=\fm_1=(m_{1,1},0)\). The oscillatory bound in \eqref{eq:j2_estimate@intermediate} is independent of \(j_2\), so we estimate \(T^\lambda_{j_1,\fm_1}\) as a single operator. Let \((-1,-\beta_*)\) be the inward normal of the nonhorizontal edge incident to \(\fm_1\), so that \(\fm_1^\vee=\cone\set{(0,1),(-1,-\beta_*)}\). For the fixed \(j_1<0\), we set
	\[
		\widetilde J\defeq(\tilde j_1,\tilde j_2)=(j_1,\lceil j_1\beta_*\rceil)\in\fm_1^\vee.
	\]
Then \((j_1,j_2)\in\fm_1^\vee\) if and only if \(j_2\ge\tilde j_2\). We combine both signs of \(Y\) before estimating the sum. The resulting cutoff need not vanish on \(Y=0\), so restricting it to one side could destroy its smoothness. Since \(\sum_{j_2\ge\tilde j_2}\chi(u/2^{-j_2})=\psi(u/2^{-\tilde j_2+1})\) for \(u\neq0\), we may take the amplitude of \(T^\lambda_{j_1,\fm_1}\) to be
	\[
		\widetilde A(x,y)
		\defeq\psi_\infty(x,y)\Psi(x,y)
			\chi\paren[\Big]{\frac{x}{2^{-j_1}}}
			\psi\paren[\Big]{\frac{y-[\gamma_{\nu_s}]_{\le s}(x)}{2^{-\tilde j_2+1}}}.
	\]

For the oscillatory estimate, let \((z,y)\) lie on a horizontal segment with endpoints in \(\supp\widetilde A\). Since both endpoints lie in the support of the amplitude of \(T^\lambda_{j_1}\), the term with \(\fm=\fm_1\) in \eqref{eq:hessian_scale@intermediate} gives
	\[
		\abs[\big]{P_{xy}(z,y)}
		\gtrsim|z|^{m_{1,1}}\approx2^{-\widetilde J\cdot\fm_1}.
	\]
The cutoff in \(\widetilde A\) bounds \(|y-[\gamma_{\nu_s}]_{\le s}(x)|\) by \(2^{-\tilde j_2+1}\) at both endpoints. Since \([\gamma_{\nu_s}]_{\le s}\) is monotone on \(I_{j_1}\), the same bound holds at \((z,y)\). Since \(\widetilde J\in\fm_1^\vee\), we differentiate \eqref{eq:adapted_expansion} term by term and obtain
	\[
		\abs[\big]{\partial_y^bP_{xy}(z,y)}
		\lesssim(2^{-\tilde j_2})^{-b}2^{-\widetilde J\cdot\fm_1}
		\quad\text{for }b=1,2.
	\]

For the amplitude bounds, let \(\cR_{\nu_1\dotsb\nu_s\nu_{s+1}}\) be a subcluster of \(\cR_{\nu_1\dotsb\nu_s}\), and write \(\beta_{s+1}=\beta_{s+1}(\gamma_{\nu_{s+1}})\). By \Cref{lemma:rigidity}, the supporting line with inward normal \((-1,-\beta_{s+1})\) meets \(\P_{\nu_1\dotsb\nu_s}\) at a point in \(\R\times\R_{>0}\). Since the nonhorizontal edge of \(\P_{\nu_1\dotsb\nu_s}\) incident to \(\fm_1=(m_{1,1},0)\) has inward normal \((-1,-\beta_*)\), the convexity of \(\P_{\nu_1\dotsb\nu_s}\) gives \(\beta_{s+1}\ge\beta_*\); see \Cref{fig:horizontal_vertex}\,(a). Together with \(j_1<0\), we obtain
	\begin{equation} \label{eq:tilde_j2_scale@intermediate}
		2^{-\tilde j_2}\le2^{-j_1\beta_*}\le2^{-j_1\beta_{s+1}}.
	\end{equation}
Thus \(2^{-\tilde j_2}\lesssim|x|^{\beta_{s+1}}\) on \(\supp\widetilde A\) for every subcluster. Since \(\beta_{s+1}<\beta_s\le\beta_1\) and \(|y|\approx|x|^{\beta_1}\) on this support, \eqref{eq:amplitude@intermediate} and \(|\partial_y^b\psi_\infty|\lesssim|y|^{-b}\) give \(|\partial_y^b\widetilde A|\lesssim(2^{-\tilde j_2})^{-b}\) for \(b=1,2\).

By \eqref{eq:tilde_j2_scale@intermediate} and \(\beta_{s+1}\le\beta_1\), \Cref{prop:admissible_box} applies with \(g=[\gamma_{\nu_s}]_{\le s}\) and \(h=2^{-\tilde j_2}\). We split \(\widetilde A\) over the resulting intervals \([x_\mu,x_{\mu+1}]\) and apply \Cref{lemma:size_est,lemma:osc_est} to each piece with \(\Delta y\approx2^{-\tilde j_2}\) and \(\omega\approx2^{-\widetilde J\cdot\fm_1}\). By the bounded overlap in \Cref{prop:admissible_box}\,\ref{item:A2}, balancing as in \eqref{eq:balanced@intermediate} gives
	\[
		\norm{T^\lambda_{j_1,\fm_1}}_{\op}
		\lesssim\min\set[\big]{2^{-\widetilde J\cdot\bv_{\nu_1\dotsb\nu_s}/2},
			(\lambda2^{-\widetilde J\cdot\fm_1})^{-1/2}}
		\le\lambda^{-\frac1{2(\delta(\lambda)+1)}}.
	\]

We sum over \(\ell\) in \eqref{eq:vertex_decomposition@intermediate}, use \eqref{eq:j1_reduction@intermediate}, and sum over the terms of the product \eqref{eq:amplitude@intermediate} to obtain
	\begin{equation} \label{eq:UB_intermediate}
		\norm{T^\lambda_{\nu_1\dotsb\nu_s}}_{\op}
		\lesssim\lambda^{-\frac1{2(\delta(\lambda)+1)}}
		\quad\text{for }1\le s\le t-1.
	\end{equation}

\begin{figure}[htbp]
\centering
	\begin{tikzpicture}[
	  x=1.08cm,y=1.08cm,
	  font=\small,
	  >=Latex,
	  axis/.style={->,line width=.4pt,black!60},
	  boundary/.style={line width=.95pt,line cap=round,line join=round},
	  supportline/.style={densely dashed,line width=.6pt,black!65},
	  normal/.style={->,line width=.65pt},
	  dot/.style={circle,fill=black,inner sep=1.65pt},
	  every node/.style={inner sep=2pt}
	]
	  \begin{scope}
	    \coordinate (M1) at (1,0);
	    \coordinate (M2) at (3,1);
	    \coordinate (M3) at (4,2);
	    \fill[black!8] (-.7,0) -- (M1) -- (M2) -- (M3)
	      -- (4.8,4) -- (-.7,4) -- cycle;
	    \draw[axis] (-.85,0) -- (5.2,0) node[right] {$m_1$};
	    \draw[axis] (0,-.2) -- (0,4.35) node[above] {$m_2$};
	    \draw[supportline] (2.3,.3) -- (5.15,3.15);
	    \draw[boundary,<-] (-.7,0) -- (M1);
	    \draw[boundary] (M1) -- (M2) -- (M3);
	    \draw[boundary,->] (M3) -- (4.8,4);
	    \node[dot] at (M1) {};
	    \node[dot] at (M2) {};
	    \node[dot] at (M3) {};
	    \node[below=1pt] at (M1) {$\fm_1=(m_{1,1},0)$};
	    \draw[normal] (2,.5) -- ++(-.36,.72)
	      node[left] {$(-1,-\beta_*)$};
	    \draw[normal] (3.5,1.5) -- ++(-.55,.55)
	      node[above left=-1pt] {$(-1,-\beta_{s+1})$};
	    \draw[normal] (.5,0) -- ++(0,.55) node[above] {$(0,1)$};
	    \draw[normal] (4.4,3) -- ++(-.6,.24)
	      node[left] {$(-1,-\beta_s)$};
	    \node at (1.3,3.55) {$\P_{\nu_1\dotsb\nu_s}$};
	    \node at (2.2,-.85) {(a)};
	  \end{scope}
	  \begin{scope}[xshift=12.0cm,x=1.72cm,y=1.72cm]
	    \fill[black!10] (0,0) -- (90:2.3) arc (90:158.2:2.3) -- cycle;
	    \fill[black!24] (0,0) -- (90:1.55) arc (90:116.57:1.55) -- cycle;
	    \draw[line width=.4pt,black!60] (-2.4,0) -- (.6,0);
	    \draw[normal] (0,0) -- (90:2.5) node[above] {$(0,1)$};
	    \draw[normal] (0,0) -- (116.57:2.5)
	      node[above left=-2pt] {$(-1,-\beta_*)$};
	    \draw[normal,line width=1.2pt] (0,0) -- (135:2.5)
	      node[above left=-2pt] {$(-1,-\beta_{s+1})$};
	    \draw[normal] (0,0) -- (158.2:2.5)
	      node[left] {$(-1,-\beta_s)$};
	    \node at (103:1.05) {$\fm_1^\vee$};
	    \node at (147:1.72) {$\P_{\nu_1\dotsb\nu_s}^\vee$};
	    \node at (-.9,-.534) {(b)};
	  \end{scope}
	\end{tikzpicture}
	\caption{The case \(m_{\ell,2}=0\). (a) Inward normals of the edges of \(\P_{\nu_1\dotsb\nu_s}\). The dashed line is the common supporting line of \(\P_{\nu_1\dotsb\nu_s}\) and \(\P_{\nu_1\dotsb\nu_s\nu_{s+1}}\) with inward normal \((-1,-\beta_{s+1})\). (b) The dual cones \(\fm_1^\vee\) and \(\P_{\nu_1\dotsb\nu_s}^\vee\).}
	\label{fig:horizontal_vertex}
\end{figure}

\subsection{The last cluster} \label{subsec:UB_final}

Let \(\fR[\nu_1\dotsb\nu_t]\) be a nontrivial maximal chain. We estimate the operator of the last cluster,
	\[
		T^\lambda_{\nu_1\dotsb\nu_t}f(x)
		=\int_\R\ee^{\ii\lambda P(x,y)}
			\psi_\infty(x,y)\Psi_{\nu_1\dotsb\nu_t}(x,y)f(y)\dy.
	\]
The last cluster is the singleton \(\cR_{\nu_1\dotsb\nu_t}=\set{\gamma_{\nu_t}}\). We use the adapted coordinates
	\[
		(x,Y)=(x,y-\gamma_{\nu_t}(x))
	\]
and abbreviate \(\beta_1=\beta_1(\gamma_{\nu_t})\), \(\beta_t=\beta_t(\gamma_{\nu_t})\), and \(\Psi=\Psi_{\nu_1\dotsb\nu_t}\). The Newton pair of \(T^\lambda_{\nu_1\dotsb\nu_t}\) is \((\P_{\nu_1\dotsb\nu_t},\bv_{\nu_1\dotsb\nu_t})\), where
	\[
		\P_{\nu_1\dotsb\nu_t}=\conv\paren[\big]{\Lambda_{\nu_1\dotsb\nu_t}+\cone\set{(-1,0),(-\beta_t,1)}},
		\qquad
		\bv_{\nu_1\dotsb\nu_t}=(1-\beta_1,2),
	\]
and \(\Lambda_{\nu_1\dotsb\nu_t}=\Lambda\paren[\big]{P_{xy}\circ\Phi_{\nu_1\dotsb\nu_t}^{-1}}\). For \(\lambda>0\), set
	\[
		\delta(\lambda)\defeq
		\begin{cases}
			\df(\P_{\nu_1\dotsb\nu_t},\bv_{\nu_1\dotsb\nu_t}),&\text{if }\lambda\ge1,\\
			\db(\P_{\nu_1\dotsb\nu_t},\bv_{\nu_1\dotsb\nu_t}),&\text{if }0<\lambda<1
		\end{cases}
	\]
with \(1/(\delta(\lambda)+1)\) read as \(0\) when \(\delta(\lambda)=+\infty\). We prove
	\[
		\norm{T^\lambda_{\nu_1\dotsb\nu_t}}_{\op}
		\lesssim\lambda^{-\frac1{2(\delta(\lambda)+1)}}.
	\]

\subsubsection{Operator decomposition}

By \eqref{eq:trunc_tube_cutoff} and \eqref{eq:trunc_piece_cutoff(c)}, the cutoff is
	\begin{equation} \label{eq:amplitude@final}
		\Psi(x,y)=\psi\paren[\Big]{
			\frac{y-[\gamma_{\nu_t}]_{\le t}(x)}
			{\epsilon_0x^{\beta_t}}}.
	\end{equation}
Since \(\cR_{\nu_1\dotsb\nu_t}\) is a singleton, this cutoff has no factors for subclusters. We follow \Cref{subsec:UB_intermediate} step by step, with \(t\), \(\gamma_{\nu_t}\), and \eqref{eq:amplitude@final} in place of \(s\), \([\gamma_{\nu_s}]_{\le s}\), and \eqref{eq:amplitude@intermediate}, and we record only the changes.

The decomposition in \(j_1\) gives
	\begin{equation} \label{eq:j1_reduction@final}
		\norm{T^\lambda_{\nu_1\dotsb\nu_t}}_{\op}
		\lesssim\sup_{j_1}\norm{T^\lambda_{j_1}}_{\op}
	\end{equation}
as in \eqref{eq:j1_reduction@intermediate}. We fix \(j_1<0\) with \(I_{j_1}=[2^{-j_1-1},2^{-j_1+1}]\subset[1/(4\epsilon),\infty)\) and decompose \(T^\lambda_{j_1}\) into the operators \(T^\lambda_{j_1,j_2}\) with the amplitude
	\[
		A_J(x,y)\defeq\psi_\infty(x,y)\Psi(x,y)
			\chi\paren[\Big]{\frac{x}{2^{-j_1}}}
			\chi\paren[\Big]{\frac{y-\gamma_{\nu_t}(x)}{2^{-j_2}}}.
	\]
On \(\supp A_J\), the support bound \eqref{eq:adapted_support_bound} with \(Y=y-\gamma_{\nu_t}(x)\) gives \(2^{-j_2-1}\le|y-\gamma_{\nu_t}(x)|\le2\epsilon_0|x|^{\beta_t}\), in place of \eqref{eq:sides@intermediate}. Hence, if \(A_J\neq0\), the choice \eqref{eq:epsilon_choice@trunc} of \(\epsilon_0\) gives
	\begin{equation} \label{eq:dyadic_index_cone@final}
		2^{-j_2}\le2^{-j_1\beta_t}\le2^{-j_1\beta_1},
	\end{equation}
and \(J\in\P_{\nu_1\dotsb\nu_t}^\vee\) as before. By \eqref{eq:derivative_condition}, the root \(\gamma_{\nu_t}\) itself has a derivative of constant sign and size \(\approx|x|^{\beta_1-1}\) on \(I_{j_1}\). Hence \Cref{prop:admissible_box} applies with \(g=\gamma_{\nu_t}\) and \(h=2^{-j_2}\). We decompose \(T^\lambda_{j_1,j_2}\) into the operators \(T^\lambda_{j_2,\mu}\), and \(T^\lambda_{j_1}\) into the operators \(T^\lambda_{j_1,\fm_\ell}\) by the vertices \(\fm_\ell\) of \(\P_{\nu_1\dotsb\nu_t}\), as in \eqref{eq:vertex_decomposition@intermediate}. We fix \(\ell\) and estimate \(T^\lambda_{j_1,\fm_\ell}\).

\subsubsection{Hessian and block estimates}

Let \((x,y)\) and \((x^{\prime},y)\) lie in the support of the amplitude of \(T^\lambda_{j_1}\), and let \(z\) lie between \(x\) and \(x^{\prime}\). As in \Cref{subsec:UB_intermediate}, the curves \(y=[\gamma_{\nu_t}]_{\le t}(x)\pm\epsilon_0x^{\beta_t}\) are monotone on \(I_{j_1}\). Both endpoints lie between the two curves, so the point \((z,y)\) lies in the support of \(\Psi\) in \eqref{eq:amplitude@final}. Hence \Cref{lemma:normal_crossing_pieces}\,\ref{item:NC2} gives
	\begin{equation} \label{eq:hessian_scale@final}
		\abs[\big]{P_{xy}(z,y)}
		\approx\sum_{\fm\in\Lambda_{\nu_1\dotsb\nu_t}}
			|a_\fm||z|^{m_1}|Y|^{m_2},
		\quad\text{where }Y=y-\gamma_{\nu_t}(z).
	\end{equation}
Although \(\Lambda_{\nu_1\dotsb\nu_t}\) may be infinite, only finitely many exponents \(m_2\) occur. By absolute convergence,
	\begin{equation} \label{eq:rightmost_bound}
		\sum_{\fm\in\Lambda_{\nu_1\dotsb\nu_t}}
			|a_\fm||z|^{m_1}|Y|^{m_2}
		\approx\sum_{\fm}|z|^{m_1}|Y|^{m_2}
		\quad\text{for }z\ge1/\epsilon\text{ and }Y\in\R,
	\end{equation}
where \(\fm\) in the second sum runs over the rightmost points of \(\Lambda_{\nu_1\dotsb\nu_t}\), one for each \(m_2\).

For the individual blocks, we again split the dyadic cutoff according to the sign of \(Y\). On the part with \(\chi_+\), monotonicity of \(\gamma_{\nu_t}\) gives
	\[
		2^{-j_2-1}\le y-\gamma_{\nu_t}(z)\le 2^{-j_2+1}
	\]
whenever both endpoints lie in the support of the same block. Since \(|z|\approx2^{-j_1}\) and \(|Y|\approx2^{-j_2}\), \eqref{eq:hessian_scale@final} and \eqref{eq:rightmost_bound} give
	\[
		\abs[\big]{P_{xy}(z,y)}
		\approx\max_{\fm\in\Lambda_{\nu_1\dotsb\nu_t}}2^{-J\cdot\fm}
		=2^{-J\cdot\fm_\ell},
	\]
where the equality follows from \(J\in\fm_\ell^\vee\). The size estimate, the oscillatory estimate, and the balancing then hold as in \Cref{subsec:UB_intermediate}, with \eqref{eq:hessian_scale@final} and \eqref{eq:dyadic_index_cone@final} in place of \eqref{eq:hessian_scale@intermediate} and \eqref{eq:dyadic_index_cone@intermediate}. The bound for the \(y\)-derivatives of \(A_J\) is also simpler, since \(A_J\) has no subcluster factors. On \(\supp A_J\), \eqref{eq:dyadic_index_cone@final} gives \(2^{-j_2}\le2^{-j_1\beta_t}\approx|x|^{\beta_t}\) and \(2^{-j_2}\le2^{-j_1\beta_1}\approx|y|\). Hence \eqref{eq:amplitude@final} and \(|\partial_y^b\psi_\infty|\lesssim|y|^{-b}\) give \(|\partial_y^bA_J|\lesssim(2^{-j_2})^{-b}\). As in \eqref{eq:block@intermediate} and \eqref{eq:balanced@intermediate}, we obtain
	\[
		\norm{T^\lambda_{j_2,\mu}}_{\op}
		\lesssim\min\set[\big]{2^{-J\cdot\bv_{\nu_1\dotsb\nu_t}/2},
			(\lambda2^{-J\cdot\fm_\ell})^{-1/2}}
		\le\lambda^{-\frac1{2(\delta(\lambda)+1)}}.
	\]

\subsubsection{Summation}

We add the bounds for the two signs of \(Y\) before summing the blocks. The estimate \eqref{eq:box_block@intermediate} and the summation in the case \(m_{\ell,2}\ge1\) apply as in \Cref{subsec:UB_intermediate}. It remains to treat the case \(m_{\ell,2}=0\), where \(\fm_\ell=\fm_1=(m_{1,1},0)\). Let \((-1,-\beta_*)\) be the inward normal of the nonhorizontal edge of \(\P_{\nu_1\dotsb\nu_t}\) incident to \(\fm_1\). Since \(\fm_1^\vee=\cone\set{(0,1),(-1,-\beta_*)}\subset\P_{\nu_1\dotsb\nu_t}^\vee=\cone\set{(0,1),(-1,-\beta_t)}\), we have \(\beta_*\le\beta_t\le\beta_1\); compare \Cref{fig:horizontal_vertex}\,(b). As in \Cref{subsec:UB_intermediate}, we set \(\widetilde J\defeq(\tilde j_1,\tilde j_2)=(j_1,\lceil j_1\beta_*\rceil)\in\fm_1^\vee\) and may take the amplitude of \(T^\lambda_{j_1,\fm_1}\) to be
	\[
		\widetilde A(x,y)
		\defeq\psi_\infty(x,y)\Psi(x,y)
			\chi\paren[\Big]{\frac{x}{2^{-j_1}}}
			\psi\paren[\Big]{\frac{y-\gamma_{\nu_t}(x)}{2^{-\tilde j_2+1}}}.
	\]
The Hessian bounds on horizontal segments follow as in the case \(m_{\ell,2}=0\) of \Cref{subsec:UB_intermediate}, with \eqref{eq:hessian_scale@final} and \(\gamma_{\nu_t}\) in place of \eqref{eq:hessian_scale@intermediate} and \([\gamma_{\nu_s}]_{\le s}\). The cutoff \(\Psi\) in \eqref{eq:amplitude@final} has no subcluster factors, so \(2^{-\tilde j_2}\le2^{-j_1\beta_*}\le2^{-j_1\beta_t}\le2^{-j_1\beta_1}\) gives \(|\partial_y^b\widetilde A|\lesssim(2^{-\tilde j_2})^{-b}\) for \(b=1,2\). We split \(\widetilde A\) by \Cref{prop:admissible_box} with \(g=\gamma_{\nu_t}\) and \(h=2^{-\tilde j_2}\), apply \Cref{lemma:size_est,lemma:osc_est} as in \Cref{subsec:UB_intermediate}, and obtain \(\norm{T^\lambda_{j_1,\fm_1}}_{\op}\lesssim\lambda^{-\frac1{2(\delta(\lambda)+1)}}\).

We sum over \(\ell\) and use \eqref{eq:j1_reduction@final} to obtain
	\begin{equation} \label{eq:UB_final}
		\norm{T^\lambda_{\nu_1\dotsb\nu_t}}_{\op}
		\lesssim\lambda^{-\frac1{2(\delta(\lambda)+1)}}.
	\end{equation}

\subsection{Conclusion} \label{subsec:UB_conclusion}

Every cluster \(\cR_{\nu_1\dotsb\nu_t}\) with \(t\ge1\) belongs to a maximal chain. Hence \eqref{eq:UB_root}, \eqref{eq:UB_intermediate}, and \eqref{eq:UB_final} bound every term of \eqref{eq:resolution_decomposition} for either choice of \(B\) in \eqref{eq:model_B}.

We now return to the original polynomial \(P\). For each \((x_i,y_i)\in\cB\setminus\R^2\), we apply the preceding bounds after the changes of variables in \Cref{subsubsec:reduction}. The resulting Newton pairs belong to \(\fN(P)\) by \Cref{prop:newton_family}. We combine these estimates with \eqref{eq:finite_point_upper_bound} in the decomposition \eqref{eq:T_localized_decomposition}. Using the definitions \eqref{eq:global_newton_distances} of \(\df(P)\) and \(\db(P)\), we obtain
	\[
		\norm{\cT^\lambda}_{\op}
		\lesssim
		\begin{cases}
			\lambda^{-\frac1{2(\df(P)+1)}},&\text{if }\lambda\ge1,\\[1ex]
			\lambda^{-\frac1{2(\db(P)+1)}},&\text{if }0<\lambda<1.
		\end{cases}
	\]
This estimate proves the upper bound in \Cref{thm:main}\,(A).


\section{Lower bounds and unboundedness} \label{sec:lower_bounds}

In this section, we prove the lower bound in \Cref{thm:main}\,(A) and the unboundedness in \Cref{thm:main}\,(B). In both proofs, we test \(\cT^\lambda\) in \eqref{eq:T_glo} on boxes adapted to a direction in the dual cone of a Newton pair.

\subsection{Testing boxes} \label{subsec:testing_boxes}

We first bound the operator norm from below by testing on a single box, and then construct the boxes from a supporting line of a Newton polygon.

\Lemma{Knapp-type box test}{\label{lemma:box_test}
Let \(\cT^\lambda\) be the operator in \eqref{eq:T_glo}, let \(\lambda>0\), and let
	\[
		Q=\set{(x,y):|x-\bar x|\le\Delta x,\ |y-\bar y|\le\Delta y}\subset\R^2.
	\]
If \(\lambda|Q|\sup_Q|P_{xy}|\le1\), then
	\[
		\sup_{0\neq f\in\cS(\R)}
		\frac{\norm{\cT^\lambda f}_2}{\norm{f}_2}
		\ge\frac{|Q|^{1/2}}4.
	\]
}
\pf{
For \((x,y)\in Q\), we write \(\Theta(x,y)\defeq P(x,y)-P(\bar x,y)-P(x,\bar y)+P(\bar x,\bar y)\). By the fundamental theorem of calculus,
	\[
		\lambda|\Theta(x,y)|
		=\lambda\abs[\bigg]{\int_{\bar x}^x\int_{\bar y}^yP_{xy}(u,w)\d w\d u}
		\le\lambda\Delta x\Delta y\sup_Q|P_{xy}|
		\le\frac14,
	\]
and hence \(\Re(\ee^{\ii\lambda\Theta})\ge1/2\) on \(Q\). Let
	\[
		f(y)\defeq\ee^{-\ii\lambda P(\bar x,y)}\psi\paren[\Big]{\frac{y-\bar y}{\Delta y}}
		\quad\text{and}\quad
		g(x)\defeq\ee^{\ii\lambda(P(x,\bar y)-P(\bar x,\bar y))}\psi\paren[\Big]{\frac{x-\bar x}{\Delta x}},
	\]
so that \(g(x)f(y)\) is supported in \(Q\). Since \(\Re(\ee^{\ii\lambda\Theta})\ge1/2\) on \(Q\) and \(\psi^2\le\psi\),
	\[
		|\inn{\cT^\lambda f,g}|
		\ge\Re\inn{\cT^\lambda f,g}
		\ge\frac12\iint\psi\paren[\Big]{\frac{y-\bar y}{\Delta y}}\psi\paren[\Big]{\frac{x-\bar x}{\Delta x}}\dy\dx
		\ge\frac12\norm{f}_2^2\norm{g}_2^2.
	\]
Moreover, \(\norm{f}_2\norm{g}_2\ge(\Delta x\Delta y)^{1/2}=|Q|^{1/2}/2\). Therefore
	\[
		\frac{\norm{\cT^\lambda f}_2}{\norm{f}_2}
		\ge\frac{|\inn{\cT^\lambda f,g}|}{\norm{f}_2\norm{g}_2}
		\ge\frac{|Q|^{1/2}}{4}.
		\qedhere
	\]
}

\Lemma{Testing boxes}{\label{lemma:testing_boxes}
Let \(P\in\R[x,y]\) satisfy \(P_{xy}\not\equiv0\), and let \((\P,\bv)\) be one of the following Newton pairs of \(P\) at \((\infty,0)\) or \((\infty,\infty)\):
\begin{enumerate}[label=\rm(\arabic*)]
	\item \label{item:testing_first}
		the Newton pair \((\P_0,\bv_0)\) of the cluster \(\cR_0\);
	\item \label{item:testing_later}
		the Newton pair \((\P_{\nu_1\dotsb\nu_t},\bv_{\nu_1\dotsb\nu_t})\) of a cluster \(\cR_{\nu_1\dotsb\nu_t}\) with \(t\ge1\).
\end{enumerate}
Let \(\plane{\fq}{r}\) be a supporting line of \(\P\) with inward normal \(\fq\). For every sufficiently small \(\eta>0\) and every \(\alpha\ge0\), there is an axis-parallel box \(Q_\alpha\subset\R^2\) such that
	\begin{equation} \label{eq:testing_box_scales}
		|Q_\alpha|\approx\eta^22^{-\alpha(\fq\cdot\bv)}
		\quad\text{and}\quad
		\sup_{Q_\alpha}\abs[\big]{P_{xy}}
		\lesssim2^{-\alpha r}.
	\end{equation}
The implicit constants are independent of \(\alpha\) and \(\eta\).
}
\pf{
Write \(\fq=(q_1,q_2)\), and recall from \Cref{subsec:dual_faces} that
	\[
		\P_0=\conv\paren[\big]{\Lambda_0+\cone B}
		\quad\text{and}\quad
		\P_{\nu_1\dotsb\nu_t}
		=\conv\paren[\big]{\Lambda_{\nu_1\dotsb\nu_t}+\cone B_{\nu_1\dotsb\nu_t}},
	\]
where \(\Lambda_0\) and \(\Lambda_{\nu_1\dotsb\nu_t}\) are the Taylor supports of \(P_{xy}\) and \(P_{xy}\circ\Phi_{\nu_1\dotsb\nu_t}^{-1}\).

For \ref{item:testing_first}, set \(x_\alpha=2^{-\alpha q_1}\) and \(y_\alpha=2^{-\alpha q_2}\), and define
	\[
		Q_\alpha\defeq
		\set[\big]{(x,y):|x-x_\alpha|\le\eta x_\alpha,\ |y-y_\alpha|\le\eta y_\alpha}.
	\]
Since \(\bv_0=(1,1)\), we have \(|Q_\alpha|=4\eta^2x_\alpha y_\alpha=4\eta^22^{-\alpha(\fq\cdot\bv_0)}\). Moreover, the Hessian \(P_{xy}\) is a polynomial whose Taylor support \(\Lambda_0\) lies in \(\P_0\), so \(\fq\cdot\fm\ge r\) for every \(\fm\in\Lambda_0\). Since \(|x|\approx x_\alpha\) and \(|y|\approx y_\alpha\) on \(Q_\alpha\), each term \(a_\fm x^{m_1}y^{m_2}\) of the Hessian is \(O(2^{-\alpha(\fq\cdot\fm)})\) on \(Q_\alpha\), which gives \eqref{eq:testing_box_scales}.

For \ref{item:testing_later}, we use the adapted coordinates \((x,Y)=\Phi_{\nu_1\dotsb\nu_t}(x,y)\) defined in \eqref{eq:adapted_coordinate}. Write \(\beta_1=\beta_1(\gamma_{\nu_t})\) and \(\beta_t=\beta_t(\gamma_{\nu_t})\). Let \(\epsilon>0\) be so small that the conclusions of \Cref{sec:resolutions} hold and that \eqref{eq:derivative_condition} holds with \(\epsilon\) in place of \(\epsilon_i\), and let \(x_0=2/\epsilon\). Set
	\[
		x_\alpha=x_02^{-\alpha q_1},
		\qquad
		Y_\alpha=x_0^{\beta_t}2^{-\alpha q_2},
		\qquad
		\Delta x_\alpha=\eta x_\alpha^{1-\beta_1}Y_\alpha,
		\qquad
		\Delta y_\alpha=\eta Y_\alpha,
	\]
and \((x_\alpha,y_\alpha)=\Phi_{\nu_1\dotsb\nu_t}^{-1}(x_\alpha,Y_\alpha)\). We then define
	\[
		Q_\alpha\defeq
		\set[\big]{(x,y):|x-x_\alpha|\le\Delta x_\alpha,\ |y-y_\alpha|\le\Delta y_\alpha}.
	\]
Since \(\bv_{\nu_1\dotsb\nu_t}=(1-\beta_1,2)\), we have \(|Q_\alpha|=4\Delta x_\alpha\Delta y_\alpha\approx\eta^22^{-\alpha(\fq\cdot\bv_{\nu_1\dotsb\nu_t})}\).

Moreover, by \eqref{eq:dual_cones}, we have \(\fq\cdot\fb\ge0\) for both \(\fb\in B_{\nu_1\dotsb\nu_t}=\set{(-1,0),(-\beta_t,1)}\). Hence \(q_1\le0\), so \(x_\alpha\ge x_0\), and
	\[
		x_\alpha^{-\beta_t}Y_\alpha
		=2^{-\alpha(q_2-\beta_tq_1)}\le1.
	\]
Thus \(Y_\alpha\le x_\alpha^{\beta_t}\le x_\alpha^{\beta_1}\), so \(\Delta x_\alpha\le\eta x_\alpha\). Hence \(|x|\approx x_\alpha\) on \(Q_\alpha\) for \(\eta\le1/2\), and \(Q_\alpha\) lies in \(\set{x\ge x_0/2}=\set{x\ge1/\epsilon}\). The mean value theorem and \eqref{eq:derivative_condition} then give
	\[
		|Y-Y_\alpha|
		\lesssim\Delta y_\alpha+x_\alpha^{\beta_1-1}\Delta x_\alpha
		\lesssim\eta Y_\alpha
		\quad\text{on }Q_\alpha,
	\]
so \(|Y|\approx Y_\alpha\) on \(Q_\alpha\) for sufficiently small \(\eta\). By \eqref{eq:adapted_expansion} and \eqref{eq:rightmost_bound}, it suffices to bound the monomials \(|x|^{m_1}|Y|^{m_2}\), where \(\fm\) runs over the rightmost points of \(\Lambda_{\nu_1\dotsb\nu_t}\). Since each such \(\fm\) belongs to \(\P_{\nu_1\dotsb\nu_t}\), we have \(\fq\cdot\fm\ge r\). Hence
	\[
		|x|^{m_1}|Y|^{m_2}
		\approx x_\alpha^{m_1}Y_\alpha^{m_2}
		\approx2^{-\alpha(\fq\cdot\fm)}
		\le2^{-\alpha r}
		\quad\text{on }Q_\alpha,
	\]
which gives the Hessian bound in \eqref{eq:testing_box_scales}.
}

\subsection{Lower bounds} \label{subsec:lower_bounds}

Assume that \(\fN(P)\) is balanced, and fix \(\lambda>0\). Set
	\[
		\delta(\lambda)\defeq
		\begin{cases}
			\df(P),&\text{if }\lambda\ge1,\\
			\db(P),&\text{if }0<\lambda<1.
		\end{cases}
	\]
Since \(\fN(P)\) is finite, we may choose a Newton pair \((\P,\bv)\) attaining the corresponding extremum in \eqref{eq:global_newton_distances}. We choose such a pair at a finite point whenever possible. The four polynomials in \Cref{def:newton_family} give the same operator norm, so we may assume that the chosen pair arises from \(P(x,y)\). Composing \(P\) with \(\tau_{(x_i,y_i)}\) for the point \((x_i,y_i)\) of the chosen pair, which preserves the operator norm, we may further assume that the pair occurs at \((0,0)\), \((\infty,0)\), or \((\infty,\infty)\).

Suppose first that the chosen pair occurs at \((0,0)\). Since \(\db(\P,\bv)=+\infty\) by \eqref{eq:local_newton_distance} and \(\db(P)<\infty\) by \Cref{rmk:distances_finite}, we have \(\lambda\ge1\) and \(\delta(\lambda)=\delta_\loc(0,0)\). For sufficiently small \(\epsilon>0\), let \(\cT^\lambda_\loc\) be the operator \eqref{eq:T_loc} with phase \(P\) and cutoff \(\chi(x,y)=\psi(x/\epsilon)\psi(y/\epsilon)\). Since \(0\le\psi\le1\) and \(\chi(0,0)=1\), the product form of \(\chi\) and the sharpness in \Cref{thm:PS@intro} give
	\begin{equation} \label{eq:finite_point_lower_bound}
		\norm{\cT^\lambda}_{\op}\ge\norm{\cT^\lambda_\loc}_{\op}
		\gtrsim\lambda^{-\frac1{2(\delta(\lambda)+1)}}.
	\end{equation}

Suppose next that the chosen pair occurs at \((\infty,0)\) or \((\infty,\infty)\). By \Cref{lemma:box_test}, it suffices to construct a box \(Q\) such that
	\[
		|Q|\approx\lambda^{-\frac1{\delta(\lambda)+1}}
		\quad\text{and}\quad
		\lambda|Q|\sup_Q\abs[\big]{P_{xy}}\le1.
	\]
In view of \Cref{lemma:testing_boxes}, we seek a supporting line \(\plane{\fq}{r}\) of \(\P\) with inward normal \(\fq\) and a scale \(\alpha\ge0\) such that
	\begin{equation} \label{eq:alpha_choice}
		r=\delta(\lambda)(\fq\cdot\bv)
		\quad\text{and}\quad
		2^{-\alpha(\fq\cdot\bv)}=\lambda^{-\frac1{\delta(\lambda)+1}}.
	\end{equation}

Writing \(\P=\bigcap_{\mu=1}^M\uplane{\fq_\mu}{r_\mu}\) as in \eqref{eq:polygon_half_planes}, we have by \Cref{def:distance}
	\[
		\bracket[\big]{\df(\P,\bv),\db(\P,\bv)}
		=\bigcap_{\mu=1}^M
			\set{\sigma\ge0:\sigma(\fq_\mu\cdot\bv)\ge r_\mu}.
	\]
For \(\lambda\ge1\), our choice of the pair gives \(\delta(\lambda)=\df(\P,\bv)>\delta_\loc(a,b)\ge0\) for every finite point \((a,b)\). For \(0<\lambda<1\), we have \(\delta(\lambda)=\db(\P,\bv)<\infty\) by \Cref{rmk:distances_finite}. Thus one of the defining inequalities holds with equality at \(\sigma=\delta(\lambda)\), with \(\fq_\mu\cdot\bv>0\) in the first case and \(\fq_\mu\cdot\bv<0\) in the second. Taking \((\fq,r)=(\fq_\mu,r_\mu)\), we obtain a supporting line through \(\delta(\lambda)\bv\) and may choose \(\alpha\ge0\) satisfying \eqref{eq:alpha_choice}.

Fix \(\eta>0\) sufficiently small, independently of \(\lambda\), and take \(Q_\alpha\) as in \Cref{lemma:testing_boxes}. By \eqref{eq:testing_box_scales} and \eqref{eq:alpha_choice},
	\[
		\lambda|Q_\alpha|\sup_{Q_\alpha}\abs[\big]{P_{xy}}
		\lesssim\eta^2\lambda
			2^{-\alpha(\delta(\lambda)+1)(\fq\cdot\bv)}
		=\eta^2.
	\]
Hence \Cref{lemma:box_test} gives
	\[
		\norm{\cT^\lambda}_{\op}
		\ge\frac{|Q_\alpha|^{1/2}}4
		\gtrsim\lambda^{-\frac1{2(\delta(\lambda)+1)}}.
	\]
Together with \eqref{eq:finite_point_lower_bound} and the upper bound in \Cref{subsec:UB_conclusion}, this lower bound proves \Cref{thm:main}\,(A).

\subsection{Unboundedness} \label{subsec:unboundedness}

We prove \Cref{thm:main}\,(B) with the following separation lemma; see also \cite[Lemma~5.1]{KK}.

\Lemma{Separation for unbalanced pairs}{\label{lemma:separation}
Let \(\P\subset\R\times\R_{\ge0}\) be a polygon, and let \(\bv\in\R\times\R_{>0}\). If \(\P\cap\cone(\bv)=\emptyset\), then there exists \(\fq\in\P^\vee\) such that
	\[
		\fq\cdot\bv=0
		\quad\text{and}\quad
		\min_{\fp\in\P}\fq\cdot\fp>0.
	\]
}
\pf{
Since \(\P\subset\R\times\R_{\ge0}\) and \(\bv\in\R\times\R_{>0}\), the hypothesis \(\P\cap\cone(\bv)=\emptyset\) gives \(\P\cap\R\bv=\emptyset\). By convexity, \(\P\) lies in one of the two open half-planes bounded by \(\R\bv\). Let \(\fq\) be a normal to \(\R\bv\) pointing into that half-plane, so that \(\fq\cdot\fp>0\) for every \(\fp\in\P\). Since \(\P\) is a finite intersection of closed half-planes by \eqref{eq:polygon_half_planes}, the linear functional \(\fp\mapsto\fq\cdot\fp\), being bounded below on \(\P\), attains a minimum on \(\P\). Thus the minimum is positive and \(\fq\in\P^\vee\).
}

Fix \(\lambda>0\), and assume that \(\fN(P)\) is unbalanced. Since every Newton pair at a finite point is balanced by \eqref{eq:local_newton_distance}, some Newton pair at infinity is unbalanced. The four polynomials in \Cref{def:newton_family} give the same supremum in \Cref{thm:main}\,(B), so we may assume that an unbalanced Newton pair arises from \(P(x,y)\) at a point \((x_i,y_i)\in\set{\infty}\times\R^*\). Composing \(P\) with \(\tau_{(x_i,y_i)}\), which preserves the supremum, we may further assume that this point is \((\infty,0)\) or \((\infty,\infty)\).

Choose a descending chain containing a cluster with an unbalanced Newton pair, and let \((\P,\bv)\) be the first unbalanced Newton pair along the chain. By \Cref{lemma:box_test}, it suffices to construct boxes \(Q_\alpha\) such that
	\[
		|Q_\alpha|\toinf,
		\quad\text{while}\quad
		\lambda|Q_\alpha|\sup_{Q_\alpha}\abs[\big]{P_{xy}}\to0
		\quad\text{as }\alpha\toinf.
	\]

By \Cref{rmk:distances_finite}, the Newton pair of \(\cR_0\) at \((\infty,\infty)\) is balanced. Thus \((\P,\bv)\) is either the Newton pair of \(\cR_0\) at \((\infty,0)\) or the Newton pair of a cluster \(\cR_{\nu_1\dotsb\nu_t}\) with \(t\ge1\). The Taylor supports of \(P_{xy}\) and \(P_{xy}\circ\Phi_{\nu_1\dotsb\nu_t}^{-1}\) lie in \(\R\times\R_{\ge0}\), since both functions are polynomials in the second coordinate. By \eqref{eq:B_i} and \eqref{eq:resolution_regions}, the same holds for the generators of the corresponding cones. Hence \(\P\subset\R\times\R_{\ge0}\), and \(\bv\in\R\times\R_{>0}\) by \Cref{def:newton_family}. By \Cref{lemma:separation}, there exists \(\fq\in\P^\vee\) such that
	\[
		\fq\cdot\bv=0
		\quad\text{and}\quad
		\min_{\fp\in\P}\fq\cdot\fp>0.
	\]
Since \(\fq\cdot\bv=0\), the boxes of \Cref{lemma:testing_boxes} for \(\fq\) have area \(|Q_\alpha|\approx\eta^2\) by \eqref{eq:testing_box_scales}. To obtain boxes of growing area, we show that \(\fq\) lies in the interior of \(\P^\vee\) and then perturb \(\fq\) in the direction \(-\bv\).

If \((\P,\bv)\) is the Newton pair of \(\cR_0\), then \(\P^\vee=\cone\set{(-1,0),(0,1)}\) and \(\bv=(1,1)\). Hence \(\fq\) is a positive multiple of \((-1,1)\) and lies in the interior of \(\P^\vee\).

Otherwise, let \(\cR_{\nu_1\dotsb\nu_t}\) be the corresponding cluster, and set \(\fq_t=(-1,-\beta_t(\gamma_{\nu_t}))\). Since the preceding Newton pair in the chain is balanced, \Cref{cor:balanced_inheritance} gives \(\fq_t\cdot\bv\neq0\). Thus \(\bv\) is orthogonal to neither generator of \(\P^\vee=\cone\set{(0,1),\fq_t}\) in \eqref{eq:dual_cones}. Since \(\fq\cdot\bv=0\), the vector \(\fq\) lies in the interior of \(\P^\vee\).

Let \(\fm_1,\dotsc,\fm_n\) be the vertices of \(\P\). By \eqref{eq:supporting_value},
	\[
		\min_{\fp\in\P}\fq^{\prime}\cdot\fp
		=\min_{1\le k\le n}\fq^{\prime}\cdot\fm_k
		\quad\text{for }\fq^{\prime}\in\P^\vee,
	\]
so the map \(\fq^{\prime}\mapsto\min_{\fp\in\P}\fq^{\prime}\cdot\fp\) is continuous on \(\P^\vee\). Since \(\fq\) lies in the interior of \(\P^\vee\) and \(\min_{\fp\in\P}\fq\cdot\fp>0=-\fq\cdot\bv\), we may choose \(\rho>0\) so small that \(\tilde\fq\defeq\fq-\rho\bv\) belongs to \(\P^\vee\) and satisfies
	\begin{equation} \label{eq:divergent_direction}
		\tilde r\defeq\min_{\fp\in\P}\tilde\fq\cdot\fp
		>-\tilde\fq\cdot\bv=\rho|\bv|^2>0.
	\end{equation}

Fix \(\eta>0\) sufficiently small, and let \(Q_\alpha\) be the boxes of \Cref{lemma:testing_boxes} for the supporting line \(\plane{\tilde\fq}{\tilde r}\). By \eqref{eq:testing_box_scales} and \eqref{eq:divergent_direction},
	\[
		|Q_\alpha|\approx\eta^22^{\alpha\rho|\bv|^2}\toinf,
		\quad\text{while}\quad
		\lambda|Q_\alpha|\sup_{Q_\alpha}\abs[\big]{P_{xy}}
		\lesssim\lambda\eta^22^{-\alpha(\tilde r-\rho|\bv|^2)}
		\to0
		\quad\text{as }\alpha\toinf.
	\]
Thus, for all sufficiently large \(\alpha\), \Cref{lemma:box_test} gives
	\[
		\sup_{0\neq f\in\cS(\R)}\frac{\norm{\cT^\lambda f}_2}{\norm{f}_2}
		\ge\frac{|Q_\alpha|^{1/2}}{4}.
	\]
Letting \(\alpha\toinf\) proves \Cref{thm:main}\,(B).


\appendix

\section{Construction of the localization cutoffs} \label{app:partition}

We construct the partition of unity used in \eqref{eq:T_localized_decomposition} from the finite cover \eqref{eq:finite_localization}. Write \(\cB=\set{(x_1,y_1),\dotsc,(x_K,y_K)}\). For \(1\le i\le K\), define
	\begin{equation} \label{eq:local_cutoff}
		\phi_i(x,y)\defeq
		\begin{cases}
			\psi\paren[\Big]{\dfrac{x-x_i}{\epsilon_i/8}}
			\psi\paren[\Big]{\dfrac{y-y_i}{\epsilon_i/8}},
				&\text{if }(x_i,y_i)\in\R^2,\\[1.5ex]
			\paren[\Big]{1-\psi\paren[\Big]{\dfrac{\epsilon_ix}{16}}}
			\psi\paren[\Big]{\dfrac{y-y_i}{\epsilon_i/8}},
				&\text{if }(x_i,y_i)\in\set{\infty}\times\R,\\[1.5ex]
			\psi\paren[\Big]{\dfrac{x-x_i}{\epsilon_i/8}}
			\paren[\Big]{1-\psi\paren[\Big]{\dfrac{\epsilon_iy}{16}}},
				&\text{if }(x_i,y_i)\in\R\times\set{\infty},\\[1.5ex]
			\paren[\Big]{1-\psi\paren[\Big]{\dfrac{\epsilon_ix}{16}}}
			\paren[\Big]{1-\psi\paren[\Big]{\dfrac{\epsilon_iy}{16}}},
				&\text{if }(x_i,y_i)=(\infty,\infty),
		\end{cases}
	\end{equation}
and set
	\[
		\psi_{N((x_i,y_i),\epsilon_i)}
		\defeq\phi_i\prod_{j<i}(1-\phi_j).
	\]
These cutoffs are nonnegative, and \(\psi_{N((x_i,y_i),\epsilon_i)}\) is supported in \(N((x_i,y_i),\epsilon_i)\). Since \(\phi_i=1\) on \(N((x_i,y_i),\epsilon_i/16)\), the cover \eqref{eq:finite_localization} gives
	\[
		\sum_{(x_i,y_i)\in\cB}
			\psi_{N((x_i,y_i),\epsilon_i)}
		=1.
	\]
By \eqref{eq:local_cutoff}, each \(\phi_j\) has bounded derivatives, the \(x\)-derivatives of \(\phi_j\) vanish for large \(|x|\), and the \(y\)-derivatives of \(\phi_j\) vanish for large \(|y|\). Hence each \(\psi_{N((x_i,y_i),\epsilon_i)}\) has the same properties.

\section{Computations for the introductory example} \label{app:example}

We verify the assertions about the Newton pairs in \Cref{ex:intro}. Let \(P\) be the phase in \Cref{ex:intro}, with Hessian
	\[
		P_{xy}(x,y)=xy\paren[\big]{(xy^2-1)^3-xy^3}.
	\]

\paragraph{Balancedness up to the first shear.}
Every Newton pair \((\P_\loc,\bv_\loc)\) at a finite point is balanced by \eqref{eq:local_newton_distance}. At \((\infty,0)\), the Taylor support of the Hessian of each polynomial in \eqref{eq:four_polynomials} contains \((1,1)\in\cone(\bv_0)\). After translation at \((\infty,b)\) with \(b\in\R\setminus\set{0}\), the Taylor support contains \((4,0)\) for \(P(x,y)\) and \(P(-x,y)\), and \((7,0)\) for \(P(y,x)\) and \(P(y,-x)\). Since \((0,1)\in B_i\) by \eqref{eq:B_i}, the polygon \(\P_0\) contains \((4,4)\) or \((7,7)\), respectively. At \((\infty,\infty)\), the Newton pair \((\P_0,\bv_0)\) is balanced by \Cref{rmk:distances_finite}. Hence every Newton pair \((\P_0,\bv_0)\) is balanced.

The nonzero roots of \(P_{xy}(-x,y)\) have leading terms \(\pm\ii x^{-1/2}\), so no nontrivial chain occurs for \(P(-x,y)\). For \(P(y,x)\) and \(P(y,-x)\), the nonzero roots satisfy
	\[
		(w-1)^3=\pm xw,
		\quad\text{where }w=x^2y.
	\]
As \(x\toinf\), we have \(|w|\approx|x|^{1/2}\) if \(|w|\toinf\), and \(|w|\approx|x|^{-1}\) otherwise. Thus the leading exponents of the roots in \(y\) are \(-3/2\) and \(-3\). For either exponent \(\beta_1\), the vector \(\bv_{\nu_1}=(1-\beta_1,2)\) lies in the interior of \(\cone B_{\nu_1}=\cone\set{(-1,0),(-\beta_1,1)}\). Since \(\P_{\nu_1}\) contains a translate of \(\cone B_{\nu_1}\), the ray \(\cone(\bv_{\nu_1})\) meets \(\P_{\nu_1}\). Hence every Newton pair \((\P_{\nu_1},\bv_{\nu_1})\) for these two polynomials is balanced.

For \(P(x,y)\), the factorization
	\begin{equation} \label{eq:factorization@app}
		P_{xy}(x,y)
		=xy\prod_{\omega^3=1}\paren[\big]{xy^2-\omega x^{1/3}y-1}
	\end{equation}
gives the nonzero roots
	\[
		\gamma_{\omega,\pm}(x)
		=\frac{\omega x^{1/3}\pm\sqrt{\omega^2x^{2/3}+4x}}{2x}
		=\pm x^{-1/2}+\frac{\omega}{2}x^{-2/3}+O(x^{-5/6}).
	\]
Thus \(\gamma_1=\gamma_{1,+}\) and \(\gamma_2=x^{-1/2}\) in \Cref{ex:intro}. The only first terms are \(\pm x^{-1/2}\), and \(P_{xy}(x,\allowbreak\pm x^{-1/2})=-1\), so both Newton polygons after the first shear contain the origin.

\paragraph{Unbalancedness after the second shear.}
Since \(\cR_{11}=\set{\gamma_1}\), the adapted coordinate is \(Y=y-\gamma_1(x)\) by \eqref{eq:adapted_coordinate}. Since \(x\gamma_1^2-x^{1/3}\gamma_1-1=0\), substituting \(y=Y+\gamma_1(x)\) into \eqref{eq:factorization@app} gives
	\[
		P_{xy}(x,Y+\gamma_1)
		=x(Y+\gamma_1)\prod_{\omega^3=1}
			\paren[\big]{xY^2+(2x\gamma_1-\omega x^{1/3})Y
				+(1-\omega)x^{1/3}\gamma_1}.
	\]
As in the proof of \Cref{lemma:rigidity}, the terms of largest order in \(x\) on the scale \(|Y|\approx|x|^{-2/3}\) give the quasi-homogeneous polynomial
	\[
		x^{1/2}\prod_{\omega^3=1}
			\paren[\big]{2x^{1/2}Y+(1-\omega)x^{-1/6}}
		=6x^{2/3}Y+12x^{4/3}Y^2+8x^2Y^3.
	\]
Thus every exponent \((m_1,m_2)\) of \(P_{xy}(x,Y+\gamma_1)\) satisfies \(m_1-\tfrac23m_2\le0\), and \((\tfrac23,1)\) is an exponent. Since \(Y\) divides \(P_{xy}(x,Y+\gamma_1)\), every exponent also satisfies \(m_2\ge1\). Hence
	\[
		\P_{11}=\paren[\big]{\tfrac23,1}+\cone B_{11},
		\quad\text{where }
		B_{11}=\set[\Big]{(-1,0),\paren[\big]{\tfrac23,1}}.
	\]


\section*{Acknowledgments}

Both authors were supported by the National Research Foundation of Korea (NRF) grant funded by the Korea government (MSIT) under Grant No.~RS-2026-25482410.

\subsection*{AI methodology}

The authors used GPT-6.3 Astra (OpenAI) and Claude Opus 5.5 (Anthropic) solely for grammar correction and language editing. Without AI assistance, the authors formulated the problems, established the results, and developed all mathematical arguments and proofs. The authors reviewed all suggested edits and take full responsibility for the content of this paper.


\end{document}